\documentclass[11pt,a4paper]{article}

\usepackage[T1]{fontenc}
\usepackage[utf8]{inputenc}
\usepackage{babel}

\usepackage{diagbox}

\usepackage{amsmath, amssymb, amsthm}

\usepackage{graphicx}
\usepackage{subcaption}

\usepackage{tikz}
\usetikzlibrary{cd}

\usepackage{asymptote}

\usepackage{hyperref}

\usepackage{geometry}
\usepackage{multicol}

\theoremstyle{plain}
\newtheorem{theo}{Theorem }
\newtheorem*{theo*}{Theorem }
\newtheorem{lemma}[theo]{Lemma }
\newtheorem{prop}[theo]{Proposition }
\newtheorem{coro}[theo]{Corollary }

\theoremstyle{definition}
\newtheorem{defi}[theo]{Definition }
\newtheorem{Rem}[theo]{Remark }
\newtheorem{Ex}[theo]{Example }

\newtheorem{ques}[theo]{Question}

\newcommand{\X}{\mathbb TX_\Sigma}
\newcommand{\TZ}[1]{T_\mathbb Z (#1)}
\newcommand{\LZ}[1]{\mathbb{L_Z}(#1)}
\newcommand{\sed}[1]{\text{sed}(#1)}
\newcommand{\rank}{\text{rank }}
\newcommand{\Cub}{\text{Cub}}
\newcommand{\Conv}[1]{\text{Conv}\{#1\}}

\newcommand{\Cone}{\operatorname{Cone}}
\newcommand{\Relint}{\operatorname{Relint}}

\DeclareMathOperator{\Hom}{Hom}
\DeclareMathOperator{\rk}{rank}

\title{Tropical Enriques Surfaces and Enriques T-surfaces}

\author{Enzo Pasquereau}
\begin{document}
\date{}

\maketitle

\begin{abstract}
    This article is devoted to the study of the tropicalization of Enriques surfaces and their combinatorial patchworking.
    We construct Enriques T-surfaces that do not satisfy the Renaudineau-Shaw bounds on the individual Betti numbers.
    This feature is related to the presence of torsion in the integral tropical homology groups of tropical Enriques surfaces.

    In order to compute tropical homology groups of tropical Enriques surfaces, we extend the tropical Lefschetz section theorems of Arnal, Renaudineau and Shaw to tropical self-intersections of tropical hypersurfaces with possibly singular Newton polytopes.
    In particular, we exhibit examples of compact non-singular tropical hypersurfaces with arbitrary torsion in their homology groups.
    As an application, we show that the tropical Enriques surfaces under consideration have a non-trivial 2-torsion part in its tropical homology. This is responsible for the exceeding of the Renaudineau-Shaw bounds.
\end{abstract}

\tableofcontents

\section*{Introduction}

One of the main obstruction concerning the topology of a real algebraic variety $\mathcal Y$ is the Smith-Thom inequality comparing the total Betti numbers with $\mathbb F_2$-coefficients of the real and the complex part:
\[ b_*(\mathbb R \mathcal Y; \mathbb F_2) \leq b_*(\mathbb C \mathcal Y; \mathbb F_2).\]
Varieties $\mathcal Y$ for which this bound is reached are called maximal.

For the class of varieties obtained by Viro's primitive combinatorial patchworking, the Thom-Smith inequality can be improved. Combinatorial patchworking is a powerful tool to construct real algebraic variety and is the source of many of the known maximal varieties. For a real hypersurface $\mathcal Y$ of a non-singular compact toric variety obtained by primitive combinatorial patchworking, Renaudineau and Shaw have proved the following bound:
\begin{equation}\label{RSbound}
    b_q(\mathbb R \mathcal Y; \mathbb F_2) \leq \sum h^{p,q}(\mathbb C \mathcal Y), ~~ \forall q \geq 0
\end{equation}
where $h^{p,q}$ denote the Hodge numbers.
Since non-singular hypersurfaces of projective spaces have no torsion in their integral singular homology, they satisfy  $b_*(\mathbb C \mathcal Y; \mathbb C) = b_*(\mathbb C \mathcal Y; \mathbb F_2) = \sum_{p,q} h^{p,q}(\mathbb C \mathcal Y)$.
Hence, if we sum these inequalities over $q$, we recover the Smith-Thom inequality.

However, there exist examples of non-singular real algebraic variety whose Betti numbers strictly exceed the corresponding Hodge numbers sum (even for non-primitive combinatorial patchworking \cite{itenberg1997topology}).
One interesting example is given by some maximal Enriques surfaces.
Enriques surfaces are defined as the quotient of a K3 surface by a fixed-point-free involution.
Some real structures on Enriques surfaces define maximal surfaces for which each Betti number with $\mathbb F_2$-coefficients exceeds the corresponding sum of Hodge numbers. 
The initial goal of this paper is to show that maximal Enriques surfaces can be obtained by a generalization of primitive combinatorial patchworking.
To this end, we need equations of tropical Enriques surfaces that can be tropicalized.

Following idea of \cite{Bolognese2017}, we start from the description of Enriques surfaces as quotients of complete intersections of three quadrics in $\mathbb P^5$ by a toric involution. We show that this quotient defines Enriques surfaces themselves as a complete intersection in a singular toric variety.
This description allows us to define tropical Enriques surfaces by tropicalization.
In particular, we consider a tropical Enriques surface defined as the tropical self-intersection of a tropical hypersurface. 
This allows to use primitive combinatorial patchworking for self-intersections introduced in \cite{brugalle2024combinatorial}. This procedure uses real phase structures on the skeleton of tropical hypersurface to defines PL-manifold known as T-manifolds.
In this article, we generalize the method based on locally acyclic orientations and sign distributions of \cite{pasquereau2026} to construct T-manifold of any codimension in a Viro style.
This method make it easier to construct and manipulate some real phase structures and their T-manifolds than it does to do so with general abstract ones.
We extend, to any codimension, the realizability criterion \cite[Theorem 1.8]{pasquereau2026} that ensures that the resulting T-manifolds have the topology of real smooth complete intersections.

Applied to the Enriques surfaces previously described, we obtain the following real Enriques surfaces:
\begin{theo}\label{th:TEnriques}
    The following topological types of Enriques surface can be obtained by the primitive combinatorial patchworking method mentioned above:
    \[ \mathbf V_3 \coprod \mathbf V_{9}, ~ \mathbf V_4 \coprod \mathbf V_{8}, ~ \mathbf V_5 \coprod \mathbf V_{7}, ~ \mathbf V_6 \coprod \mathbf V_{6} \]
    as well as at least one of $\mathbf V_2 \coprod \mathbf V_{10}$ or $\mathbf T \coprod \mathbf V_{10}$
    where $\mathbf V_g$ is the nonorientable surface with Euler characteristic $2-g$ and $\mathbf T = \mathbf S^1 \times \mathbf S^1$ is the topological torus.
\end{theo}

\begin{Rem}
    It is also interesting to observe that even if we do not pursue this direction, it is theoretically possible to determine the explicit equations defining these real Enriques surfaces using Viro polynomials.
\end{Rem}

Note that all these real Enriques surfaces are maximal and satisfy 
\[b_q(\mathbb R \mathcal Y; \mathbb F_2) > h^{0,q}(\mathbb C \mathcal Y) + h^{1,q}(\mathbb C \mathcal Y) + h^{2,q}(\mathbb C \mathcal Y), ~ 0 \leq q \leq 2.\]
Hence, it provides examples of primitive combinatorial patchworking where the Renaudineau-Shaw bounds does not hold.
This peculiarity is related to the presence of 2-torsion in the integral homology groups of the associated tropical Enriques.

Tropical homology is a homological theory for tropical objects first introduced by Itenberg, Katzarkov, Mikhalkin and Zharkov in \cite{TropHom}. One can think of it as a tropical analog of the Hodge theory for complex algebraic geometry. This intuition translates concretely into many properties: Poincaré duality \cite{TropDual, JellShawSmacka+2019+101+130}, Lefschetz hyperplane section theorem \cite{AHL_Lefschetz}, Lefschetz theorem on (1,1)-classes \cite{TropDual}, or even coincidence of the tropical homology dimensions and the Hodge numbers \cite{TropHom}.

Tropical homology is the bridge that relates the topology of the real part and the geometry of the complex part in the proof of Renaudineau-Shaw bound. As a crucial assumption for their proof to work, there must be no 2-torsion in the tropical homology group. In the setting of \cite{RS18}, this is ensured by the more general result \cite[Corollary 1.4]{AHL_Lefschetz} stating that there are no torsion in the integral homology group of a combinatorially ample non-singular tropical hypersurface in a non-singular tropical toric variety.

Conversely, we show that tropical Enriques surfaces do have 2-torsion in their tropical homology groups (see Table \ref{tab:TropHodge}).
\begin{table}
    \centering
     \begin{tabular}{cccccccccccc}
        & & $q=0$ & & $p=0$ & &\\
   & $q=1$ & &  $\mathbb Z$ & & $p=1$ &\\\noalign{\smallskip\smallskip}
  $q=2$& & 0 &  &  $\mathbb Z/2\mathbb Z$ & & $p=2$\\\noalign{\smallskip\smallskip}
  & 0 & & $\mathbb Z^{10} \oplus \mathbb Z/2\mathbb Z$ & & 0 &\\\noalign{\smallskip\smallskip}
  & & 0 & &  0 & &\\\noalign{\smallskip\smallskip}
  & & & $\mathbb Z$ & & & \\\noalign{\smallskip\smallskip}
 \end{tabular}
 \caption{Tropical homology groups of the Tropical Enriques surfaces}
 \label{tab:TropHodge}
\end{table}
In order to compute these homology groups, we extend the results of \cite{AHL_Lefschetz} where they show that the tropical homology groups $H_{p,q}$ of a non-singular hypersurface and the ambient tropical toric variety are isomorphic when $p+q < \dim Y$. The analog of their statement in complex geometry is a well known corollary of the Lefschetz hyperplane section theorem.

Following ideas of \cite{brugalle2024combinatorial}, our heredity theorem not only applies to tropical hypersurfaces in toric varieties but also their self-intersections.
For an $m$-dimensional tropical variety $Y$, we denote by $Y^k$ its $k$-th tropical self-intersection of $Y$,which is obtained by the stable intersection of $Y$ with itself $k-1$ times.

\begin{theo}[Heredity]\label{thm:heredity}
    Let $\Delta$ be a lattice polytope and $\Sigma$ be a subfan of the normal fan of $\Delta$. 
    Let $Y$ be a torically non-singular tropical hypersurface with Newton polytope $\Delta$ of the non-singular tropical toric variety $\X$ associated to $\Sigma$.
    Then, for all $k \geq 1$, \[H_{p,q}(Y^k) = H_{p,q}(\X) \text{, for } p+q< \dim(Y^k).\]
\end{theo}

Here, torically non-singular means that $Y \cap \mathbb R^n$ is non-singular, this is equivalent to asking that the dual subdivision of $\Delta$ is a unimodular triangulation.
When $\Sigma$ is the whole normal fan $\Sigma(\Delta)$ of $\Delta$, this result appears in \cite[Theorem 1.1]{AHL_Lefschetz} for $k=1$ (or equivalently $Y^k =Y$), and in \cite[Theorem 3.2]{brugalle2024combinatorial} for any $k$ (although the result is stated with $\mathbb F_2$-coefficients).
Note that in Theorem \ref{thm:heredity}, we do not compare the tropical homology of $Y^k$ with the one of the toric variety $\mathbb TX_{\Sigma(\Delta)}$ that may be singular.
Instead, we use the toric variety $\X$, associated to a subfan, which is obtained from $\mathbb TX_{\Sigma(\Delta)}$ by removing some toric orbits.
The tropical toric variety $\X$ is no longer compact but is non-singular when singular orbits of $\mathbb TX_{\Sigma(\Delta)}$ are removed.

When $\Sigma$ is the trivial fan (that is to say $\X = \mathbb R^n$) and $k=1$, this result is also covered by \cite[Theorem 1.1]{AHL_Lefschetz}.

It should be noted that this result does not rely on the regularity (also called convexity) of the dual subdivision of $\Delta$ induced by the tropical hypersurface $Y$. Hence, the heredity theorem could be stated in the dual setting of subdivisions of polytopes as in \cite{brugalle2024combinatorial, Chenal25, Chenal26}.

The heredity theorem leads, in particular, to a negative answer to the following question:

\begin{ques}[{\cite[Question 1.7]{AHL_Lefschetz}}]
    Are the integral tropical homology groups of any non-singular tropical hypersurface of a tropical toric variety torsion free?
\end{ques}

More precisely, we show
\begin{prop}\label{prop:h10tor}
    For any positive integer $m$, there is a compact non-singular tropical surface $Y$ in a projective tropical toric variety of dimension 3 such that $H_{1,0}(Y) = \mathbb Z/m \mathbb Z$.
\end{prop}

Since projective tropical toric variety embeds in a tropical projective space $\mathbb TP^N$ (see subsection \ref{subsec: proj}), we have the following corollary:
\begin{coro}
    For any positive integer $m$, there is a positive integer $N$ and a non-singular tropical subvariety $Y$ of $\mathbb TP^N$ such that $H_{1,0}(Y) = \mathbb Z/m \mathbb Z$.
\end{coro}

The paper is organized as follows:
\begin{itemize}
    \item In the first section, we recall basic properties of complex and tropical toric varieties.
    \item In the second section, we discuss tropical homology. The main goal of this section is to prove the heredity theorem \ref{thm:heredity} and Proposition \ref{prop:h10tor}.
    \item The third section is devoted to the study of Enriques surfaces. We describe successively complex Enriques surfaces, tropical Enriques surfaces and real Enriques surfaces obtained by primitive combinatorial patchworking.
    \item The last section contains a generalization of \cite[Theorem 1.8]{pasquereau2026} that provides a\\ homeomorphism between some T-manifolds and real complete intersections.
\end{itemize}

\paragraph*{Acknowledgement}
I am grateful to Erwan Brugallé for his helpful guidance during the preparation of this work.

\paragraph*{AI disclosure}
No generative AI's tools were used for the research and redaction of this work.

\section{Toric varieties}

We recall briefly some facts about toric varieties associated to fans.
We begin with complex toric varieties and then give the analogous properties for the tropical toric varieties.
For a more complete treatment, we refer to \cite{GBBIB3053} for complex toric varieties and to \cite{MikhalkinRau} for tropical toric varieties.

We fix a lattice $N$ and its dual $M = \Hom(N, \mathbb Z)$.
We denote $N_\mathbb R = N \otimes \mathbb R$ and $M_\mathbb R = M \otimes \mathbb R$.
Fixing a basis of $N$, we sometimes identify $N \simeq \mathbb Z^n$ and $N_\mathbb R \simeq \mathbb R^n$.

Let $\Sigma \subset N_\mathbb R \simeq \mathbb R^n$ be a rational polyhedral fan (we will say fan, for short, for the rest of this text).
The unique 0-dimensional cone $\{0\}$ of $\Sigma$ will simply be denoted by 0.

\begin{defi}
    A cone $\sigma$ of $\Sigma$ is said to be unimodular if the primitive ray generators of $\sigma$ form part of a $\mathbb Z$-basis of $N$.

    The fan $\Sigma$ is said to be unimodular if all the cones of $\Sigma$ are unimodular.
\end{defi}

For a cone $\rho \in \Sigma$, we denote $\mathbb L(\rho)$ the linear subspace of $N_\mathbb R \simeq \mathbb R^n$ spanned by $\rho$,
and $\mathbb L_{\mathbb Z}(\rho) := \mathbb L(\rho) \cap N$ the sublattice of $N \simeq \mathbb Z^n$.
We denote by $\mathbb CX_{N, \Sigma}$ the complex toric variety associated to $\Sigma$ in $N$. Most of the time, when there is no ambiguity on the lattice, we simply write $\mathbb CX_\Sigma$ for the toric variety.

The complex toric variety $\mathbb CX_\Sigma$ comes with an action of the torus $N \otimes \mathbb C^* = N_\mathbb R \otimes \mathbb C^* \simeq (\mathbb C^*)^n$.
Each cone $\rho \in \Sigma$ is associated to one orbit of this action: $\mathbb CX_\rho = (N_\mathbb R/\mathbb L(\rho)) \otimes \mathbb C^*$.
The orbit $\mathbb CX_0 = N_\mathbb R \otimes \mathbb C^* \simeq (\mathbb C^*)^n$ is the dense torus of $\mathbb CX_\Sigma$.
For any $z \in (\mathbb C^*)^n \simeq \mathbb CX_0 \subset \mathbb CX_\Sigma$ and $u \in \mathbb Z^n \simeq N$, the limit of $t^u.z=(t^{u_1}z_1, \ldots, t^{u_n}z_n)$, as $t \to 0$, exists in $\mathbb CX_\Sigma$ if and only if $u$ is contained in the relative interior of a cone $\rho  \in \Sigma$. 
In this case, the limit is exactly the image of $z$ by the projection $(\mathbb C^*)^n \simeq N_\mathbb R \otimes \mathbb C^* \to  (N_\mathbb R/\mathbb L(\rho)) \otimes \mathbb C^* = \mathbb CX_\rho$.

These properties also characterize tropical toric varieties.
The idea is roughly to replace the field of complex numbers $\mathbb C$ by the tropical semi-ring $\mathbb T = \{-\infty \} \cup \mathbb R$.

The tropical toric variety $\X$ (or more rigorously $\mathbb TX_{N, \Sigma}$) is defined as the disjoint union of strata $\mathbb TX_\rho = N_\mathbb R / \mathbb L(\rho)$, for each cone $\rho \in \Sigma$.
The topology on $\X$ is defined by requiring that the embeddings $\mathbb TX_\rho  \to \X$ are continuous,
and that $x+tu \in \mathbb TX_0 = N_\mathbb R \simeq \mathbb R^n$ converges in $\X$, when $t \to +\infty$ if and only if $u$ is contained in the relative interior of a cone $\rho  \in \Sigma$.
In this case, the limit is exactly the image of $x$ by the projection $N_\mathbb R \to  N_\mathbb R/\mathbb L(\rho) = \mathbb TX_\rho$.

Additionally, each stratum $\mathbb TX_\rho = N_\mathbb R / \mathbb L(\rho)$ is endowed with a lattice $N_\rho = N/\mathbb {L_Z}(\rho)$.

For a cone $\rho \in \Sigma$, we denote $\mathbb{C}U_\rho \subset \mathbb{C}X_\Sigma$ (resp. $\mathbb{T}U_\rho \subset \X$) the affine toric variety associated to $\rho$, defined as the union over all subcones $\rho'$ of $\rho$ of the strata $\mathbb{C}X_{\rho'}$ (resp. $\mathbb TX_{\rho'}$).

\begin{Ex}\label{ex:affinespace}
    The cone of the positive orthant $\{x|\forall i=1, \ldots, n ~~ x_i \geq 0\} \subset \mathbb R^n$ with all its faces forms a fan $\Sigma_n^+$ with lattice $\mathbb Z^n$.
    The associated complex and tropical toric varieties are the affine spaces $\mathbb C^n = \mathbb CX_{\Sigma_n^+}$ and $\mathbb T^n = [-\infty, +\infty)^n = \mathbb TX_{\Sigma^+_n}$.
\end{Ex}

\begin{Ex}\label{ex:projspace}
Let $(e_1, \ldots, e_n)$ be the canonical basis of $\mathbb R^n$.
Set $v_0= e_1 + \cdots + e_n$ and $v_i=-e_i$ for $1 \leq i \leq n$.
The collection of all the cones generated by $n$ or less of the $v_i$ defines a fan $\Sigma_n$.
 
The complex projective space is $\mathbb {CP}^n = \mathbb CX_{\Sigma_n}$ and the tropical projective space is $\mathbb{TP}^n = \mathbb TX_{\Sigma_n}$.
\end{Ex} 

\subsection{Toric morphisms}
Let $N$ and $N'$ be two lattices.
Given two fans $\Sigma \subset N_\mathbb R$ and $\Sigma' \subset N'_\mathbb R$, a lattice-preserving linear map $\varphi \colon N'_\mathbb R \to N_\mathbb R$ sending each cone of $\Sigma'$ inside a cone of $\Sigma$
induces a morphism of algebraic varieties $\overline \varphi \colon \mathbb CX_{\Sigma'} \to \mathbb CX_{\Sigma}$.
Identifying $N'$ with $\mathbb Z^n$, an element $u \otimes \lambda$ of the dense torus $\mathbb CX_0=N' \otimes \mathbb C^*$ identifies with the element $\lambda^u := (\lambda^{u_1}, \ldots, \lambda^{u_n})$ of $(\mathbb C^*)^n$.
If we also identify $N$ with $\mathbb Z^m$, we can write explicitly the action of $\overline{\varphi}$ on the dense torus: the morphism $\overline \varphi$ sends $\lambda^u  \in (\mathbb C^*)^n = N' \otimes \mathbb C^* \subset \mathbb CX_{\Sigma'}$ to $\lambda^{\varphi(u)} \in (\mathbb C^*)^m = N \otimes \mathbb C^* \subset \mathbb CX_{\Sigma}$, for any $\lambda \in \mathbb C^*$ and $u \in \mathbb Z^n$.
Similarly, the morphism $\varphi$ induces an application $\mathbb TX_{\Sigma'} \to \X$. Such applications are called toric morphisms.\\

An important special case arises when $\Sigma = \Sigma'$.
If $N'$ is a sublattice of $N$ with the same rank, we have the equality $N \otimes \mathbb Q = N' \otimes \mathbb Q$.
Thus, a fan $\Sigma \subset N_\mathbb R$ in the lattice $N$ is also rational in the lattice $N'$ (and conversely).
The inclusion $\varphi \colon N' \to N$ induces a morphism $\overline \varphi \colon \mathbb CX_{N', \Sigma} \to \mathbb CX_{N, \Sigma}$.
\begin{prop}[{\cite[Example 5.0.13]{GBBIB3053}}]
    The toric variety $\mathbb CX_{N, \Sigma}$ is the quotient of $\mathbb CX_{N', \Sigma}$ by the finite group $G = N/N'$ and $\overline \varphi$ is the canonical projection map.
\end{prop}
The action of $G$ on the dense torus of $\mathbb CX_{N', \Sigma}$ can be made explicit by fixing a basis $(e_1, \ldots, e_n)$ of $N'$.
An element $u$ of $N$ can then be decomposed $u = \sum_i a_i e_i$ but with $a_i \in \mathbb Q$.
The action of $[u] \in N /N' = G$ on the dense torus $N' \otimes \mathbb C^*$ of $\mathbb CX_{N', \Sigma}$ is the multiplication by $(e^{2i\pi a_1}, \ldots, e^{2i\pi a_n}) \in N' \otimes \mathbb C^*$.
See also \cite[Section 2.2]{FultonToric}.

\begin{Ex}
    Fix $m$ a positive integer. 
    Consider the fan $\Sigma$ with one maximal cone spanned by the vectors $e_1 = u_1, \ldots, e_{n-1} = u_{n-1}$ and $e_n=mu_n-u_1-u_2-\cdots-u_{n-1}$ where $u_1, \ldots, u_n$ is a basis of $N$.
    One can consider the sublattice $N'$ of $N$ generated by the $e_1, \ldots, e_n$.
    Since $(e_1, \ldots, e_n)$ is a basis of $N'$, there is a lattice isomorphism $N \to \mathbb Z^n$ that sends $\Sigma$ on the fan $\Sigma^+_n$ of the affine space.
    Hence, the toric variety $\mathbb CX_{N', \Sigma}$ is the affine space $\mathbb C^n$.
    In the quotient $G=N/N'$, the vectors $u_1, \ldots u_{n-1}$ are equivalent to 0 and the class of $u_n=\frac{1}{m}(e_1 + \ldots e_n)$ is a generator of the group. 
    It follows that $\mathbb CX_{N,\Sigma}$ is the quotient of $\mathbb C^n$ by $G=\mathbb U_m$ the group of $m$-th roots of unity, where a root of unity $\eta$ acts on $\mathbb C^n$ by multiplication:
    \[\eta.(x_1, \ldots, x_n) =(\eta.x_1, \ldots, \eta.x_n) .\]
\end{Ex}

\begin{Ex}\label{ex:quotient}
    More generally, fix $m, \alpha_1, \ldots, \alpha_n$ positive integers with $\alpha_1, \ldots, \alpha_n$ coprime.
    Consider $N'= \mathbb Z^n$ with the canonical basis and $M' \simeq \mathbb Z^n$ with the dual basis.
    Adding the vector $u = \frac{1}{m}(\alpha_1, \ldots, \alpha_n) \in \mathbb Q^n$ to $N'$ spans a new lattice $N = N' + u \mathbb Z$.
    The group $G= N/N'$ is isomorphic to $\mathbb U_m$ and an $m$-th root of the unity $\eta$ acts on the torus $(\mathbb C^*) ^n$ by
    \[ \eta.(x_1, \ldots, x_n) = (\eta^{\alpha_1}x_1, \ldots, \eta^{\alpha_n}x_n).\]
    The dual lattice of $N$ is $M = \{v \in \mathbb Z^n | \sum \alpha_i v_i = 0 \mod m \} \subset \mathbb Z^n = M'$, since evaluating $v \in M$ against $u$ must yield an integer.

    For any fan $\Sigma$, the action of $G$ on the torus can be extended to a toric variety $\mathbb{C} X_\Sigma$ and the quotient $\mathbb{C} X_\Sigma/G$ is well-defined itself as a toric variety.

\end{Ex}

\subsection{Lattice polytope}\label{subsec: proj}
Let $\Delta$ be a convex polytope of $M_\mathbb R$ with vertices in $M$. Such polytopes are called lattice polytopes of $M$.
From a lattice polytope $\Delta$, one can define its normal fan $\Sigma(\Delta) \subset N_\mathbb R$,
and thus toric varieties $\mathbb CX_\Delta := \mathbb CX_{\Sigma(\Delta)}$ and $\mathbb TX_\Delta := \mathbb TX_{\Sigma(\Delta)}$.
The polytope $\Delta$ additionally defines a linear system of divisors:
each choice $(a_{m_i})_{0\leq i \leq N}$, where $\{m_0, \ldots, m_N\} = \Delta \cap M$, defines a hypersurface $\{ \sum a_m x^m =0 \}$ in the dense torus and the closure in the toric variety gives an element of the linear system. 

These divisors are ample, hence $\mathbb CX_\Delta$ is a projective variety.
More precisely, consider the map $t \longmapsto  [t^{m_0} \colon \dots \colon t^{m_N}]$ from the dense torus to $\mathbb CP^N$, with $\{m_0, \ldots, m_N\} = k\Delta \cap M$. Then for $k$ large enough, this map extends to an embedding $\mathbb CX_\Delta \to \mathbb CP^N$.
Similarly, the tropical toric variety $\mathbb TX_\Delta$ embeds in the tropical projective space $\mathbb TP^N$ for $N$ large enough.

As a topological space, the toric variety $\mathbb TX_\Delta$ is homeomorphic to $\Delta$. A face $F$ of $\Delta$ corresponds to the stratum $\mathbb TX_{\rho_F}$ where $\rho_F \in \Sigma(\Delta)$ is the cone dual to $F$.

\begin{Ex}
Consider the standard $n$-simplex $\Delta_n$ of $\mathbb R^n$ defined as the convex hull of $0$, $(1,0,\ldots,0)$, $\ldots$, $(0, \ldots, 0,1)$.
The complex projective space is $\mathbb {CP}^n := \mathbb CX_{\Delta_n}$ and the tropical projective space is $\mathbb{TP}^n = \mathbb TX_{\Delta_n}$.
\end{Ex} 

\section{Tropical homology}

\subsection{Combinatorial cosheaves}

We fix $N$ a lattice of rank $n$.
Let $\Sigma$ be a fan in $N_\mathbb R$ and $\X$ be the tropical toric variety associated to $\Sigma$.

A rational polyhedron in $\X$ is the closure in $\X$ of a rational polyhedron in a stratum $\mathbb TX_\rho \simeq \mathbb R^k$.
A rational polyhedral complex $Y$ in $\X$ is a collection of rational polyhedra in $\X$ such that
\begin{itemize}
    \item each point $x$ in $\X$ belongs to a finite number of polyhedra,
    \item faces of polyhedron of $Y$ are polyhedra in $Y$,
    \item the intersection $\sigma \cap \tau$ of two polyhedra of $Y$ is a face both of $\sigma$ and $\tau$.
\end{itemize}

When there is no ambiguity, we will also denote by $Y$ the support of the polyhedral complex $Y$, that is the union of all the polyhedron of $Y$.

\begin{Ex}
    The tropical toric variety $\X$ is a polyhedral structure itself, with one face for each stratum (or equivalently for each cone of $\Sigma$). We call this the toric polyhedral structure of $\X$.
\end{Ex}

Let $Y$ be a polyhedral complex $\X$.
\begin{defi}
    A combinatorial cosheaf $\mathcal F$ on $Y$ is the data,
    for each polyhedron $\sigma$ of $Y$, of an abelian group $\mathcal F(\sigma)$
    and, for each pair of polyhedra $\sigma' \subset \sigma$, of a group homomorphism $i_{\sigma, \sigma'} \colon \mathcal F(\sigma) \to \mathcal F(\sigma')$
    such that for any triple $\sigma'' \subset \sigma' \subset \sigma$, we have $i_{\sigma, \sigma''} = i_{\sigma', \sigma''} \circ i_{\sigma, \sigma'}$. 

\end{defi}

The group of cellular $q$-chains with coefficients in $\mathcal F$ is defined by 
\[C_q(Y; \mathcal F) = \bigoplus_{{\substack{\dim \sigma =q \\ \sigma \text{ compact}}}} \mathcal F(\sigma).\]
An element of $C_q(Y; \mathcal F)$ is called a cellular $q$-chain and written of the form $\sum_\sigma v_\sigma [\sigma]$, where the sum is a finite sum on compact polyhedron $\sigma$ of dimension $q$ of $Y$ with $v_\sigma \in \mathcal F(\sigma)$.

Similarly, the group of Borel-Moore cellular $q$-chains with coefficients in $\mathcal F$ is defined by 
\[C^{BM}_q(Y; \mathcal F) = \bigoplus_{{\substack{\dim \sigma =q}}} \mathcal F(\sigma).\]

To define the associated boundary maps, we need to fix an orientation for each polyhedron of $Y$ and define the orientation map $s$ on pairs $\sigma' \subset \sigma$ where $\sigma'$ is a facet of $\sigma$:
\begin{align*}
    s(\sigma,\sigma') &= 
      \begin{cases}
        +1 & \text{if the orientation of $\sigma'$ is induced by the orientation of $\sigma$}\\
        -1 &\text{if the orientation of $\sigma'$ is induced by the opposed orientation of $\sigma$}
      \end{cases}
\end{align*}
Then the boundary map $\partial \colon C_{q}(Y; \mathcal F) \to C_{q-1}(Y; \mathcal F)$ is the linear map defined on $v[\sigma]$, for $\sigma$ a polyhedron of $Y$ and $v \in \mathcal F(\sigma)$, by $\partial (v[\sigma]) = \sum s(\sigma, \sigma')i_{\sigma,\sigma'}(v)[\sigma']$ where the sum runs over all the compact facets $\sigma'$ of $\sigma$.
For the Borel-Moore groups, the boundary map\\ $\partial^{BM} \colon C^{BM}_{q}(Y; \mathcal F) \to C^{BM}_{q-1}(Y; \mathcal F)$ is defined identically except the sum runs over all the (compact or not) facets of $\sigma$.

This makes $(C_{\bullet} (Y; \mathcal F), \partial)$ and $(C^{BM}_{\bullet} (Y; \mathcal F), \partial^{BM})$ into chain complexes.
Their homology groups are respectively denoted by $H_q(Y; \mathcal F)$ and $H^{BM}_q(Y; \mathcal F)$.

We also define the dual cochain complexes
\[ C^{q}(Y; \mathcal F) = \Hom(C_q(Y; \mathcal F), \mathbb Z), ~~ C^{q}_c(Y; \mathcal F) = \Hom(C_q^{BM}(Y; \mathcal F), \mathbb Z)\] equipped with coboundary map dual to $\partial$ (resp. $\partial^{BM}$).
Their cohomology groups are denoted by $H^q(Y; \mathcal F)$ and $H^q_c(Y; \mathcal F)$.

A priori, the homology of a polyhedral complex $Y$ depends on the exact subdivision and not only on the underlying topological space.
We discuss some conditions under which cellular homology is invariant under refinement of the polyhedral subdivision.

\begin{defi}[Regular cell complex]
    A regular cell complex decomposition of a Hausdorff space $Y$ is a collection $\mathcal C$ of closed topological balls $\sigma$ called cells
    such that
    \begin{itemize}
        \item Each point $x \in Y$ belongs only to a finite number of cells $\sigma$.
        \item The relative interiors $\mathring \sigma$ partition $Y$
        \item The boundary $\partial \sigma$ is a union of cells of $\mathcal C$
    \end{itemize} 
\end{defi}

A finite non-compact polyhedral complex, for example open tropical toric variety, does not define a regular cell decomposition. To cover such cases, a solution is to ask the one-point compactification $Y \cup \{\infty\}$ to be a regular cell complex:

\begin{defi}[Cell complex {\cite[Definition 4.2]{CURRY2018966}}]
    A cell decomposition of a Hausdorff space $Y$ is a collection $\mathcal C$ of closed subsets $\sigma$ such that
    \begin{itemize}
        \item Each point $x \in Y$ belongs only to a finite number of cells $\sigma$.
        \item The interiors $\mathring \sigma$ partition $Y$
        \item The boundary $\partial \sigma$ is a union of cells of $\mathcal C$
        \item The interior $\mathring{\sigma}$ is topologically an open ball
        \item Either the cell $\sigma$ or the one point compactification $\sigma \cup \{\infty \}$ is topologically a closed ball.
        
    \end{itemize} 
\end{defi}

This last definition is enough for having a well-behaved cellular homology theory:

\begin{theo}[{\cite[Thm. 6.12]{CURRY2018966}}]
   The cellular (co)homologies of a cell complex are invariant under subdivision. 
\end{theo}

A finite rational polyhedral complex $Y$ is a regular cell complex if and only if $Y$ is compact.
If $Y$ is not compact, it can happen that it is not even a cell complex.
For example, the trivial decomposition of $Y = \mathbb R$ is not a cell decomposition
since the one-point compactification $Y \cup \{\infty\}$ is homeomorphic to a circle $S^1$ and not to a closed ball.
Still, the subdivision of $Y$ in the three cells $(-\infty,0], ~ [0, +\infty)$ and $\{0\}$ is a well-defined cell decomposition. 

\subsection{Tropical homology}

We now define the tropical homology of a polyhedral complex in a tropical toric variety.
Tropical homology was first introduced in \cite{TropHom} by Itenberg, Katzarkov, Mikhalkin and Zharkov.
We present here a cellular version  of this homology as in \cite{AHL_Lefschetz}.

For a polyhedron $\sigma$ in $\X$, the sedentarity of $\sigma$ is the cone $\rho \in \Sigma$ such that the relative interior of $\sigma$ is contained in $\mathbb TX_\rho$, and the order of sedentarity of $\sigma$ is then $\sed \sigma := \dim \rho$.
For any cone $\rho \in \Sigma$, we denote $\sigma_\rho$ the intersection $\sigma \cap \mathbb TX_\rho$ (it can be empty).
The tangent space $T(\sigma)$ of $\sigma$ of a polyhedron of sedentarity $\rho$ is the linear subspace of $\mathbb TX_\rho \simeq \mathbb R^{n-\dim \rho}$ generated by the difference $u-v$ for $u,v$ in the relative interior of $\sigma$, 
and the tangent lattice is the sublattice $T_{\mathbb Z}(\sigma) = T(\sigma) \cap N_\rho \subset N_\rho$.

Let $Y$ be a rational polyhedral complex in the tropical toric variety $\X$.

The $p$-th tropical cellular cosheaf is defined, for any cell $\sigma$ of sedentarity $\rho$ by
 
\[ \mathcal F_p(\sigma) = \sum_{\sigma \subseteq \tau \subseteq \mathbb TX_\rho} \bigwedge\nolimits^p T_{\mathbb Z}(\tau) \subseteq \bigwedge\nolimits^p N_\rho.\]
The morphism $i_{\sigma,\sigma'} \colon \mathcal F_p(\sigma) \to \mathcal F_p(\sigma')$ is
the inclusion composed with the projection\\ $N_\rho = N/\mathbb {L_Z}(\rho) \to N/\mathbb{L_Z}(\rho') = N_{\rho'}$, for any inclusion of cells $\sigma' \subseteq \sigma$ with sedentarity $\rho' \supseteq \rho$.

The $q$-th homology group $H_q(Y; \mathcal F_p)$ of the $p$-th tropical cosheaf is simply denoted by $H_{p,q}(Y)$ and called the $(p,q)$-th group of tropical homology.
Similarly, the tropical Borel-Moore homology groups, the tropical cohomology groups and the tropical cohomology groups with compact supports are denoted respectively by $H^{BM}_{p,q}(Y), H^{p,q}(Y)$ and $H_c^{p,q}(Y)$.

\begin{Rem}
    Under the assumption that $Y$ is a cell complex, these cellular tropical (co)homological groups coincide with the tropical homology defined in \cite{TropHom}.
    In addition, as explained in \cite[Remark 2.20]{AHL_Lefschetz}, even without the cell complex assumption, the Borel-Moore tropical cellular homology and the tropical cellular cohomology with compact support are still isomorphic to their singular counterpart defined in \cite{TropDual}.
\end{Rem}

\subsection{Local homology}

From now on, we only consider polyhedral complexes $Y$ in $\X$ that are the closure $\overline{Y_0}$ of a polyhedral complex $Y_0$ in $N_\mathbb R \simeq \mathbb R^n$.

Let $\sigma$ be a polyhedron in $\mathbb R^k$.
The recession cone $\rho(\sigma)$ of $\sigma$ is defined as the set of the half-rays contained in $\sigma$,
\[ \rho(\sigma) := \{ u \in \mathbb R^k | x+tu \in \sigma, \forall x \in \sigma, t> 0\} .\] 
For a polyhedron $\sigma$ of $\X$ of sedentarity $\rho$, we set $\rho(\sigma)$ as the cone of $\mathbb TX_\rho \simeq \mathbb R ^k$ defined as the recession cone of $\sigma_\rho = \sigma \cap \mathbb TX_\rho$.
A polyhedron $\sigma$ of sedentarity 0 in $\mathbb TX_\Sigma$ intersects the strata $\mathbb TX_\rho$ if and only if $\rho(\sigma) \cap \Relint(\rho) \neq \emptyset$,
in which case $\sigma_\rho$ is the image of $\sigma_0$ under the projection $N_\mathbb R \to N_\mathbb R / \mathbb L(\rho) = \mathbb TX_\rho$.
It follows from the definition of the tropical toric varieties that $\sigma$ is compact if and only if $\rho(\sigma)$ is covered by cones of $\Sigma$.
More generally if $\sigma$ is a polyhedron of sedentarity $\rho \in \mathbb TX_\Sigma$,
the polyhedron $\sigma$ is compact if and only if the cone $\rho(\sigma)$ of $\mathbb TX_\rho$ is covered by the cones of the fan $\Sigma_\rho := \{ \rho'/ \mathbb L(\rho); \rho' \in \Sigma, \rho \subset \rho'\}$.

\begin{defi}
The fan $\Sigma$ is strongly compatible with a polyhedron $\sigma$ in $N_\mathbb R$ if either
$\rho(\sigma)$ is unimodular and belongs to $\Sigma$ or
the relative interior of $\rho(\sigma)$ intersects no cone of $\Sigma$.

We say that $\Sigma$ is strongly compatible with a polyhedral complex $Y$ of $N_\mathbb R$ if $\Sigma$ is strongly compatible with all the polyhedron of $Y$.

A polyhedral complex $Y$ of $\X$ is said strongly regular at infinity in $\X$ if $Y$ is the closure of a polyhedral complex in $N_\mathbb R$ for which $\Sigma$ is strongly compatible.
\end{defi}

\begin{Rem}
    The condition of strong compatibility depends on the exact polyhedral subdivision structure and not only on the underlying topological space of $Y$.
\end{Rem}

\begin{figure}
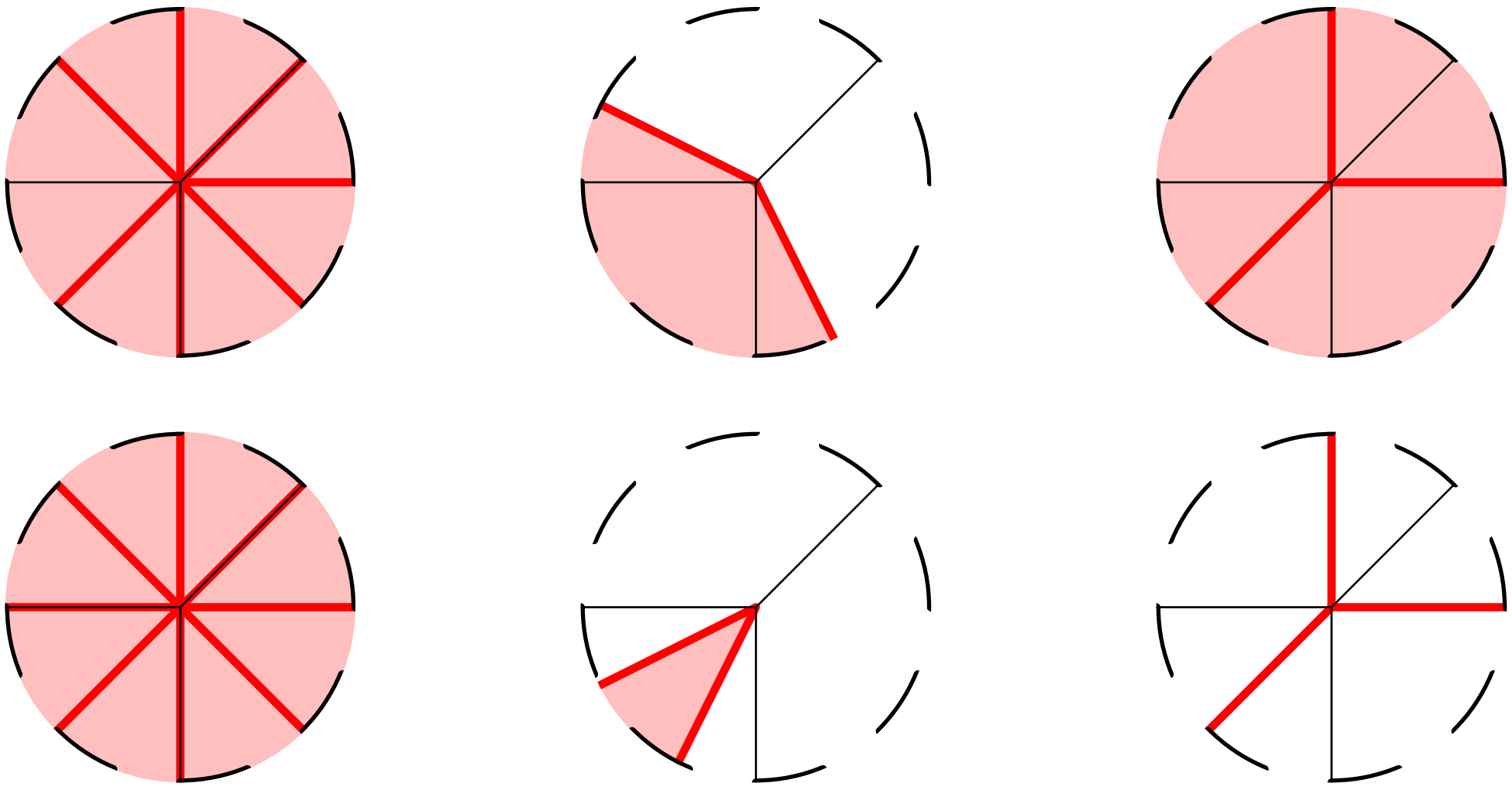


    \centering

    \begin{subfigure}{0.3\textwidth}
        \begin{asy}size(3cm);

defaultpen(2pt);

path c = circle((0,0), 3);

fill(c, palered);
draw((4,4)--(-4,-4), red);
draw((-4,4)--(4,-4), red);
draw((0,4)--(0,-4), red);
draw((0,0)--(4,0), red);

draw((-5,0)--(0,0)--(0,-5), 0.5pt+black);
draw((0,0)--(5,5), 0.5pt+black);

draw(c, dashed);
clip(c);
\end{asy}
  
    \end{subfigure}
    \begin{subfigure}{0.3\textwidth}
       \begin{asy}size(3cm);

defaultpen(2pt);

path c = circle((0,0), 3);

path p = (-40,20)--(0,0)--(20,-40)--cycle;

fill(p, palered);
draw(p ,red);

draw((-5,0)--(0,0)--(0,-5), 0.5pt+black);
draw((0,0)--(5,5), 0.5pt+black);

draw(c, dashed);
clip(c);
       \end{asy}
    \end{subfigure}
    \begin{subfigure}{0.3\textwidth}
       \begin{asy}size(3cm);

defaultpen(2pt);

path c = circle((0,0), 3);

fill(c, palered);
draw((-4,-4)--(0,0)--(0,4), red);
draw((0,0)--(4,0), red);

draw((-5,0)--(0,0)--(0,-5), 0.5pt+black);
draw((0,0)--(5,5), 0.5pt+black);

draw(c, dashed);
clip(c);
\end{asy} 
    \end{subfigure}
 
    \vspace{0.6cm}

    \begin{subfigure}[][][b]{0.3\textwidth}
       \begin{asy}size(3cm);

defaultpen(2pt);

path c = circle((0,0), 3);

fill(c, palered);
draw((4,4)--(-4,-4), red);
draw((-4,4)--(4,-4), red);
draw((0,4)--(0,-4), red);
draw((-4,0)--(4,0), red);

draw((-5,0)--(0,0)--(0,-5), 0.5pt+black);
draw((0,0)--(5,5), 0.5pt+black);

draw(c, dashed);
clip(c);
\end{asy} 
    \end{subfigure}
    \begin{subfigure}[][][b]{0.3\textwidth}
       \begin{asy}size(3cm);

defaultpen(2pt);

path c = circle((0,0), 3);

path p = (-40,-20)--(0,0)--(-20,-40)--cycle;

fill(p, palered);
draw(p ,red);

draw((-5,0)--(0,0)--(0,-5), 0.5pt+black);
draw((0,0)--(5,5), 0.5pt+black);

draw(c, dashed);
clip(c);
\end{asy} 
    \end{subfigure}
    \begin{subfigure}[][][b]{0.3\textwidth}
       \begin{asy}size(3cm);

defaultpen(2pt);

path c = circle((0,0), 3);

draw((-4,-4)--(0,0)--(0,4), red);
draw((0,0)--(4,0), red);

draw((-5,0)--(0,0)--(0,-5), 0.5pt+black);
draw((0,0)--(5,5), 0.5pt+black);

draw(c, dashed);

clip(c);
\end{asy} 
    \end{subfigure}
    \caption{Examples of fan in $\mathbb R^2$}
    \label{fig:fans}
\end{figure}

\begin{Ex}
    \begin{itemize}
        \item Consider the whole space $N_\mathbb R \simeq \mathbb R^n$ as a polyhedron $\sigma$ in $N_\mathbb R$.
        The only fan strongly compatible with $\sigma$ is the trivial fan $\{0\}$.
        Hence, the only tropical toric variety (with the toric polyhedral structure) that is strongly regular at infinity in itself is $N_\mathbb R$.
        \item Consider the tropical line of $\mathbb R^2$ made of four polyhedra $\{0\}$, $\{(x,0)|x \leq 0 \}$, $\{(0,x)| x \leq 0\}$ and $\{(x,x)| x \geq 0\}$.
        In Figure \ref{fig:fans}, we have represented, in red, six fans. The three fans of the second line are strongly compatible with the tropical line, while the three fans of the first line are not.
        \item Consider the cones $c_{\pm}$ of $\mathbb R^2$ spanned by $(1,0)$ and $(1,\pm 2)$. The cones $c_-$ and $c_+$ are not unimodular. Set $\sigma = c_+$ and $\Sigma_\pm$ the fan consisting of the faces of $c_\pm$. Then, the fan $\Sigma_-$ is strongly compatible with $\sigma$, since the relative interior of $\rho(\sigma)=\sigma$ intersects no cone of $\sigma_-$.
        However, the fan $\Sigma_+$ is not strongly compatible with $\sigma$ since $c_+$ is not unimodular. 
    \end{itemize}
\end{Ex}

Let $Y$ be a polyhedral complex in $\X$ strongly regular at infinity and $\sigma$ a polyhedron of $Y$ of sedentarity 0.
Since $\Sigma$ is strongly compatible with $\sigma_0 = \sigma \cap N_\mathbb R$, the closure $\sigma$ in $\mathbb TX_\Sigma$ is compact if and only if $\rho(\sigma) \in \Sigma$ and then all its faces are compact.
Conversely, if $\sigma$ is non-compact, none of the $\sigma_\rho$ are relatively compact (if non-empty). 

Suppose $\sigma$ is compact.
We consider the following subcomplex of $C_q(Y; \mathcal F_p)$:
\[C_{q}^\sigma(Y; \mathcal F_p) = \bigoplus_{\substack{\rho \in \Sigma \\ \dim \overline{\sigma_\rho} = q}} \mathcal F_p(\overline{\sigma_\rho}) = \bigoplus_{\substack{\rho \subseteq \rho(\sigma) \\ \dim \rho = \dim \sigma - q}} \mathcal F_p(\overline{\sigma_\rho}).\]

Since $\rho(\sigma)$ is a unimodular cone, we have a $\mathbb Z$-basis $\mathcal B = (u_1, \ldots ,u_n)$ of $N$ such that $u_1, \ldots u_m$ are the ray generators of $\rho(\sigma)$.
The basis $\mathcal B$ defines sections $s_\rho \colon N_{\rho(\sigma)} \to N_{\rho}$ of the projections $\pi_\rho \colon N_\rho \to N_{\rho(\sigma)}$ for each $\rho$ subcone of $\rho(\sigma)$.
This induces a splitting of the exact sequence $0 \to Q_\rho \to N_\rho \to N_{\rho(\sigma)} \to 0$, where $Q_\rho = \mathbb {L_Z}(\rho(\sigma))/\mathbb {L_Z}(\rho)$.
More generally, for any $\tau \supseteq \sigma$, the polyhedron $\tau_{\rho(\sigma)}$ is the projection of $\tau_\rho \subseteq \mathbb TX_\rho$ onto $\mathbb TX_{\rho(\sigma)}$,
thus $T_\mathbb Z(\tau_{\rho(\sigma)}) \subseteq N_{\rho(\sigma)}$ is the quotient of $T_\mathbb Z(\tau_{\rho}) \subseteq N_{\rho}$ by $Q_\rho$.
The previous splitting, then, induces an identification between the tangent lattice $\TZ{\tau_{\rho}}$ and $\TZ{\tau_{\rho(\sigma)}} \oplus Q_\rho$.
So by the Künneth formula for exterior powers, we have $\mathbb Z$-module isomorphisms:
\[ \bigwedge\nolimits^p \TZ{\tau_{\rho}} \simeq \bigoplus_{i+j=p} \bigwedge\nolimits^i \TZ{\tau_{\rho(\sigma)}} \otimes \bigwedge\nolimits^j Q_\rho \] and then
\[ \mathcal F_p(\overline{ \sigma_{\rho}}) \simeq \bigoplus_{i+j=p} \mathcal F_i(\overline{\sigma_{\rho(\sigma)}}) \otimes \bigwedge\nolimits^j Q_\rho. \]
Since this decomposition agrees with the differential, we have the following decomposition of the chain complexes:
$C_{q}^\sigma(Y; \mathcal F_p) \simeq \bigoplus_{i+j=p} \mathcal F_i(\overline{ \sigma_{\rho(\sigma)}}) \otimes D^j_{q+m-\dim \sigma}$
with $D^p_r = \bigoplus_{\dim \rho = m -r} \bigwedge\nolimits^p Q_\rho$.

\begin{lemma}\label{lemma:Thom}
    The homology of the chain complex $D^j_r$ is given by 
    $H_r(D^j_\bullet) = 0$ if $(j,r) \neq (m,m)$ and $H_m(D^m_\bullet) = \bigwedge\nolimits^m \LZ{\rho(\sigma)}$.
\end{lemma}
\begin{proof}
    Consider the fan $\Sigma_\sigma =\{\rho | \rho \text{ subcone of } \rho(\sigma)\}$ in the lattice $\LZ{\rho(\sigma)}$. Since $\rho(\sigma)$ is unimodular, there is a lattice-preserving linear isomorphism between $\LZ{\rho(\sigma)}$ and $\mathbb Z^m$ that sends $\Sigma_\sigma$ to $\Sigma^+_m$ the fan of $\mathbb T^m$.
    The chain complex $D^j_\bullet$ is exactly the chain complex of the Borel-Moore tropical homology of $\mathbb TX_{\Sigma_\sigma}$.
    Thus, the group isomorphism $H_q(D^j_\bullet) = H^{BM}_{j,q}(\mathbb TX_{\Sigma_\sigma}) \simeq H^{BM}_{j,q}(\mathbb T^m)$.
    The Borel-Moore tropical homology $H^{BM}_{j,q}(\mathbb T^m)$ is known to be $\bigwedge\nolimits^m \mathbb Z^m$ if $j=q=m$, and 0 otherwise (use \cite[Example 7.31]{BriefIntro} and apply Poincaré duality, for example).

\end{proof}

For any cone $\rho \in \Sigma$, we fix $u_\rho \in \bigwedge\nolimits^{\dim \rho} \LZ{\rho}$, a volume form of $\LZ\rho$.

\begin{coro}\label{cor:lochom}
    Let $\sigma$ be a compact polyhedron of sedentarity 0 of $Y$ in $\X$ strongly regular at infinity, with a recession cone $\rho(\sigma) \in \Sigma$ of dimension $m$.

    The homology of $C_\bullet^\sigma(Y; \mathcal F_p)$ is given by $H^\sigma_q(Y; \mathcal F_p) = 0$ if $q \neq \dim \sigma$ and
    \[ H_{\dim \sigma}^\sigma(Y; \mathcal F_p) = \{ v \wedge u_{\rho(\sigma)} : v \in \mathcal F_{p- \dim \rho(\sigma)}(\sigma) \}.\]
 
\end{coro}
\begin{proof}

   We have $H^\sigma_q(Y; \mathcal F_p) \simeq \bigoplus_{i+j=p} \mathcal F_i(\sigma_{\rho(\sigma)}) \otimes H_{q+m- \dim \sigma}(D_\bullet^j)$, with $m = \dim \rho(\sigma)$.
   Thus, by Lemma \ref{lemma:Thom}, if $q \neq \dim \sigma$, then $H^\sigma_q(Y; \mathcal F_p)=0$ and $H^\sigma_{\dim \sigma}(Y; \mathcal F_p) \simeq \mathcal F_{p-m}(\sigma_{\rho(\sigma)}) \otimes \bigwedge\nolimits^{m} \LZ{\rho(\sigma)}$.
   Let us make explicit this last isomorphism.
   An element $v \otimes u$ of $\mathcal F_{p-m}(\sigma_{\rho(\sigma)}) \otimes \bigwedge\nolimits^m \LZ{\rho(\sigma)}$ represents the class $s_0(v) \wedge u$ of $H_{\dim \sigma}^\sigma(Y; \mathcal F_p)$,
where $s_0 \colon  \bigwedge\nolimits^{p-m} N_{\rho(\sigma)} \to \bigwedge\nolimits^{p-m} N$ is the section induced by $\mathcal B$ of the projection $\pi_0 \colon \bigwedge\nolimits^{p-m} N_{\rho} \to \bigwedge\nolimits^{p-m} N_{\rho(\sigma)}$.
However, the $p$-vector $s_0(v) \wedge u$ does in fact not depend on the specific section $s_0$.
Indeed, if $m>0$, wedging by $u \in \bigwedge\nolimits^m \LZ{\rho(\sigma)}$ yields 0 on an element of $\LZ{\rho(\sigma)}$ and if $m=0$, the section is unique.

Since the preimage $\pi_0^{-1}(\mathcal F_{p-m}(\sigma_{\rho(\sigma)}))$ is exactly $\mathcal{F}_{p-m}(\sigma)$,
it follows that $H^\sigma_{\dim \sigma}(Y; \mathcal F_p) = \{ v \wedge u : v \in  \mathcal F_{p-m}(\sigma), u \in \bigwedge\nolimits^m \LZ{\rho(\sigma)}\}$.
Using the generator $u_{\rho(\sigma)}$ of the rank-one module $\bigwedge\nolimits^m \LZ{\rho(\sigma)}$, we finally obtain
$H^\sigma_{\dim \sigma}(Y; \mathcal F_p) = \{ v \wedge u_{\rho(\sigma)} : v \in  \mathcal F_{p-m}(\sigma)\}$. 
\end{proof} 

\subsection{A spectral sequence}

Suppose that $\X$ is a tropical toric variety of dimension $n$ and $Y$ is a polyhedral complex in $\X$.

\begin{defi}
    We denote by $Y^k$ the $(n-k)$-skeleton of the polyhedral complex $Y$ in $\X$. It is defined as the subcomplex of $Y \subset \X$ consisting of the polyhedra $\sigma$ such that\\ $\dim \sigma \leq n - k - \sed \sigma$.
\end{defi}
With this definition, if $n - \dim Y \leq k \leq n$, the polyhedral complex $Y^k$ is of codimension $k$ in $\X$.

If $Y$ is strongly regular at infinity in $\X$, the skeleton $Y^k$ is equivalently defined as the closure in $\X$ of the subcomplex of $Y_0$ made of the polyhedra of dimension $k$ or less.  

We may filter $Y$ by its successive skeletons $Y^{n-r}$, $r \geq 0$.
This induces an (ascending) filtration of the cellular complex of tropical homology:
\[ F_r C_{q}(Y; \mathcal F_p) = C_{q}(Y^{n-r}; \mathcal F_p) = \bigoplus_{\substack{\sigma \in Y \text{ compact}\\ \dim \sigma = q \\ \sed \sigma \leq  r -q}} \mathcal F_p(\sigma) \]

For a fixed $p$, the filtration induces a spectral sequence with 0-th page
\[E^0_{r,s} = F_r C_{r+s}(Y; \mathcal F_p)/F_{r-1}C_{r+s}(Y; \mathcal F_p) = \bigoplus_{\substack{\sigma \in Y \text{ compact}\\ \dim \sigma = r+s \\ \sed \sigma =  -s}} \mathcal F_p(\sigma).\]

Suppose $Y$ is strongly regular at infinity in $\X$.
With the notation of the previous section, the complexes of the $0$-th page split as a direct sum of chain complexes:
\[E^0_{r, \bullet} = \bigoplus_{\substack{\sigma \in Y \text{ compact}\\ \dim \sigma = r \\ \sed \sigma =0}} C^\sigma_{\bullet+r}(Y; \mathcal F_p) \]

The first page can thus be expressed:

\begin{align*}
    E^1_{r,s} = \bigoplus_{\substack{\sigma \in Y \text{ compact}\\ \dim \sigma = r \\ \sed \sigma =0}} H^\sigma_{s+r}(Y; \mathcal F_p)
\end{align*}

\begin{coro}\label{cor:SpecSeq}
    If $Y$ is a polyhedral complex strongly regular at infinity in $\X$,
    the  spectral sequence collapses at the second page; more precisely
    $H_{p,q}(Y) = E^2_{0,q}$. 
\end{coro}
\begin{proof}
    Since $Y$ is strongly regular at infinity in $\X$, by Corollary \ref{cor:lochom}, the homology groups $H^\sigma_q(Y; \mathcal F_p)$ are zero for every compact polyhedron $\sigma$ of sedentarity $0$ and $q \neq \dim \sigma$.
    It follows that the first page of the spectral sequence is non-zero only on the $0$-th row.
    By standard result on spectral sequences (see \cite[Exercise 5.2.2]{Weibel}), it follows that the spectral sequence collapses at the second page and the groups of the second page compute the homology of the total space: $H_{p,q}(Y) = E^2_{0,q}$.
\end{proof}

Let us detail how to compute the second page $E^2$. The map $E^1_{r,s} \to E^1_{r-1,s}$ is induced by the boundary map of the complex of the tropical homology.
If $Y$ is strongly regular at infinity in $\X$, the only non-trivial maps are the $E^1_{r,0} \to E^1_{r-1,0}$, and they are induced by the inclusions. 
Precisely, when $\sigma' \subseteq \sigma$ are two polyhedra of sedentarity 0, an element of $H_q^\sigma(Y; \mathcal F_p) = \{ v \wedge u_{\rho(\sigma)} : v \in \mathcal F_{p-\dim \rho(\sigma)}(\sigma) \}$ is also an element of $H_q^{\sigma'}(Y; \mathcal F_p) = \{ v \wedge u_{\rho(\sigma')} : v \in \mathcal F_{p-\dim \rho(\sigma')}(\sigma') \}$.
Indeed, since the cone $\rho(\sigma)$ is unimodular and the cone $\rho(\sigma')$ is one of its subcones, the lattice $\LZ{\rho(\sigma)}$ is a direct summand of $\LZ{\rho(\sigma')}$. 
Denoting $m = \dim \rho(\sigma), ~ m' = \dim \rho(\sigma')$, we have $w \in \bigwedge\nolimits^{m-m'} \LZ{\rho(\sigma)}$ such that $u_{\rho(\sigma)} = w \wedge u_{\rho(\sigma')}$.
Thus, for any $v \in \mathcal F_{p-m}(\sigma)$, the $(p-m')$-vector  $v \wedge w$ is in $\mathcal F_{p-m'}(\sigma) \subset \mathcal F_{p-m'}(\sigma')$, and we have $v \wedge u_{\rho(\sigma)} = v \wedge w \wedge u_{\rho(\sigma')} \in H^{\sigma'}_{q}(Y; \mathcal F_p)$.
It follows that the differential $E^1_{r,s} \to E^1_{r-1,s}$ of the spectral sequence is just the signed sum of the inclusions $H^{\sigma}_{q}(Y; \mathcal F_p) \to H^{\sigma'}_{q}(Y; \mathcal F_p)$.

Recall that $Y_0 \subset Y$ is the polyhedral complex in $\mathbb TX_0 = \mathbb{R}^n$ and thus correspond exactly to all the polyhedron of sedentarity $0$ of $Y$.

\begin{defi}
   The reduced cellular cosheaf $\mathcal G_p$ on $Y_0$ is defined by the group
\begin{align*}
    \mathcal G_p(\sigma) &= 
      \begin{cases}
        \{ v \wedge u_{\rho(\overline \sigma)} : v \in \mathcal F_{p-\dim \rho(\overline \sigma)}(\sigma) \} & \text{if $\overline \sigma$ is compact in $Y$,}\\
        0 &\text{ else,}
      \end{cases}
\end{align*}
for any polyhedron $\sigma$ of $Y_0$. Here the polyhedron $\overline \sigma$ is the closure of $\sigma$ in $Y$.
    The morphism $j_{\sigma, \sigma'}\colon \mathcal G_p(\sigma) \to \mathcal G_p(\sigma')$, for any inclusion of polyhedra $\sigma' \subseteq \sigma$, is the inclusion $\mathcal G_p(\sigma) \subset \mathcal G_p(\sigma')$.
\end{defi}

The map $j_{\sigma, \sigma'}$ is well-defined by the previous discussion.

We have the following description of the tropical homology as a reformulation of Corollary \ref{cor:SpecSeq}.
\begin{theo}\label{th:Ghom}
Let $Y$ be a polyhedral complex strongly regular at infinity in $\X$.
The tropical homology group $H_{p,q}(Y)$ is isomorphic to the $q$-th Borel-Moore homology group $H^{BM}_q(Y_0; \mathcal G_p)$ of the cellular cosheaf $\mathcal G_p$ on $Y_0$.
\end{theo}

Here, it is necessary to use the Borel-Moore homology since we want to take into account the non-compact polyhedra $\sigma$ of $Y_0$ whose closure in $Y$ is compact.

\begin{proof}
    By Corollary \ref{cor:SpecSeq}, the tropical group $H_{p,q}(Y)$ is equal to $E^2_{0,q}$ the homology in degree $q$ of the complex $E^1_{\bullet,0}$.
    By the description of $E^1_{q,0}$ and its differential given above, together with the fact that for each polyhedron $\sigma$ of $Y_0$ the tropical cosheaf group $\mathcal F_p(\sigma)$ of $Y_0$ is the same as the tropical cosheaf group $\mathcal F_p(\sigma)$ of $Y$, the complex $E^1_{\bullet,0}$ identifies with $C^{BM}_\bullet(Y_0; \mathcal G_p)$.

    This gives $H_{p,q}(Y) = H^{BM}_q(Y_0; \mathcal G_p)$.
\end{proof}

\subsection{Tropical varieties}\label{sbsec:tropvar}

We present some standard results concerning tropical hypersurfaces. A more detailed presentation of this theory can be found in \cite{TropBook} and  \cite{BriefIntro}.

\subsubsection{Tropical hypersurfaces and their self-intersections}

A tropical polynomial $f(x)= \max_{m \in M}( x \cdot m+\beta_m)$ defines a tropical hypersurface $Y_0 = V(f)$ in $N_\mathbb R \simeq \mathbb R^n$.

The tropical hypersurface $Y_0$ comes with a rational polyhedral complex dual to a subdivision $\mathcal S(Y_0)$ of the Newton polytope $\Delta(Y_0) := \Conv{m \in M| \beta_m \neq -\infty} \subset M_\mathbb R$ of $f$.
This subdivision is obtained as the projection of the lower faces of 
\[\Conv{(m, -\beta_m)| \beta_m \neq -\infty } \subset M_\mathbb R \times \mathbb R \] on $M_\mathbb R$.
Such subdivisions are called regular subdivision (or sometimes convex or coherent) and the coefficients $\beta_m$ the heights of the regular subdivision.
The hypersurface $Y_0$ induces the structure of a rational polyhedral complex on $N_ \mathbb R$.
Since, for any $1 \leq k \leq n$, the $k$-skelton $Y^{n-k}_0$ of $Y_0$ is also the $k$-skelton of this polyhedral structure on $N_\mathbb R$, we denote it by $Y_0^0$. 
 
\begin{theo}\label{thm:combbij}
    There is an inclusion-reversing bijection $\sigma \to \sigma^*$ between the polyhedra of $Y_0^0$ and the cells of $\mathcal S(Y_0)$ such that $\dim \sigma^* = n - \dim \sigma$
    and the tangent space of $\sigma^*$ is the orthogonal of $T(\sigma)$.
\end{theo}
In particular, the polyhedra of $Y_0^k$ are in bijection with the cells of dimension at least $k$ of $\mathcal S(Y)$.

\begin{Rem}
    A tropical hypersurface, and more generally a tropical variety, is not only the data of a polyhedral complex but also come with a weight function.
    This weight function associates to any facet of polyhedral complex an integer.
    For a hypersurface, the weight of the facet $\sigma$ is given by the lattice length of the dual edge $\sigma^*$.
\end{Rem}

\begin{defi}Let $\Delta$ be a fully dimensional lattice polytope of $M$ and $\Sigma$ be a fan in $N$.
    A tropical hypersurface $Y$ in $\X$ with Newton polytope $\Delta$ is the closure of an affine hypersurface $Y_0 \subset N_\mathbb R$ in $\X$, where $\Delta$ is the Newton polytope of $Y_0$.

    We denote by $Y^0$ the polyhedral structure on $\X$ induced by $Y$.
\end{defi}

In this case, the skeletons $Y^k$ of the hypersurface $Y$ is the underlying polyhedral complex of the tropical $k$-th stable self-intersections of $Y$.
The weight of a facet $\sigma$ of $Y^k$ is then given by the lattice volume of the dual cell $\sigma^*$, that is the Euclidean volume of $\sigma^* \subset T(\sigma^*)$ multiplied by a factor $k!$.

Since fully dimensional, the polytope $\Delta$ has a normal fan $\Sigma(\Delta) \subset N_\mathbb R$.
For a polyhedron $\sigma$ of $Y^0_0$, its recession cone $\rho(\sigma)$ is the cone of $\Sigma(\Delta)$ dual to the smallest face of $\Delta$ containing $\sigma^*$.
Consider a tropical hypersurface $Y$ in $\X$ with $\Sigma$ a subfan of the normal fan of the Newton polytope of $Y$.
 It follows that for any $\rho \in \Sigma$, the stratum $Y_\rho$ is a tropical hypersurface of $\mathbb TX_\rho$ whose dual subdivision $\mathcal S(Y_\rho)$ is given by the restriction of $\mathcal S(Y_0)$ to the face of $\Delta$ dual to the cone $\rho$.
Hence, the bijection of Theorem \ref{thm:combbij} generalizes to a bijection $D : (\sigma^*, \rho) \to \overline{\sigma_\rho}$ between the pairs $(\sigma^*, \rho)$ where $\sigma^*$ is a cell of $\mathcal S(Y_0)$ of dimension at least $k$ and $\rho \in \Sigma$ is dual to a face of $\Delta$ containing $\sigma^*$ and the polyhedra of $Y^k$.
In this context, the strong regularity at infinity is direct:

\begin{lemma}\label{lemma:s+r}
    Let $\Delta$ be a lattice polytope and $\Sigma$ a subfan of the normal fan of $\Delta$.
    Let $Y$ be a tropical hypersurface in $\X$ with Newton polytope $\Delta$.
    If $\Sigma$ is unimodular, then for any $0 \leq k \leq n$, the polyhedral complex $Y^k$ is strongly regular at infinity in $\X$.    
\end{lemma}

\subsubsection{Non-singular tropical varieties}

We review some basic results concerning non-singular tropical varieties. For more details about this topic, and about tropical manifolds more generally, see \cite{BriefIntro}.

\begin{defi}
    A tropical toric variety $\X$ is non-singular when the fan $\Sigma$ is unimodular.
\end{defi}
\begin{Rem}
    This is the same criterion of non-singularity than for the complex toric variety $\mathbb CX_\Sigma$. 
\end{Rem}
Recall a triangulation $\mathcal S$ is said to be unimodular when all the simplices of $\mathcal S$ have lattice volume 1.
\begin{defi}
    A tropical hypersurface $Y_0 \subset N_\mathbb R$ is said non-singular when the dual subdivision $\mathcal S(Y_0)$ is a unimodular triangulation.
    
    A tropical hypersurface $Y$ in a tropical toric variety $\X$ is said torically non-singular if $Y_0 = Y \cap N_\mathbb R$ is non-singular.
\end{defi}

Let $\Sigma$ be a subfan of the normal fan of $\Delta$ and $Y$ be a torically non-singular hypersurface with Newton polytope $\Delta$ in $\X$.
Then for any $\rho \in \Sigma$, the stratum $Y_\rho$ is a non-singular hypersurface of $\mathbb TX_\rho \simeq \mathbb R^m$, since $\mathcal S(Y_\rho)$ is a face of $\mathcal S(Y_0)$.
This is, however, not enough to claim that $Y \subset \X$ is non-singular as the gluing of the strata can produce singularities.
This happens when $Y$ intersects a strata $\mathbb TX_\rho$ where the cone $\rho \in \Sigma$ is not unimodular.
Hence, in this setting, we have the following sufficient criterion. 

\begin{lemma}\label{lemma:nonsingY^k}
    Let $\Delta$ be a lattice polytope and $\Sigma$ a subfan of the normal fan of $\Delta$.
    Let $Y$ be a tropical hypersurface with Newton polytope $\Delta$ in $\mathbb TX_{\Sigma}$ .
    If $Y$ is torically non-singular,
    and each cone $\rho \in \Sigma$ of dimension less than $n-k$ is unimodular,
    then the tropical self-intersection $Y^k$ is non-singular.
\end{lemma}

Non-singular tropical varieties enjoy additional constraints on their topical homologies:
\begin{theo}[Tropical Poincaré duality {\cite[Theorem 5.3]{TropDual}}]\label{thm:TropDual}
    Let $Y$ be a non-singular tropical variety of dimension $n$.
    Then, there are group isomorphisms $H_{p,q}(Y) \simeq H_c^{n-p,n-q}(Y)$ and $H_{p,q}^{BM}(Y) \simeq H^{p,q}(Y)$.
\end{theo}

\subsection{Proof of the heredity theorem \ref{thm:heredity}}
Recall we denote by $Y^0$ the polyhedral structure on $\X$ induced by the hypersurface $Y$ of $\X$.
The goal of this subsection is to prove the heredity theorem:

\begin{theo*}[Heredity theorem \ref{thm:heredity}]
    Let $\Delta$ be a lattice polytope and $\Sigma$ be a subfan of the normal fan of $\Delta$. 
    Let $Y$ be a torically non-singular tropical hypersurface with Newton polytope $\Delta$ of the non-singular tropical toric variety $\X$ associated to $\Sigma$.
    Then, for all $0 \leq k \leq n$, \[H_{p,q}(Y^k) = H_{p,q}(\X) \text{, for } p+q<\dim(Y^k).\]
\end{theo*}

The structure of the tropical cosheaf of a non-singular hypersurface $Y$ and its skeleton $Y^k$ is especially easy to describe since they are locally equivalent to the standard tropical $k$-plane $\Sigma^k_n$:

\begin{lemma}\label{dimF}
    Let $\Delta$ be a lattice polytope and $\Sigma$ a subfan of the normal fan of $\Delta$.
    Let $Y$ be a torically non-singular tropical hypersurface of the non-singular toric variety $\mathbb TX_{\Sigma}$ with Newton polytope $\Delta$.
    Then, for $0 \leq k \leq n = \dim \X$ and $\sigma$ be polyhedra of $Y^k$ of dimension $q$ and sedentarity $\rho$, the abelian group $\mathcal F_p(\sigma)$ is free of rank
    \[ \rk \mathcal F_p(\sigma) = \binom{n-\dim \rho}{p} - \sum_{l=0}^{k-1} \binom{n -\dim \rho - \dim \sigma}{l}\binom{\dim \sigma}{p +\dim \sigma + \dim \rho +l-n}.\]
    In particular, for any $p \leq n-k-q-\dim \rho$,
    \[ \mathcal F_p(\sigma) = \bigwedge\nolimits^p N_\rho.\]
\end{lemma}

\begin{proof}
This is shown in Lemma 2.3 of \cite{brugalle2024combinatorial} in the dual case of triangulation for coefficients in $\mathbb Z /2 \mathbb Z$. Since $\mathcal F_p(\sigma)$ is a free module, the result is the same for coefficients in $\mathbb Z$.
\end{proof}

\begin{proof}[Proof of Theorem \ref{thm:heredity}]

    For a polyhedron $\sigma$ of sedentarity $\rho$ of $\X$, the tropical cosheaf group $\mathcal F_p(\sigma)$ of $\X$ is $\bigwedge\nolimits^p N_\rho$, where $\rho$ is the sedentarity of $\sigma$.
    By Lemma \ref{dimF}, the tropical cosheaf group $\mathcal F_p(\sigma)$ of $Y^k$ is also $\bigwedge\nolimits^p N_\rho$, for any polyhedra $\sigma$ of sedentarity $0$ such that\\ $\dim \sigma + p \leq n - k - \dim \rho = \dim(Y^k) - \dim \rho$. 
    In particular, considering the polyhedra of sedentarity 0, it follows that the reduced cosheaves $\mathcal G_p$ of $Y^k_0$ and $(\X)_0$ coincides on polyhedra of dimension $n-k-p$ and less.
 Thus, the chain complexes
 \[C_{n-k-p}(Y^k_0; \mathcal G_p) \to \cdots \to C_{1}(Y^k_0; \mathcal G_p) \to C_{0}(Y^k_0; \mathcal G_p) \to 0\]
 and
 \[C_{n-k-p}((\X)_0; \mathcal G_p) \to \cdots \to C_{1}((\X)_0; \mathcal G_p) \to C_{0}((\X)_0; \mathcal G_p) \to 0\] coincide.
Taking the homology thus leads to the same group: $H_{q}(Y^k_0; \mathcal G_p) = H_q((\X)_0; \mathcal G_p)$ for $q<n-k-p = \dim(Y^k) -p$.
The conclusion of the theorem then follows from Theorem \ref{th:Ghom}, since both $Y^k$ and $\X$ are strongly regular at infinity in $\X$ by Lemma \ref{lemma:s+r}.
\end{proof}

\subsection{Computation of $H_{p,0}$}

In this subsection, we compute the tropical homology groups $H_{p,0}(\X)$ of tropical toric varieties $\X$. With the heredity theorem \ref{thm:heredity}, we then deduce the value of the corresponding tropical homology group of hypersurfaces and their skeletons.

\begin{defi}
    Let $\Sigma$ be a fan with lattice $N$.
    For $p \geq 1$, we define $A^p_{\Sigma}$ as the submodule of $\bigwedge\nolimits^p N$ generated by the $p$-vectors of the form $u \wedge v$ with $u$ a ray generator of $\Sigma$ and $v \in \bigwedge\nolimits^{p-1} N$.
\end{defi}

\begin{prop}\label{prop:cohom_c}
    Let $N$ be an $n$-dimensional lattice, and
    $\Sigma$ be a fan with lattice $N$.
    Then, for any $p \leq n-1$,
    \[H^{p,n}_c(\X) \simeq (\bigwedge\nolimits^{n-p} N )/A^{n-p}_{\Sigma}.\]
\end{prop}
\begin{proof}
    We use the toric polyhedral structure of $\mathbb TX_\Sigma$ to compute its tropical cohomology with compact supports.
    Observe that for a face $\sigma$ corresponding to the stratum associated to $\rho \in \Sigma$,  we have:
    $\mathcal F^p(\sigma) = \Hom(\mathcal F_p(\sigma), \mathbb Z) = \Hom(\bigwedge\nolimits^p (N/\LZ \rho), \mathbb Z) = \bigwedge\nolimits^p \Hom(N/ \LZ \rho, \mathbb Z) = \bigwedge\nolimits^p \LZ \rho^\perp$.
    Thus,
    \[ C_c^q(\X; \mathcal F^p) = \bigoplus_{\dim \sigma = q} \mathcal F^p(\sigma) = \bigoplus_{\dim \rho = n-q} \bigwedge\nolimits^p \LZ \rho^\perp. \]

    Thus, the group is always $C_c^n(\X; \mathcal F^p) = \bigwedge\nolimits^p M$, with $M$ the dual lattice of $N$, and $C_c^{n-1}(\X; \mathcal F^p) = \bigoplus_{i=1}^l \bigwedge\nolimits^p u_i^\perp$ where $u_1, \ldots, u_l$ are the ray generators of $\Sigma$.
    The codifferential $C_c^{n-1}(\X; \mathcal F^p) \to C_c^n(\X; \mathcal F^p)$ is the signed sum of the inclusions $u_i^\perp \hookrightarrow M$.
    Now fix a volume form $\omega$ of $M$, that is to say a generator of $\bigwedge\nolimits^n M$. It induces the Hodge isomorphism:
    \[ \star_N \colon \bigwedge\nolimits^p N \to \bigwedge\nolimits^{n-p} M, ~~~ v \mapsto \star_N v := \omega( - \wedge v). \]
    Since $u_i$ is primitive, the $(n-1)$-form $\omega(-\wedge u_i)$ defines a volume form of $u_i^\perp$. 
    Thus, we have additional Hodge isomorphisms given by
    \[ \star_{u_i} \colon \bigwedge\nolimits^p (N/u_i \mathbb Z) \to \bigwedge\nolimits^{n-1-p} u_i^\perp, ~~~ [v] \mapsto \star_{u_i} [v] := \omega( - \wedge v \wedge u_i). \]
    Here $[v]$ is the reduction of $v \in \bigwedge\nolimits^p N$ in the quotient $N/u_i \mathbb Z$.
    Thus, we obtain the following commutative diagram:
    \[\begin{tikzcd}
	{\bigwedge\nolimits^p u_i^\perp} && {\bigwedge\nolimits^p M} \\
	\\
	{\bigwedge\nolimits^{n-1-p} (N/u_i \mathbb Z)} && {\bigwedge\nolimits^{n-p} N}
	\arrow[hook, from=1-1, to=1-3]
	\arrow["{\star_{u_i}}", "{\simeq}"', from=3-1, to=1-1]
	\arrow["- \wedge u_i", from=3-1, to=3-3]
	\arrow["{\star_N}"', from=3-3, to=1-3, "{\simeq}"]
\end{tikzcd}\]
where $- \wedge u_i \colon \bigwedge\nolimits^{n-1-p} N/u_i \mathbb Z \to \bigwedge\nolimits^{n-p} N$ sends $[v]$ to $v \wedge u_i$ (this is well-defined since $u_i \wedge u_i =0$).
Thus, the cokernel of the coboundary map $C_c^{n-1}(\X; \mathcal F^p) \to C_c^n(\X; \mathcal F^p)$ is isomorphic to the quotient of  $\bigwedge\nolimits^{n-p} N$ by $A^{n-p}_\Sigma = \{\sum_{i=1}^l v_i \wedge u_i| v_i \in \bigwedge\nolimits^{n-p-1} N\}$.
\end{proof}

\begin{lemma}\label{lemma:trivA}
    Let $N$ be a $n$-dimensional lattice, and
    $\Sigma$ be a fan with lattice $N$.
    Suppose $\Sigma$ contains a unimodular cone of dimension $d$.
    Then, for any $p \geq n-d+1$, we have $A^p_{\Sigma} = \bigwedge\nolimits^p N$.
\end{lemma}
\begin{proof}
    The ray generators $u_1, \dots u_d$ of the unimodular $d$-cone of $\Sigma$ can be completed in a basis $(u_1, \ldots u_n)$ of $N$.
    A basis of $\bigwedge\nolimits^p N$ is given by the $u_{i_1} \wedge u_{i_2} \wedge \cdots \wedge u_{i_p}$ for $1 \leq i_1 < \cdots < i_p \leq n$. But since $p > n-d$, we necessarily have $i_1 \leq d$ and, writing $v = u_{i_2} \wedge \cdots \wedge u_{i_p} \in \bigwedge\nolimits^{p-1} N$, we have $u_{i_1} \wedge u_{i_2} \wedge \cdots \wedge u_{i_p} = \pm v \wedge u_{i_1}$ is in $A^p_{\Sigma}$.
    This shows that $A^p_{\Sigma} = \bigwedge\nolimits^p N$.
\end{proof}

\begin{coro}\label{cor:Hp0}
    Let $\Delta$ be a lattice polytope and $\Sigma$ be a unimodular subfan of the normal fan of $\Delta$. 
    Let $Y$ be a non-singular tropical hypersurface in the tropical toric variety $\X$, with Newton polytope $\Delta$.
    Let $Y^k$ be the $k$-th tropical self-intersection of $Y$. 
    Then, for each $0 p< \dim(Y^k)$,
    \[H_{p,0}(Y^k) = (\bigwedge\nolimits^p N)/ A^p_{\Sigma}.\]
    In particular, if $\Sigma$ has a cone of dimension $d$,  we have $H_{p,0}(Y^k) =0$, for $n-d+1 \leq p < \dim(Y^k)$.
\end{coro}

\begin{proof}
    Since $\Sigma$ is unimodular, the tropical toric variety $\X$ is non-singular, so tropical Poincaré duality applies. 
    Thus, the group isomorphism $H_{p,q}(\X) \simeq H^{p,q}_c(\X)$.
    Combined with the heredity theorem \ref{thm:heredity} and previous proposition \ref{prop:cohom_c}, we obtain:
    $H_{p,0}(Y^k) = H_{p,0}(\X) = H^{n-p,n}_c(\X) = (\bigwedge\nolimits^p N) / A^p_{\Sigma}$.
    With Lemma \ref{lemma:trivA}, since all cones of $\Sigma$ are unimodular, we obtain for $p \geq n-d+1$,
    \[H_{p,0}(Y^k) = \bigwedge\nolimits^p N / \bigwedge\nolimits^p N =0.\]
\end{proof}

We apply our results in the case of compact non-singular hypersurfaces.
Let $Y$ be a non-singular hypersurface of $\X$, where $\Sigma$ is the normal fan of the full dimensional Newton polytope $\Delta \subset M_{\mathbb R} \simeq \mathbb R^n$.
Since $Y$ does not intersect the strata of sedentarity $n$ of $\X$, the hypersurface $Y$ is also a subvariety of $\mathbb TX_{\Sigma^{<n}}$ where $\Sigma^{<n}$ is the fan of the cones of dimension less than $n$ of $\Sigma$. 
In order to have $Y$ non-singular, we have must have $\Sigma^{<n}$ unimodular.
In this case, by the Corollary \ref{cor:Hp0}, the tropical homology group $H_{p,0}(Y)$ is $\mathbb Z$ when $p=0$, and $0$ when $p \geq 2$.
It remains to determine $H_{1,0}(Y) = N / A^1_{\Sigma}$.
Since $\Sigma$ contains cones of dimension $n$, the sublattice $A^1_{\Sigma}=A^1_{\Sigma^{<n}}$ of $N$ is full rank.
It follows that $H_{1,0}(Y)$ is either $0$ or a torsion group.
In the following examples, we show that torsion indeed appears for some tropical hypersurfaces.

\begin{Ex}
    Let $m$ be an odd positive integer and $u_1=(1,0,0), u_2=(0,1,0), u_3 = (1,-1,m)$ and $u_4 = (-2,-2,-m)$ vectors of $N=\mathbb Z^3$.
Consider $\Sigma = \Sigma^a_m$ the fan consisting of the cones generated by three or less of vectors of $\{u_1, u_2, u_3, u_4\}$.
We compute $A_\Sigma^1 =\{(x,y,mz)| x,y,z \in \mathbb Z\} \subset \mathbb Z^3$ and the subfan $\Sigma^{\leq 2}$ of cones of dimension two or less is unimodular.
The fan $\Sigma^{a}_m$ is the normal fan of the tetrahedron $T_m$ of $\mathbb R^3$ with vertices $(0,0,0), (0,0,3), (0,m,1)$ and $(3m,0,-3)$.
It follows that, for any non-singular hypersurface $Y$ in $\X$, with Newton polytope $T_m$ (or one of its dilations), the tropical homology group is $H_{1,0}(Y) = \mathbb Z / m \mathbb Z$.

\end{Ex}

\begin{Ex}
    Let $m$ be a positive integer and $u_1=(0,0,1), u_2=(0,1,0)$ and  $u_3 = (m,-1,1)$ vectors of $N=\mathbb Z^3$.
Consider $\Sigma = \Sigma^{b}_{m}$ the fan consisting of the eight maximal cones generated by $\{\epsilon_1 u_1, \epsilon_2 u_2, \epsilon_3 u_3\}$ for any $(\epsilon_1, \epsilon_2, \epsilon_3) \in \{\pm1\}^3$.
We compute $A_\Sigma^1 =\{(mx,y,z)| x,y,z \in \mathbb Z\} \subset \mathbb Z^3$ and the subfan $\Sigma^{\leq 2}$ is unimodular.
The fan $\Sigma^{b}_{m}$ is the normal fan of the parallelepiped $P_{m}$ of $\mathbb R^3$ with vertices $(0,0,0), (1,0,0), (1,m,0), (2,m,0), (-1,0,m), (0,0,m), (0,m,m)$ and $(1,m,m)$.
It follows that, for any non-singular hypersurface $Y$ in $\X$, with Newton polytope $P_{m}$ (or one of its dilations), the tropical homology group is $H_{1,0}(Y) = \mathbb Z / m \mathbb Z$.

\end{Ex}

The last examples prove Proposition \ref{prop:h10tor}.

\section{Enriques surfaces}

In this section, we describe some Enriques surfaces as complete intersections in a toric variety.
We then use this description to define tropical Enriques surfaces and compute their tropical homology.
This provides another example of tropical varieties with torsion in their tropical homology.
The construction presented here borrows ideas from \cite{Bolognese2017}.

In a second time, we construct real maximal Enriques surfaces via combinatorial patchworking from tropical Enriques surfaces.

\subsection{Complex Enriques surfaces}

A complex Enriques surface $\mathbb C \mathcal Y$ is a non-singular complex projective surface with irregularity $q = h^{1,0}(\mathbb C \mathcal Y)=0$ and whose canonical bundle $K_{\mathbb C \mathcal Y}$ is a non-trivial line bundle of order $2$.
We present in the following table the integral singular homology groups and the Hodge diamond of a complex Enriques surface (\cite[Section 1.4]{EnriquesI}):

\begin{center}
    \begin{tabular}{|cc|ccccccc|}
\hline
                      & &  & & $q=0$ & & $p=0$ & &\\
  $H_0(\mathbb C \mathcal Y) =$ & $\mathbb Z$& & $q=1$ & &  1 & & $p=1$ &\\
  $H_1(\mathbb C \mathcal Y) =$ & $\mathbb Z/ 2\mathbb Z$ & $q=2$& & 0 &  &  0 & & $p=2$\\
  $H_2(\mathbb C \mathcal Y) =$ & $\mathbb Z^{10} \bigoplus \mathbb Z/2\mathbb Z$ & & 0 & & 10 & & 0 &\\
  $H_3(\mathbb C \mathcal Y) =$ & $0$ & & & 0 & &  0 & &\\
  $H_4(\mathbb C \mathcal Y) =$ & $\mathbb Z$ & & & & 1 & & & \\
\hline
\end{tabular}
\end{center}
Also note that the signature of a complex Enriques surface is $\sigma(\mathbb C \mathcal Y) = -8$.
An important topological feature of complex Enriques surfaces is the presence of $2$-torsion in its integral homology
\[ H_1(\mathbb C \mathcal Y) \simeq \mathbb Z/2\mathbb Z.\]
In particular, the non-singular surface $\mathbb C \mathcal Y$ is not simply connected.

In this subsection we describe a construction of some Enriques surfaces as a complete intersection in a singular toric variety.
This description will be used in the next section in order to define tropical Enriques surfaces.

For $1 \leq i \leq 6$, let $F_i = a_i X_0^2 + b_i X_1^2 + c_i X_2^2 + d_i X_0 X_1 + e_i X_0 X_2 +f_i X_1 X_2$ be a complex homogeneous quadratic polynomial on three variables.
Consider the subvariety $\mathbb C \widetilde{\mathcal Y}$ of $\mathbb CP^5$ defined by the three equations
\[Q_i(z) := F_i(z_0,z_1,z_2)+F_{i+3}(z_3, z_4, z_5) =0, ~~~i=1,2,3.\]

\begin{prop}[{\cite[Exemple VIII.8]{Beauville}}]\label{prop:K3}
    When the variety $\mathbb C \widetilde{ \mathcal Y}$ is a smooth complete intersection, then it is a K3 surface.
\end{prop}

Consider the involution $\tau \colon \mathbb CP^5 \to \mathbb CP^5$ defined by $\tau [z_0:z_1:z_2:z_3:z_4:z_5] = [z_0:z_1:z_2:-z_3:-z_4:-z_5]$.
The fixed points of $\tau$ are the two planes $\mathcal P = {z_0=z_1=z_2=0}$ and $\mathcal P' = {z_3=z_4=z_5=0}$.
If the conics $F_1, F_2, F_3$ (respectively $F_4, F_5, F_6$) have no common zero (which happens generically), then the surface $\mathbb C \widetilde{\mathcal Y}$ do not intersect $\mathcal P \cup \mathcal P'$ and $\tau$ acts freely on $\mathbb C \widetilde{\mathcal Y}$.
The quotient of a K3 surface by fixed-point-free involution is an Enriques surface.

Hence, for a generic choice of the $F_i$,
the quotient $\mathbb C \mathcal Y = \mathbb C \widetilde{\mathcal Y}/\tau$ is an Enriques surface.

Conversely, every complex Enriques surface is birationally isomorphic to the quotient obtained from such complete intersection (\cite{Cossec83, Verra83}).

Recall the dense torus $(\mathbb{C}^*)^5$ of $N' = \mathbb Z^5$ embedded in $\mathbb CP^5$ by $(z_1, \ldots, z_5) \mapsto [1:z_1: \cdots :z_5]$.
On the dense torus, the involution $\tau$ is given by multiplication by $(1,1,-1,-1,-1)$.
Thus, according to Example \ref{ex:quotient}, the quotient $\mathbb CP^5$ by $\tau$ is the toric variety $\mathbb CX_{\Sigma_5'}$ where $\Sigma_5'$ is fan $\Sigma_5$ view in the lattice $N=\mathbb Z^5+u\mathbb Z$ with $u=\frac{1}{2}(0,0,1,1,1)$.
The dual lattice of $N$ is 
\[ M=\{v \in M' | v_3+v_4+v_5 =0 \mod 2 \} \subset M' \simeq \mathbb Z^5,\]
where the coordinates on $M'$ are given by the dual of the canonical basis of $N' = \mathbb Z^5$.
A basis $\mathcal B_M$ of $M \subset M'$ is given by 
\[(1,0,0,0,0),~ (0,1,0,0,0),~ (0,0,0,1,-1),~ (0,0,1,0,-1),~ (0,0,0,0,2).\]
The basis $\mathcal B_M$ induces coordinates $w$ for the torus of $\mathbb CP^5/\tau$. 
On the quotient torus, the image of the hypersurface $Q_i=0$ is given by the Laurent polynomial:
\begin{multline*}
\widehat Q_i(w) := a_i + b_i w_1^2 + c_i w_2^2 + d_i w_1 +e_i w_2 +f_i w_1 w_2 \\
+ a_{i+3} w_4^2 w_5 + b_{i+3} w_3^2 w_5 + c_{i+3} w_5 + d_{i+3} w_3 w_4 w_5 + e_{i+3} w_4 w_5 + f_{i+3} w_3 w_5 = 0
\end{multline*}

Hence, the Enriques surface $\mathbb C \mathcal Y$ is defined as the complete intersection of the three hypersurfaces $\widehat Q_i =0$ in $\mathbb CP^5/\tau$.

In the basis $\mathcal B_M$, the Newton polytope $\Delta$ of $\widehat{Q}_i$ is a simplex with vertices 
\begin{multicols}{2}
    \begin{itemize}
    \item $\alpha_1 = (0,0,0,0,0)$
    \item $\alpha_2 = (2,0,0,0,0)$
    \item $\alpha_3 = (0,2,0,0,0)$
    \item $\alpha_4 = (0,0,0,0,1)$
    \item $\alpha_5 = (0,0,2,0,1)$
    \item $\alpha_6 = (0,0,0,2,1)$.
    \end{itemize}
\end{multicols}

In the following, we use the notation $[v_0, \ldots, v_n]$ to denote
the simplex with vertices $v_0, \ldots, v_n$ (it is then supposed that the $v_0, \ldots, v_n$ are affinely independent).
Thus, the Newton polytope $\Delta$ is $[\alpha_1, \alpha_2, \alpha_3, \alpha_4, \alpha_5, \alpha_6]$.
This polytope $\Delta$ is the combinatorial join $P_1 \star P_2$ with
$P_1 = [\alpha_1, \alpha_2, \alpha_3]$ and $P_2 = [\alpha_4, \alpha_5, \alpha_6]$. In other words, the simplex $\Delta$ is the convex hull of $P_1 \cup P_2$ and the lattice points of $\Delta$ are exactly the lattice points of $P_1$ and $P_2$. 
The simplex $\Delta$ contains 12 lattice points of $M$ (denoted $\alpha_1, \cdots, \alpha_{12}$ on the Figure \ref{fig:triang}) corresponding to the 12 monomials appearing in $\widehat Q_i$.
More precisely, in $M$ with basis $\mathcal B_M$, the simplex $\Delta$ is the Newton polytope of a generic polynomial of the form $\widehat Q_i$.
The 12 lattice points of $\Delta$ are represented in Figure \ref{fig:triang}.

In the dual basis $\mathcal B_N$ of $\mathcal B_M$, the fan $\Sigma =\Sigma_5'$ of $\mathbb CP^5/\tau$ is given by the cones generated by any five or less of the six following vectors:
\begin{multicols}{2}
    \begin{itemize}
    \item $u_1 = (-1,-1,0,0,-2)$
    \item $u_2 = (1,0,0,0,0)$
    \item $u_3 = (0,1,0,0,0)$
    \item $u_4 = (0,0,-1,-1,2)$
    \item $u_5 = (0,0,1,0,0)$
    \item $u_6 = (0,0,0,1,0)$
\end{itemize}
\end{multicols}

We also make the following direct computations:
\begin{lemma}\label{lemma:fanproperty}
    \begin{itemize}
        \item $A_\Sigma^1 = \{(x_1, x_2, x_3, x_4, 2x_5)| x_i \in \mathbb Z, i= 1, \ldots, 5\} \subset N \simeq \mathbb Z^5$.
        \item  The cones of $\Sigma$ are unimodular unless they contain one of the two 3-dimensional cones generated respectively by $\{u_1, u_2, u_3\}$ and $\{u_4, u_5, u_6\}$.
    \end{itemize}
\end{lemma}

The singular locus of $\mathbb CX_\Sigma$, that is the union of the orbits associated to non-unimodular cones, is exactly the image of fixed points $\mathcal P$ and $\mathcal P'$ in the quotient $\mathbb CP^5 \to \mathbb CX_\Sigma$.

Hence, we have the following intrinsic description of Enriques surfaces:

\begin{prop}\label{prop:EnriquesEqs}
    The smooth complete intersection of three hypersurfaces $H_1, H_2, H_3$ in $\mathbb CX_\Sigma$ with Newton polytope $\Delta$, not intersecting the singular locus of $\mathbb CX_\Sigma$, is an Enriques surface.
\end{prop}
\begin{proof}
    The hypersuface $H_i$ is given by the vanishing of a polynomial $\widehat{Q_i}$ in $\mathbb CX_\Sigma$. It follows that $H_i$ is the image of $Q_i=0$ in $\mathbb{C}P^5$ by the quotient map $\pi \colon \mathbb CP^5 \to \mathbb CX_\Sigma$. Since $\pi$ is an unramified double cover away from the singular locus of $\mathbb CX_\Sigma$, the intersection of the $Q_i=0$ is also a smooth complete intersection and hence defines a K3 surface $\mathbb C \mathcal Y$ by Proposition \ref{prop:K3}.
    Since the fixed points of $\tau$ are sent on the singular locus of $\mathbb CX_\Sigma$ by $\pi$, the involution $\tau$ acts without fixed points on $\mathbb C \mathcal Y$, and the quotient $H_1 \cap H_2 \cap H_3$ is an Enriques surface.
\end{proof}

\subsection{Tropical Enriques surface}\label{TropEnri}

\subsubsection{Description of tropical Enriques surface}

In this subsection we define a tropical surface and show it corresponds to the tropicalization of a family of complex Enriques surfaces.

Consider the tropical polynomial $f(x) = \max_{1 \leq i \leq 12} \left( x \cdot \alpha_i + \beta(\alpha_i)\right)$ with \begin{align*}
    \beta(\alpha_i) &= 
      \begin{cases}
        1, & 1 \leq i \leq 6 \\
        0, & 7 \leq i \leq 12
      \end{cases}.
\end{align*}
We denote by $Y_0$ the associated tropical hypersurface in $N_\mathbb R$.
We describe the dual subdivision of the hypersurface $Y_0$ with Newton polytope $\Delta$.

Since $\Delta = P_1 \star P_2$ is a join, there is a nice description of the subdivision of $\Delta$:
all subdivisions of $\Delta$ are joins $\mathcal S_1 \star \mathcal S_2 = \{\sigma_1 \star \sigma_2| \sigma_1 \in \mathcal S_1, \sigma_2 \in \mathcal S_2\}$ where $\mathcal S_1$ (resp. $\mathcal S_2$) is a subdivision of $P_1$ (resp. $P_2$). 
Additionally, all regular unimodular triangulations of $\Delta$ are the joins of regular unimodular triangulations of $P_1$ and $P_2$ 
See \cite[Section 4.2.1]{de2010triangulations} for more details on triangulations of joins.

The dual subdivision of the tropical hypersurface $Y_0$ in $N_\mathbb R$ is the regular unimodular \linebreak triangulation $\mathcal T = \mathcal T_1 \star \mathcal T_2$, where $\mathcal T_1$ and $\mathcal T_2$ are represented on Figure \ref{fig:triang} (in white, we show the coefficients $\beta(\alpha_i)$).

\begin{figure}
    \centering
    \begin{subfigure}[t]{0.45\textwidth}

    \begin{asy}size(7cm);

defaultpen(3pt+fontsize(20pt));
pen p2=fontsize(17pt)+white;

draw((0,0)--(2.5,0), grey+1pt, ArcArrow());
label("$x_1$", (2.4,0), S, grey);

draw((0,0)--(0,2.5), grey+1pt, ArcArrow());
label("$x_2$", (0,2.4), W, grey);

draw((0,0)--(2,0)--(0,2)--cycle);
draw((1,0)--(0,1)--(1,1)--cycle);

dot((0,0));
label("$\alpha_1$", (0,0), N+E);
label("$0$", (0,0), p2);

dot( (2,0));
label("$\alpha_2$", (2,0), N+E);
label("$0$", (2,0), p2);

dot((0,2));
label("$\alpha_3$", (0,2), N+E);
label("$0$", (0,2), p2);

dot((1,0));
label("$\alpha_7$", (1,0), N+E);
label("$1$", (1,0), p2);

dot((0,1));
label("$\alpha_8$", (0,1), N+E);
label("$1$", (0,1), p2);

dot((1,1));
label("$\alpha_9$", (1,1), N+E);
label("$1$", (1,1), p2);
    \end{asy}

    \caption{Triangulation $\mathcal T_1$ in the\\ plane $x_3=0, x_4=0, x_5=0$}
    \end{subfigure}
    \begin{subfigure}[t]{0.45\textwidth}
        \begin{asy}size(7cm);

defaultpen(3pt+fontsize(20pt));
pen p2=fontsize(17pt)+white;

draw((0,0)--(2.5,0), grey+1pt, ArcArrow());
label("$x_3$", (2.4,0), S, grey);

draw((0,0)--(0,2.5), grey+1pt, ArcArrow());
label("$x_4$", (0,2.4), W, grey);

draw((0,0)--(2,0)--(0,2)--cycle);
draw((1,0)--(0,1)--(1,1)--cycle);

dot((0,0));
label("$\alpha_4$", (0,0), N+E);
label("$0$", (0,0), p2);

dot((2,0));
label("$\alpha_5$", (2,0), N+E);
label("$0$", (2,0), p2);

dot((0,2));
label("$\alpha_6$", (0,2), N+E);
label("$0$", (0,2), p2);

dot((1,0));
label("$\alpha_{10}$", (1,0), N+E);
label("$1$", (1,0), p2);

dot((0,1));
label("$\alpha_{11}$", (0,1), N+E);
label("$1$", (0,1), p2);

dot((1,1));
label("$\alpha_{12}$", (1,1), N+E);
label("$1$", (1,1), p2);
        \end{asy}
        \caption{Triangulation $\mathcal T_2$ in the\\ plane $x_1=0, x_2=0, x_5=1$}

    \end{subfigure}
    \caption{Triangulation $\mathcal T$ of $\Delta$}
    \label{fig:triang}
\end{figure}

Let $Y$ be the tropical hypersurface of $\X$ defined as the closure of $Y_0 \subset N_\mathbb R$ in $\X$.
We denote by $Y^3$ the tropical stable self-intersection $Y \cap_{st} Y \cap_{st} Y$. It corresponds to the polyhedral complex defined by the 2-skeleton of $Y$ equipped with weight 1 on the facets.

\begin{lemma}
    The tropical surface $Y^3$ is non-singular.
\end{lemma}
\begin{proof}
    As the triangulation $\mathcal T$ is unimodular, the tropical hypersurface is torically non-singular.
    By Lemma \ref{lemma:fanproperty}, all the cones of dimension two are unimodular.
    Thus, by Lemma \ref{lemma:nonsingY^k}, the tropical variety $Y^3$ is non-singular.
\end{proof}

\begin{theo}
    The tropical surface $Y^3$ in $\X$ is the tropicalization of a family of Enriques surface in $\mathbb CX_\Sigma$.
\end{theo}

For this reason, we refer to $Y^3$ as a tropical Enriques surface.

\begin{proof}

Consider the 1-parameter family of polynomials:
 \begin{multline*}
\widehat Q_{t,i}(w) := a_i + b_i w_1^2 + c_i w_2^2 + d_i t w_1 +e_i t w_2 +f_i t w_1 w_2 \\
+ a_{i+3} w_4^2 w_5 + b_{i+3} w_3^2 w_5 + c_{i+3} w_5 + d_{i+3} t w_3 w_4 w_5 + e_{i+3} t w_4 w_5 + f_{i+3} t w_3 w_5,
\end{multline*}
with $a_i, \ldots, f_i \in \mathbb C^*$, $i=1,2,3$.
For each $i$, the tropicalization of $H_{t,i} = \{ \widehat Q_{t,i} = 0\} \subset (\mathbb C^*)^5$ is $Y_0$.

As $Y$ is the closure of $Y_0$ in $\X$, the hypersurface $Y$ is the tropicalization of the closure $\overline{H_{i,t}}\subset \mathbb CP^5/\tau = \mathbb CX_\Sigma$, for each $i$ (\cite[Corollary 6.2.15]{TropBook}).

For a generic choice of coefficients,  the three hypersurfaces $\overline H_{t,1}, \overline H_{t,2}, \overline H_{t,3}$ intersect in an Enriques surface, by Proposition \ref{prop:EnriquesEqs}, and the tropicalization of their intersection is $Y \cap_{st} Y \cap_{st} Y = Y^3$, by (\cite[Theorem 3.6.1]{TropBook}).

Hence, the tropical surface $Y^3$ is the tropicalization of a family of Enriques surfaces.

\end{proof}

\subsubsection{Tropical homology}

In this section we compute the tropical homology of $Y^3$.

\begin{prop}\label{EnriTropHom}
    The tropical homology groups of the tropical Enriques surface $Y^3$ are given in Table \ref{tab:hodgeY2}.
\end{prop}

\begin{table}
    \centering
     \begin{tabular}{cccccccccccc}
        & & $q=0$ & & $p=0$ & &\\
   & $q=1$ & &  $\mathbb Z$ & & $p=1$ &\\\noalign{\smallskip\smallskip}
  $q=2$& & 0 &  &  $\mathbb Z/2\mathbb Z$ & & $p=2$\\\noalign{\smallskip\smallskip}
  & 0 & & $\mathbb Z^{10} \oplus \mathbb Z/2\mathbb Z$ & & 0 &\\\noalign{\smallskip\smallskip}
  & & 0 & &  0 & &\\\noalign{\smallskip\smallskip}
  & & & $\mathbb Z$ & & & \\\noalign{\smallskip\smallskip}
 \end{tabular}
 \caption{Tropical homology groups of $Y^3$}
 \label{tab:hodgeY2}
\end{table}

First, we count the different polyhedra of $Y^3$ in $\X$.
This count is equivalent to counting the faces of the dual subdivision $\mathcal T$ of $Y$.
Indeed, polyhedra of $Y$ of sedentarity 0 of dimension $d$ are in bijection with simplices of dimension $5-d$ of $\mathcal T$.
Moreover, since $\Sigma$ is the normal fan of the Newton polytope $\Delta$, the Newton polytope of $Y_\rho$ is the face of $\Delta$ dual to the cone $\rho \in \Sigma$.
It follows that the number of polyhedra of positive sedentarity of $Y$ is given by counting the simplices on the faces of $\Delta$.
The $2$-skeleton $Y^3$ of $Y$ corresponds to the polyhedra $\sigma$ of $Y$ such that $\dim \sigma + \sed \sigma \leq 2$. 

For $\mathcal T = \mathcal T_1 \star \mathcal T_2$, the simplices are joins $\sigma_1 \star \sigma_2$ where $\sigma_1 \in \mathcal T_1$ and $\sigma_2 \in \mathcal T_2$, and we have $\dim(\sigma_1 \star \sigma_2) = \dim \sigma_1 + \dim \sigma_2 +1$.
From the fact that $\mathcal T_1$ and $\mathcal T_2$ both have 6 vertices, 9 edges and 4 triangles, we compute  that $Y^3_0$ has
\begin{align*}
    4 \cdot 4 &= 16 \text{ vertices} \\
    4 \cdot 9 + 9 \cdot 4 &= 72 \text{ edges} \\
    4 \cdot 6 + 9 \cdot 9 + 6 \cdot 6 &= 129 \text{ 2-faces}.
\end{align*}
For faces of $Y^3$ of order of sedentarity one, we proceed to a similar counting for all the six facets of $\Delta$.
For order of sedentarity two, we do the counting for the 15 faces of codimension two of $\Delta$.

The total number of polyhedra of each dimension and sedentarity is summarized in the Table \ref{tab:sedentarite_dimension}.

\begin{table}
    \centering
    \begin{tabular}{c|ccc}
order of sedentarity & 0 & 1 & 2 \\ \hline
vertices & 16 & 48 & 60\\
edges & 72 & 180 & -\\
2-faces & 129 & - & -
    \end{tabular}
    \caption{Number of polyhedra of $Y^3$ for each dimension and order of sedentarity}
    \label{tab:sedentarite_dimension}
\end{table}

This enumeration of the polyhedra of $Y^3$ allows us to determine the rank of the group of tropical chains of $Y^3$.
By Lemma \ref{dimF}, the rank of $\mathcal F_p(\sigma)$ for a polyhedron of a given dimension and sedentarity in $Y^3$ is known and summarized in Table \ref{tab:dimfp}.

\begin{table}[h]
\centering
\begin{tabular}{c|ccc|ccc|ccc}
p & & 0 & & & 1 & &&  2 & \\
\hline
order of sedentarity & 0 & 1 & 2 & 0 & 1 & 2 & 0 & 1 & 2 \\
\hline
vertex & 1 & 1 & 1 & 5 & 4 & 0 & 10 & 0 & 0 \\
edge & 1 & 1 &   & 5 & 1 &   & 4 & 0 &   \\
face & 1 &   &   & 2 &   &   & 1 &   &   \\

\end{tabular}
\caption{Dimension of $\mathcal F_p(\sigma)$}
\label{tab:dimfp}
\end{table}

We thus obtain the following ranks for the chains complexes:

\begin{align*}
   C_\bullet(Y^3; \mathcal F_0) : 0 \to \mathbb Z^{129} \to \mathbb Z^{252} \to \mathbb Z^{124} \to 0 \\
   C_\bullet(Y^3; \mathcal F_1) : 0 \to \mathbb Z^{258} \to \mathbb Z^{540} \to \mathbb Z^{272} \to 0 \\
   C_\bullet(Y^3; \mathcal F_2) : 0 \to \mathbb Z^{129} \to \mathbb Z^{288} \to \mathbb Z^{160} \to 0
\end{align*}

Let us compute the tropical homology.
First for $p=0$, the group $H_{0,q}(Y^3)$ is the $q$-th singular homology group of $Y^3$ with $\mathbb Z$ coefficients.
As a topological space, the hypersurface $Y$ is homotopic to a bouquet of 2-spheres \cite[Proposition 3.4.12]{MikhalkinRau}.
In particular, we have $H_{0,q}(Y) = 0$ for $1 \leq q \leq 3$ and $\mathbb Z$ for $q=0$.
Since the chain groups $C_q(Y; \mathcal F_0)$ and $C_q(Y^3; \mathcal F_0)$ coincide for $0 \leq q \leq 2$,
it follows that we have the equality $H_{0,q}(Y) = H_{0,q}(Y^3)$ for $q=0$ or $1$.
Thus, 
\[ H_{0,0}(Y^3) = \mathbb Z \text{ and  } H_{0,1}(Y^3) = 0.\]
Since $H_{0,2}(Y^3)$ is a subgroup of the free abelian group $C_2(Y^3; \mathcal F_0)$, 
the group $H_{0,2}(Y^3)$ is also free and thus is determined by its rank.
For this we compute the Euler characteristic of the complex:
$\chi(\mathcal F_0) = \rank C_0(Y^3; \mathcal F_0) - \rank C_1(Y^3; \mathcal F_0) + \rank C_2(Y^3; \mathcal F_0)
                    =  124 - 252 + 129 = 1$
On the other hand $\chi(\mathcal F_0) = \rank H_{0,0}(Y^3) - \rank H_{0,1}(Y^3) + \rank H_{0,2}(Y^3)
                    =  1 - 0 + \rank H_{0,2}(Y^3)$.
It follows that,
\[ H_{0,2}(Y^3)=0.\]

For $p=2$, since $Y^3$ is a non-singular variety, we can apply tropical Poincaré duality \ref{thm:TropDual}.
Here, the Borel-Moore tropical homology and the (standard) tropical homology coincide, as $Y^3$ is compact.
Hence, we have the group isomorphisms $H_{p,q}(Y^3) \simeq H^{2-p,2-q}(Y^3)$.

Recall the universal coefficient theorem for cohomology \cite[Corollary 3.3]{Hatcher}, which applied to the tropical chain complexes states that
$H^{p,q}(Y^3)$ is isomorphic to the direct sum of the free part of $H_{p,q}(Y^3)$ and the torsion part of $H_{p,q-1}(Y^3)$.

Combined with the tropical Poincaré duality, this allows us to determine the tropical homology group $H_{2,\bullet}(Y^3)$ from  $H_{0,\bullet}(Y^3)$:
\[ H_{2,0}(Y^3) = 0, H_{2,1}(Y^3) = 0 \text{ and  } H_{2,2}(Y^3)=\mathbb Z.\]

For $p=1$, we apply Corollary \ref{cor:Hp0} to obtain 
\[ H_{1,0}(Y^3)= N / A_\Sigma^1 \simeq \mathbb Z /2\mathbb Z. \]
By the tropical Poincaré duality and the universal coefficient theorem, we obtain that the torsion part of $H_{1,1}(Y^3)$ is $\mathbb Z /2\mathbb Z$
and \[ H_{1,2}(Y^3)=0.\]
We deduce the rank of $H_{1,1}(Y^3)$ by computing another Euler characteristic:
$\chi(\mathcal F_1) = \rank C_0(Y^3; \mathcal F_1) - \rank C_1(Y^3; \mathcal F_1) +\rank C_2(Y^3; \mathcal F_1) =
                        (5 \times 16+4 \times 48) - (5 \times 72+1 \times 180) + 2 \times 129 = -10$
Thus, the group $H_{1,1}(Y^3)$ has rank 10:
\[H_{1,1}(Y^3) = \mathbb Z^{10} \oplus \mathbb Z/2\mathbb Z\]
We now have computed all tropical homology groups of $Y^3$, and thus proved Proposition \ref{EnriTropHom}.

In particular, 2-torsion appear$H_{1,1}(Y^3)$ and $H_{1,0}(Y^3)$.

It is interesting to observe that integral tropical homology recovers the invariants of the complex Enriques surface $\mathbb C \mathcal Y$.
We indeed have isomorphisms between the abelian groups (with, in some cases, torsion)
\[H_k(\mathbb C \mathcal Y) \simeq \bigoplus_{p+q=k} H_{p,q}(Y^3); ~~ k\geq 0\]
and equalities
\[h^{p,q}(\mathbb C \mathcal Y) = \rank H_{p,q}(Y^3); ~~ p,q \geq 0.\]

\subsection{Combinatorial patchworking}\label{patchwork}

\subsubsection{Construction of T-manifold}

Combinatorial patchworking is a method of construction real algebraic varieties with controlled topology.
The original method, first described by Viro, allows to construct real algebraic hypersurfaces of toric varieties.
In this subsection, we present a variation of Viro's combinatorial patchworking for real complete intersections that has been introduced in \cite{pasquereau2026}. This method is a particular case of a more general description based on the concept of real phase structures (see \cite{brugalle2024combinatorial,rau2023realphase}).
After this presentation of this method, we will then apply it to construct real Enriques surfaces.

Let $\Delta$ be a lattice polytope in $M_\mathbb R \simeq \mathbb R^n$.
Consider the set of orthants $\mathcal Q_M = \{+;-\}^n$ of $M_\mathbb R \simeq \mathbb R^n$.
For $u \in N$, we define the symmetry of $M_\mathbb R \simeq \mathbb R^n$ by
\[ \epsilon_u(x) = ((-1)^{u_1}x_1, \ldots, (-1)^{u_n}x_n).\]
The symmetry $\epsilon_u$ only depends on the class of $u$ in $N/2N$ and acts on the orthants $\mathcal Q_M$:
the orthant image of $s$ by $\epsilon_u$ is denoted by $\epsilon_u.s$.

For each $s \in \mathcal Q_M$, we take a copy $\Delta(s)$ of $\Delta$, and we consider $\widetilde{\Delta}$ the space obtained from $\coprod \Delta(s)$ by identifying some faces.
For a face $F$ of $\Delta$ and $u \in \LZ \rho$, where $\rho$ is the dual cone of $F$, we identify the face $F(s) \subset \Delta(s)$ and $F(\epsilon_u.s) \subset \Delta(\epsilon_u.s)$.

\begin{prop}[{\cite[Theorem 5.4, Chapter 11]{GKZ}}]
    The quotient space $ \widetilde{\Delta}$ is homeomorphic to the real toric variety $\mathbb RX_\Delta$.
\end{prop}

Let $\mathcal S$ be a triangulation of $\Delta$ and $\mu : \Delta \cap M \to \{+;-\}$ a sign distribution on the lattice points of $\Delta$.

Let $\mathcal O$ be an orientation of the edges of $\mathcal S$.
We suppose that $\mathcal O$ is locally acyclic, that is the restriction of $\mathcal O$ to any simplex of $\mathcal S$ contains no oriented cycle.

With the data of the triple $(\mathcal S, \mu, \mathcal O)$, we describe how to construct a PL-manifold $W_{k}$ in $\widetilde{\Delta}$ of codimension $k$.

First we extend $(\mathcal S, \mu, \mathcal O)$ to $\widetilde{\Delta}$.
In a copy $\Delta(s)$ of $\Delta$, we define $\mathcal S(s)$ and $\mathcal O(s)$ as copy of $\mathcal S$ and $\mathcal O$.
For an integer point $v(s)$ of $\Delta_M(s)$, we define $\mu(v(s))$ as $s_1^{v_1} \cdot \ldots  \cdot s_n^{v_n}\mu(v)$.

Now take any $k$-simplex $\sigma$ of $\widetilde{\mathcal S}$.
Since $\mathcal O$ is locally acyclic, the restriction of $\mathcal O$ on $\sigma$ induces a total order on its vertices
\[ v_0 < v_1 < \cdots < v_n \]
defined by $v < v'$ if and only if the orientation of the edge $[v, v']$ by $\mathcal O$ goes from $v'$ to $v$.
From now on, for a simplex $\sigma$ of a triangulation $\mathcal S$ with an acyclic orientation $\mathcal O$,
the notation $\sigma = [v_0, \ldots, v_m]$ always assumes that the vertices are oriented according to $\mathcal O$ as $v_0 < \cdots <v_m$.

\begin{defi}\label{def:compatible}
    The simplex $\sigma = [v_0, v_1, \ldots, v_n]$ is compatible, with $\mu$ and $\mathcal O$,
    if $\mu(v_{i-1}) \neq \mu(v_i)$ for all $1 \leq i \leq n$.
\end{defi}

\begin{defi}

    Let $\mathcal C$ be a regular cell complex.
    The barycentric subdivision $\mathcal C'$ is the simplicial complex defined as the order complex of the face poset of $\mathcal C$.
    For a cell $\sigma$ of $\mathcal C$, we denote $v_\sigma$ the associated vertex of $\mathcal C'$ ("barycenter of $\sigma$"). 

    For a pair $\sigma \subset \sigma'$ of cells of $\mathcal C$, we denote $\Cub(\sigma,  \sigma')$ the union of the simplex of $\mathcal C'$
    with vertices of the form $v_{\sigma''}$ with $\sigma \subseteq \sigma'' \subseteq \sigma'$.
    
    The cubical subdivision $\Cub(\mathcal C)$ of $\mathcal C$ is defined as the collection of the $\Cub(\sigma, \sigma')$, for pair $\sigma \subset \sigma'$.
\end{defi}
See Figure \ref{subfig:cubical} for an example of cubical subdivision of a 2-dimensional triangulation.

For $0 \leq k \leq n$, we define $W_{k} \subset \widetilde{\Delta}$ as the subcomplex of $\Cub(\widetilde{\mathcal S})$ defined bu the collection of the cells of the form $\Cub(\sigma, \sigma')$ where $\sigma$ is a compatible $k$-simplex of $\widetilde{\mathcal S}$ and $\sigma \supset \sigma'$:
\[ W_k = \bigcup_{\substack{\sigma \in \widetilde{\mathcal S}\\ \dim \sigma = k\\ \sigma \text{ compatible}}} \Cub(\sigma, \sigma') \]

Since $\dim \Cub(\sigma, \sigma') = \dim \sigma' - \dim \sigma$, the complex $W_{k}$ is of dimension $n-k$.
\begin{defi}
    The space $W_k$ is called the \textbf{T-manifold} of codimension $k$ associated to $(\mathcal S, \mu, \mathcal O)$.

\end{defi}

In Figure \ref{subfig:Wk}, we have represented the compatible 1-simplices (that is to say edges) in red and the corresponding part of the T-curve in blue.

\begin{Rem}
    Let $Y$ be a tropical hypersurface in $\X$ with $\Sigma$ the normal fan of the Newton polytope $\Delta$ of $Y$.
    The hypersurface $Y$ defines a dual regular subdivision $\mathcal S$ of $\Delta$.
    Then, the union of the cells $\Cub(\sigma, \sigma')$ of $\Cub(\mathcal S)$ with $\dim \sigma > 0$ is homeomorphic to the tropical hypersurface $Y$.
    More precisely, with notation of subsection \ref{sbsec:tropvar},the subcomplex of the cells $\Cub(\sigma, \sigma')$ with $\dim \sigma \leq n-k$ of $\Cub(\mathcal S)$ is combinatorially equivalent to the polyhedral complex of the skeleton $Y^k$.

\end{Rem}

In the following of this text, the structure of regular cell complex on $W_k$ given by $\Cub(\widetilde{\mathcal S})$ will not be used. Instead, we will consider the canonical cell decomposition \[ \mathcal C = \{\mathcal C(\sigma) := W_{k} \cap \sigma; \sigma \in \widetilde{\mathcal T} \} \] of $W_{k}$, where the cells are indexed by $\widetilde{\mathcal S}$.
The decomposition $\mathcal C$ is a regular cell decomposition (\cite{pasquereau2026}).

For example, the part of the T-curve represented in Figure \ref{subfig:Wk} is composed, as a subcomplex of the cubical subdivision, of 7 vertices and 6 edges. However, the canonical cell decomposition represented in Figure \ref{subfig:ccd} is composed of 4 vertices and 3 edges.

\begin{figure}

    \centering

    \begin{subfigure}{0.3\textwidth}
        \begin{asy}
        size(4cm);

pen sub = grey+3pt;
pen Wk = grey+0pt;

draw((0,0)--(2,0)--(0,2)--cycle);
draw((0,1)--(1,1)--(1,0)--cycle);

draw((1/2,0)--(1/3,1/3),sub);
draw((1/2,0)--(1/3,1/3),Wk);
draw((1/2,1/2)--(1/3,1/3),sub);
draw((1/2,1/2)--(1/3,1/3),Wk);
draw((0,1/2)--(1/3,1/3),sub);
draw((1/2,1/2)--(2/3,2/3),sub);
draw((1/2,1/2)--(2/3,2/3),Wk);
draw((1/2,1)--(2/3,2/3),sub);
draw((1/2,1)--(2/3,2/3),Wk);
draw((1,1/2)--(2/3,2/3),sub);
draw((1/2,1)--(1/3,4/3),sub);
draw((1/2,1)--(1/3,4/3),Wk);
draw((0,3/2)--(1/3,4/3),sub);
draw((0,3/2)--(1/3,4/3),Wk);
draw((1/2,3/2)--(1/3,4/3),sub);
draw((1,1/2)--(4/3,1/3),sub);
draw((3/2,0)--(4/3,1/3),sub);
draw((3/2,1/2)--(4/3,1/3),sub);

dot((0,0));
dot((1,0));
dot((2,0));
dot((0,1));
dot((1,1));
dot((0,2));

dot((1/2,0),sub+7);
dot((1/2,0), Wk);
dot((3/2,0), sub+7);
dot((0,1/2), sub+7);
dot((1/2,1/2),sub+7);
dot((1/2,1/2),Wk);
dot((1,1/2), sub+7);
dot((3/2,1/2), sub+7);
dot((1/2,1), sub+7);
dot((1/2,1), Wk);
dot((0,3/2), sub+7);
dot((0,3/2), Wk);
dot((1/2,3/2), sub+7);

dot((1/3,1/3), sub+7);
dot((1/3,1/3), Wk);
dot((2/3,2/3), sub+7);
dot((2/3,2/3), Wk);
dot((4/3,1/3), sub+7);
dot((1/3,4/3), sub+7);
dot((1/3,4/3), Wk);

\end{asy}
\caption{Cubical subdivision}
\label{subfig:cubical}
    \end{subfigure}
    \begin{subfigure}{0.3\textwidth}
       \begin{asy}
        size(4cm);

fontsize(18pt);
pen sub = grey;
pen Wk = blue+3pt;

draw((0,0)--(2,0)--(0,2)--cycle);
draw((0,1)--(1,1)--(1,0)--cycle);
draw((0,0)--(1,0)--(0,1)--(1,1), red+2pt);
draw((0,1)--(0,2), red+2pt);

draw((1/2,0)--(1/3,1/3),sub);
draw((1/2,0)--(1/3,1/3),Wk);
draw((1/2,1/2)--(1/3,1/3),sub);
draw((1/2,1/2)--(1/3,1/3),Wk);
draw((0,1/2)--(1/3,1/3),sub);
draw((1/2,1/2)--(2/3,2/3),sub);
draw((1/2,1/2)--(2/3,2/3),Wk);
draw((1/2,1)--(2/3,2/3),sub);
draw((1/2,1)--(2/3,2/3),Wk);
draw((1,1/2)--(2/3,2/3),sub);
draw((1/2,1)--(1/3,4/3),sub);
draw((1/2,1)--(1/3,4/3),Wk);
draw((0,3/2)--(1/3,4/3),sub);
draw((0,3/2)--(1/3,4/3),Wk);
draw((1/2,3/2)--(1/3,4/3),sub);
draw((1,1/2)--(4/3,1/3),sub);
draw((3/2,0)--(4/3,1/3),sub);
draw((3/2,1/2)--(4/3,1/3),sub);

dot("$+$", (0,0), NE);
dot("$-$", (1,0), NE);
dot("$-$", (2,0), NE);
dot("$+$", (0,1), NE);
dot("$-$", (1,1), NE);
dot("$-$", (0,2), NE);

dot((1/2,0),sub);
dot((1/2,0), Wk+7);
dot((3/2,0), sub);
dot((0,1/2), sub);
dot((1/2,1/2),sub);
dot((1/2,1/2),Wk+7);
dot((1,1/2), sub);
dot((3/2,1/2), sub);
dot((1/2,1), sub);
dot((1/2,1), Wk+7);
dot((0,3/2), sub);
dot((0,3/2), Wk+7);
dot((1/2,3/2), sub);

dot((1/3,1/3), sub);
dot((1/3,1/3), Wk+7);
dot((2/3,2/3), sub);
dot((2/3,2/3), Wk+7);
dot((4/3,1/3), sub);
dot((1/3,4/3), sub);
dot((1/3,4/3), Wk+7);

       \end{asy}
       \caption{T-manifold $W_k$}
       \label{subfig:Wk}
    \end{subfigure}
    \begin{subfigure}{0.3\textwidth}
       \begin{asy}size(4cm);

fontsize(18pt);
pen sub = white+0;
pen Wk = blue+3pt;

draw((0,0)--(2,0)--(0,2)--cycle);
draw((0,1)--(1,1)--(1,0)--cycle);

draw((1/2,0)--(1/3,1/3),Wk);
draw((1/2,1/2)--(1/3,1/3),Wk);
draw((1/2,1/2)--(2/3,2/3),Wk);
draw((1/2,1)--(2/3,2/3),Wk);
draw((1/2,1)--(1/3,4/3),Wk);
draw((0,3/2)--(1/3,4/3),Wk);

dot("$+$", (0,0), NE);
dot("$-$", (1,0), NE);
dot("$-$", (2,0), NE);
dot("$+$", (0,1), NE);
dot("$-$", (1,1), NE);
dot("$-$", (0,2), NE);

dot((1/2,0),sub);
dot((1/2,0), Wk+7);
dot((3/2,0), sub);
dot((0,1/2), sub);
dot((1/2,1/2),sub);
dot((1/2,1/2),Wk+7);
dot((1,1/2), sub);
dot((3/2,1/2), sub);
dot((1/2,1), sub);
dot((1/2,1), Wk+7);
dot((0,3/2), sub);
dot((0,3/2), Wk+7);
dot((1/2,3/2), sub);

dot((4/3,1/3), sub);

\end{asy} 
    \caption{Canonical cell\\ decomposition}
    \label{subfig:ccd}
    \end{subfigure}
    \caption{}
     
\end{figure}

Observe that if $k \leq l$ then $W_l \subset W_k$. Moreover, the canonical cell decomposition of the first is a subcomplex of the canonical cell decomposition of the latter.

\begin{theo}\label{thm:weakreali}
    If the triangulation $\mathcal S$ is regular and the orientation $\mathcal O$ is globally acyclic,
    then there is a homeomorphism $\varphi \colon \widetilde{\Delta} \to \mathbb RX_\Delta$ and 
    real algebraic hypersurfaces $\mathcal H_1, \dots, \mathcal H_n$ of $\mathbb RX_\Delta$ with Newton polytope $\Delta$ such that,
    for any $1 \leq k \leq n$, the T-manifold $W_k$ is sent by $\varphi$ to the complete intersection $\mathbb R \mathcal Y_k = \mathbb R \mathcal H_1 \cap \cdots \cap \mathbb R \mathcal H_k$.
    This homeomorphism is stratified in the sense that for any face $F$ of $\Delta$, it sends $\widetilde{F} \subset \widetilde{\Delta}$ onto $\mathbb RX_F \subset \mathbb RX_\Delta$.
\end{theo}

The proof of this theorem, which a direct generalization of \cite{pasquereau2026}, is presented in the last section.

The special case where the triangulation $\mathcal S$ is unimodular is known as primitive combinatorial patchworking.
In such case, the Euler characteristic of the T-manifold $W_k$ depends uniquely on the polytope $\Delta$ and the codimension $k$. 
This Euler characteristic has an interpretation in term of complex geometry:
\begin{prop}[{\cite[Theorem 1.3]{brugalle2024combinatorial}, \cite[Corollary 1.5]{rau2023realphase}}]\label{prop:chi=}
    Under the hypothesis and notations of \ref{thm:weakreali}, if the triangulation $\mathcal S$ is unimodular, the Euler characteristic of the real part equal the signature of the complex part:
    \[ \chi(W_k) = \chi(\mathbb R \mathcal Y_k) = \sigma(\mathbb C \mathcal Y_k).\]
\end{prop}

\subsubsection{Study of compatible unimodular simplices}

For a simplex $\sigma = [v_0, \ldots, v_m]$ of a unimodular triangulation $\mathcal S$, one can ask what are the compatible copies $\sigma(s)$ of $\sigma$ such that $\sigma(s) \cap W_{k}$ is non-empty.

The simplex $\sigma(s)$ intersects $W_k$ if and only if there are elements $0 \leq i_0 < i_1 < \cdots < i_k \leq m$ such that $[v_{i_0}(s), v_{i_1}(s), \ldots, v_{i_k}(s)]$ is a compatible simplex.

\begin{lemma}\label{lemma:onesign}
    Let $\sigma$ a full dimensional unimodular simplex of $\mathcal S$ and $v$ a vertex of $\sigma$.
    Denote $u \in N$ the normal vector of the facet of $\sigma$ not containing $v$.
    Then, for any orthant $s$, the distribution of sign in the copies of $\sigma$ in the orthant $s$ and in $\epsilon_u(s)$ either agree everywhere except at $v$ or only agree at $v$.
\end{lemma}
\begin{proof}
    Denote $F$ the facet of $\sigma$ opposite to $v$ with normal $u$.
    For each orthant $s$ and each vertex $v'$ of $F$ the quantity $\mu(v'(s))\mu(v'(\epsilon_{u}.s)) = (-1)^{v' \cdot u}$, where $v' \cdot u$ is the natural pairing between $M$ and $N$, is constant.
    And since $\sigma$ is unimodular, for the vertex $v$ not in $F$, the pairing $v \cdot u$ has not the same parity as $v' \cdot u$ for $v'$ in $F$.
    It follows that up to reversing all the signs, switching from the orthant $s$ to the orthant $\epsilon_{u}.s$ only change the sign of the vertex $v$ not in the facet $F$.
\end{proof}

\begin{coro}[{\cite[Proposition 3.1]{itenberg1997topology}}]\label{cor:orthant}
    Let $\sigma =[v_0, \dots, v_n]$ a full dimensional unimodular simplex of $\mathcal S$ and any $t_0, \dots, t_n \in \{-1;+1\}$.
    There exists a unique orthant $s$ and sign $d = \pm$ such that
    $\mu(v_i(s)) = d t_i$ for all $0 \leq i \leq n$.
\end{coro}

Observe that switching all the signs does not change the compatible simplices.

\begin{figure}
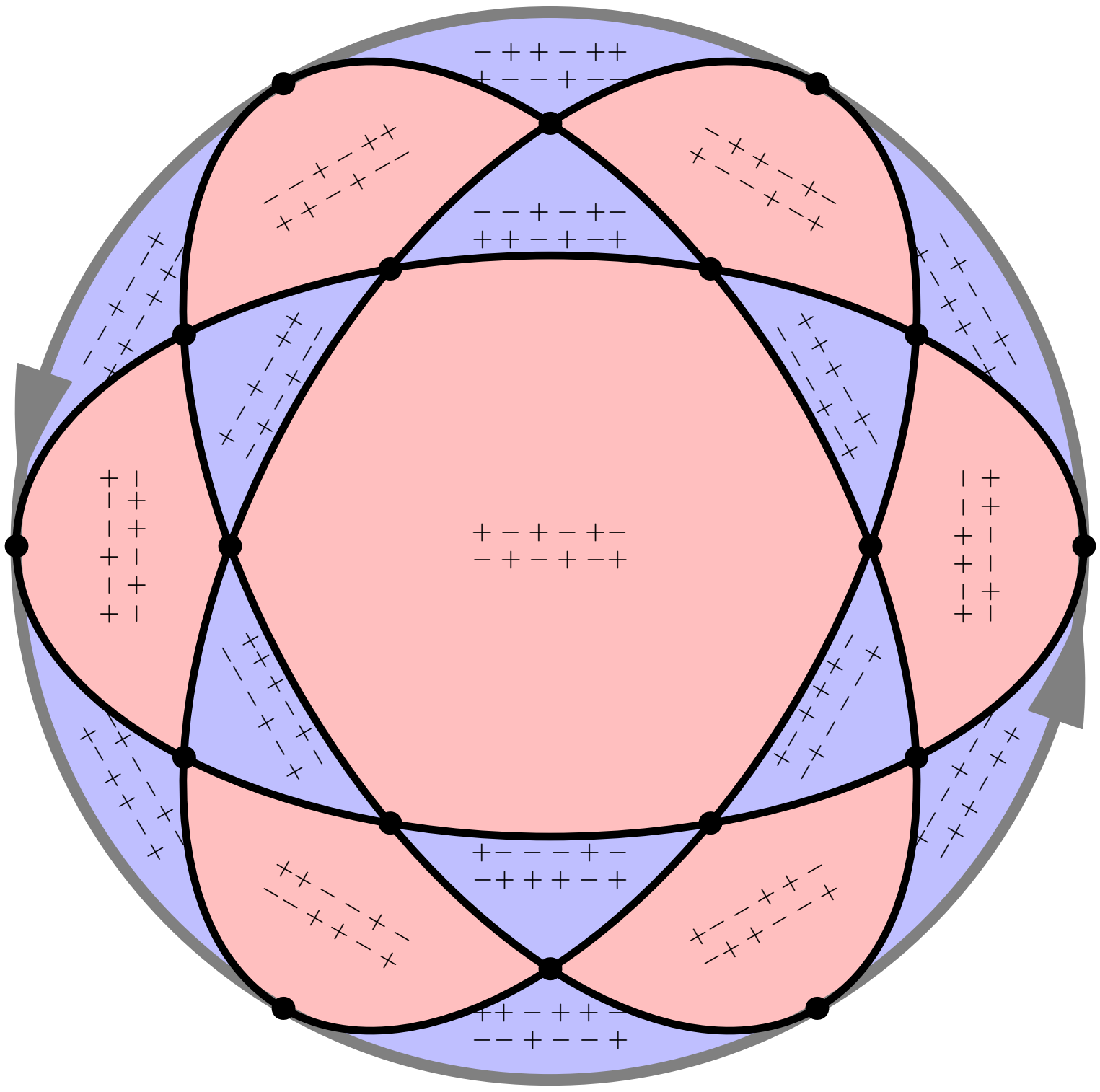

    \centering
    \begin{asy}
size(10cm);

defaultpen(fontsize(6pt));

path c = circle((0,0),1);

path p1 = ellipse((0,0), 1, 0.544483);
path p2 = rotate(120)*p1;
path p3 = rotate(240)*p1;
path [] p = p1^^p2^^p3;

fill(c, paleblue);
fill(p, palered+evenodd);

draw(c, grey+3);
add(arrow(c, grey, Relative(0.48), size=10mm));
add(arrow(c, grey, Relative(0.98), size=10mm));

draw(p, black+2);

dot((0.6,0), 6+black);
dot((-0.6,0), 6+black);
dot((0.3, 0.519), 6+black);
dot((-0.3, 0.519), 6+black);
dot((0.3, -0.519), 6+black);
dot((-0.3, -0.519), 6+black);

dot((0, 0.792), 6+black);
dot((0, -0.792), 6+black);
dot((0.686, 0.396), 6+black);
dot((-0.686, 0.396), 6+black);
dot((0.686, -0.396), 6+black);
dot((-0.686, -0.396), 6+black);

dot((1,0), 6+black);
dot((-1,0), 6+black);
dot((0.5,0.866), 6+black);
dot((-0.5,0.866), 6+black);
dot((0.5,-0.866), 6+black);
dot((-0.5,-0.866), 6+black);

label(minipage("\centering $+-+-+-$  \\ $-+-+-+$"), (0,0));

label(minipage("\centering $--+-+-$ \\ $++-+-+$"), (0,0.6));
label(rotate(300)*minipage("\centering $+++-+-$ \\ $---+-+$"), (0.52, 0.3));
label(rotate(240)*minipage("\centering $+---+-$ \\ $-+++-+$"), (0.52, -0.3));
label(rotate(180)*minipage("\centering $+-+++-$ \\ $-+---+$"), (0,-0.6));
label(rotate(120)*minipage("\centering $+-+---$ \\ $-+-+++$"), (-0.52, -0.3));
label(rotate(60)*minipage("\centering $+-+-++$ \\ $-+-+--$"), (-0.52, 0.3));

label(rotate(270)*minipage("\centering $++--+-$ \\ $--++-+$"), (0.8,0));
label(rotate(210)*minipage("\centering $+--++-$ \\ $-++--+$"), (0.4,-0.69));
label(rotate(150)*minipage("\centering $+-++--$ \\ $-+--++$"), (-0.4,-0.69));
label(rotate(90)*minipage("\centering $+-+--+$ \\ $-+-++-$"), (-0.8,0));
label(rotate(30)*minipage("\centering $--+-++$ \\ $++-+--$"), (-0.4,0.69));
label(rotate(330)*minipage("\centering $-++-+-$ \\ $+--+-+$"), (0.4,0.69));

label(minipage("\centering $-++-++$ \\ $+--+--$"), (0, 0.9));
label(rotate(300)*minipage("\centering $-+--+-$ \\ $+-++-+$"), (0.78, 0.45));
label(rotate(240)*minipage("\centering $++-++-$ \\ $--+--+$"), (0.78, -0.45));
label(rotate(180)*minipage("\centering $+--+--$ \\ $-++-++$"), (0, -0.9));
label(rotate(120)*minipage("\centering $+-++-+$ \\ $-+--+-$"), (-0.78, -0.45));
label(rotate(60)*minipage("\centering $--+--+$ \\ $++-++-$"), (-0.78, 0.45));
    \end{asy}
    \caption{The arrangement of six lines in $\mathbb RP^2$ corresponding to our real phase structure}
    \label{fig:linesarrangement}
\end{figure}

We now describe in more detailed the case of T-surfaces of codimension 3, which is the relevant case for our study of Enriques surfaces.
Let $\sigma = [v_0, v_1, v_2, v_3, v_4, v_5]$ be a maximal unimodular 5-simplex of $\widetilde{\mathcal S}$.
The corresponding cell $\mathcal C(\sigma)$ of the canonical cell decomposition is, if not empty, a polygon and the number of vertices (or edges) of the polygon correspond to the number of compatible 3-simplices that are faces of $\sigma$.
There are 32 possible sign distributions for $\sigma$ up to global sign reversal.
Among them, 16 give a non-empty cell. More precisely, one is a hexagon, six are quadrilateral, and the remaining nine are triangles.
These data fit nicely as an arrangement of six projective lines in $\mathbb RP^2$ shown in Figure \ref{fig:linesarrangement}. The projective plane $\mathbb RP^2$ is represented by a disc where the points one the boundary (in grey) are identified by the antipodal map. Each of the six lines are represented by a black curve whose endpoints are antipodal on the boundary of the disk. The pairs of lines that intersect on the boundary (in grey) form ellipses.

The cells of the arrangement are labeled by sign distributions (up to global sign reversal) and corresponds to the cells $\mathcal C(\sigma)$ when using the corresponding sign distribution.
For example, the rightmost red quadrilateral of the arrangement corresponds to $\mathcal{C}(\sigma)$ if $(\mu(v_0), \dots \mu(v_5)) = (+,+,-,-,+,-)$ or $(-,-,+,+,-,+)$. 
The four vertices correspond to the compatible \mbox{$3$-simplices} $[v_0,v_2,v_4], [v_0, v_3, v_4], [v_2, v_4, v_5]$ and $[v_3, v_4,v_5]$.
The lines of the arrangement correspond to the facets of $\sigma$, and crossing a line switches the sign of the vertex opposite to the facet.

In fact, because of Corollary \ref{cor:orthant}, for a 5-simplex $\sigma$ of $\mathcal S$, each of the possible sign distributions (up to global sign reversal) appears on the vertices of one copy $\sigma(s)$. Hence, the face of the arrangement of Figure \ref{fig:linesarrangement} are in bijection with the cells $\mathcal C(\sigma(s))$ for $s \in \mathcal Q_M$.
If $\Delta = \sigma$ is just one maximal unimodular simplex, the line arrangement is combinatorially isomorphic to the canonical cell decomposition $\mathcal C$.

\begin{Rem}
   The realization as an arrangement of lines is not accidental, and it is a consequence of the more general result of Proposition 3.4 of \cite{rau2023realphase}.
   We outline the general argument of this result.
In a general version of combinatorial patchworking, the data of sign distribution and locally acyclic orientation is replaced by what is called a real phase structure.
It was shown that real phase structure on maximal unimodular simplex are in bijection with orientations of the uniform matroid.
Using the Topological Representation Theorem of Folkman and Lawrence, it follows that real phase structures always gives rise to a uniform pseudohyperplane arrangements in $\mathbb RP^n$, and reciprocally.
\end{Rem}

If $\Delta$ has more than one maximal simplex, the T-surface can be understood in the following way reminiscent of the name patchwork. 
Take one copy of the line arrangement for each maximal simplex in $\mathcal S$.
Cut the $\mathbb RP^2$ of the line arrangements along the lines and sew the resulting patches pairwise along their edges in order to obtain a closed surface. This surface is $W_k$ endowed with its canonical cell decomposition. Exactly which patch must be sewed together is given by the data of $\mathcal S, \mu$ and $\mathcal O$.

Consider the hexagonal cell in the center of the Figure \ref{fig:linesarrangement} (in red).
It corresponds to the orthant $s$ where the copy of $\sigma$ where the signs of the vertices alternate:
\[ \mu(v_0(s)) \neq \mu(v_1(s)) \neq \mu(v_2(s)) \neq \mu(v_3(s)) \neq \mu(v_4(s)) \neq \mu(v_5(s)).\]
We call this orthant $s$ the \textbf{special orthant} of $\sigma$.

\subsection{Enriques T-surfaces}

We apply the patchworking method to the  tropical Enriques surfaces described in Subsection \ref{TropEnri}.
We consider the polytope $\Delta =[\alpha_1, \alpha_2, \alpha_3, \alpha_4, \alpha_5, \alpha_6]$ equipped with the regular unimodular triangulation $\mathcal T = \mathcal T_1 \star \mathcal T_2$ described in Figure \ref{fig:triang}.

\subsubsection{Topology of $\mathbb RX_\Delta$}

\begin{lemma}
    The union of the strata of dimension at least three of the real toric variety $\mathbb RX_\Delta$ consists of two connected components. 
\end{lemma}

\begin{proof}
    Let $\Sigma^{\leq 2}$ be the subfan of the normal fan $\Sigma = \Sigma(\Delta)$ consisting of the cones of dimension at most 2.
    The lemma is equivalent to saying that $\mathbb RX_{\Sigma^{\leq 2}}$ is a disconnected space with two connected components.
    By Lemma \ref{lemma:fanproperty}, the cones of $\Sigma^{\leq 2}$ are unimodular and thus for $\rho \in\Sigma^{\leq 2}$, the lattice $\LZ \rho$ is spanned by the ray generators $u_i$ of $\rho$.
    In particular, the lattice $\mathbb L_\mathbb Z(\rho)$ is contained in $A^1_{\Sigma}$.
    Thus, for any $m = (m_1, \dots, m_5) \in \LZ \rho$, we have $(-1)^{m_5}=1$.
    It follows that any face $F(s)$ of $\Delta(s)$ of dimension three or more is glued in $\widetilde{\Delta}$ only to face $F(t)$ for which the orthants $s$ and $t$ have the same sign in the last coordinate.
    Hence, the union of the strata of dimension three and more of $\mathbb RX_\Delta$ has two components:
    one corresponding to the closure of $\{x_5 >0\} \subset (\mathbb R^*)^5$ and one for $\{x_5 <0\} \subset (\mathbb R^*)^5$.
\end{proof}

We denote respectively $X^+, X^- \subset \mathbb RX_\Delta$ the component containing $\{x_5 >0\}$ and $\{x_5<0\}$.

\begin{lemma}\label{lemma:normal}
    Let $\sigma$ be a simplex of dimension 4 of the triangulation $\mathcal T$ of $\Delta$.
    Let $m = (m_1, \dots, m_5) \in \mathbb Z^5$ be a primitive normal vector of $\sigma$.
    Then, the simplex $\sigma$ lies on a facet of $\Delta$ if and only if $m_5$ is even.
\end{lemma}
\begin{proof}

    Let us consider the group $G$ of lattice transformations $\mathbb Z^5 \to \mathbb Z^5$ generated by 
    \begin{align*}
        x \mapsto &(-x_1+x_2+2, x_1, x_3, x_4, x_5);\\ 
        x \mapsto &(x_2, x_1, x_3, x_4, x_5); \\
        x \mapsto &(x_3, x_4, x_1, x_2, 1-x_5).
    \end{align*}
    These transformations act on  $\Delta$ by permuting the three vertices $\alpha_1, \alpha_2, \alpha_3$, permuting the three vertices $\alpha_4, \alpha_5, \alpha_6$, and exchanging these two groups of vertices.
    In addition, the linear parts of the transformations preserve the parity of the last coordinate.
    Thus, we only need to verify our assertion for one representative of each of the orbit of the action of $G$ on the 4-simplices of $\mathcal T$.
    They are four such orbits represented respectively by the following 4-simplices:
    \[ [\alpha_1, \alpha_7, \alpha_8, \alpha_4, \alpha_{10}], ~ [\alpha_7, \alpha_8, \alpha_9, \alpha_{4}, \alpha_{10}], ~ [\alpha_1, \alpha_7, \alpha_8, \alpha_{10}, \alpha_{11}] \text{ and } [\alpha_7, \alpha_8, \alpha_9, \alpha_{10}, \alpha_{11}].\]
    Their primitive normal vectors are respectively $\pm(0,0,0,1,0), \pm(0,0,0,1,0), \pm(0,0,1,1,-1)$, and $\pm(0,0,1,1,-1)$.
    Since only the first two simplices lie on the boundary of $\Delta$, this concludes the proof. 
\end{proof}

Fix a sign distribution $\mu$ and an acyclic orientation $\mathcal O$.
We denote $W:=W_2$ the T-surface of codimension three associated to $(\mathcal T, \mu, \mathcal O)$. It follows from Proposition \ref{prop:EnriquesEqs} and Theorem \ref{thm:weakreali} that $W$ is homemorphic to a real Enriques surface.
In addition, by Proposition \ref{prop:chi=}, the Euler characteristic of $W$ is $\chi(W) = -8$.

\subsubsection{Classification of real Enriques surfaces}

There are 87 topological types of real Enriques surfaces. This classification has been completed by work of Nikulin, Degtyarev and Kharlamov (see \cite[Theorem 4.5.16]{MANGOLTE} for the complete list).
Among them, we are only interested in the ones for which the Euler characteristic of the real part equals the signature $\chi(\mathbb R \mathcal Y) = \sigma(\mathbb C \mathcal Y)=-8$, since they are the one arising by primitive combinatorial patchworking.

\begin{prop}\label{prop:classification}
    The possible topological types of real Enriques surfaces satisfying $\chi(\mathbb R \mathcal Y) = -8$ are the eight following:
\[ \mathbf V_1 \coprod \mathbf V_{11},~~\mathbf V_2 \coprod \mathbf V_{10},~~\mathbf V_3 \coprod \mathbf V_9,~~\mathbf V_4 \coprod \mathbf V_8,~~\mathbf V_5 \coprod \mathbf V_7,~~\mathbf V_6 \coprod \mathbf V_6,~~ \mathbf T \coprod \mathbf V_{10},~~ \mathbf V_{10}.\]
\end{prop}
Here, the notation $\mathbf V_g$ refers to the nonorientable topological surface obtained as the connected sum of $g$ real projective planes and $\mathbf T = \mathbf S^1 \times \mathbf S^1$ to the topological torus.
Recall that the Euler characteristics of these surfaces are given by $\chi(\mathbf V_g) = 2-g$ and $\chi(\mathbf T)=0$.

Thus, the number of connected components and their Euler characteristics determine the topological type of real Enriques surfaces with Euler characteristic $-8$, except for $\mathbf V_2 \coprod \mathbf V_{10}$ and $\mathbf T \coprod \mathbf V_{10}$.

\begin{Rem}
    Out of these eight types, only $\mathbf V_{10}$ is not an M-surface.
\end{Rem}

\subsubsection{Topology of Enriques T-surfaces}

We now seek to determine the topological types realized by the T-manifold $W$, for the various choice of sign distribution $\mu$ and acyclic orientation $\mathcal O$.

\begin{prop}
    The associated T-surface $W$ has exactly two connected components: $W^+$ in $X^+$ and $W^-$ in $X^-$.
\end{prop}

\begin{proof}
    Consider an orthant $s$ where the copy of $\sigma=[\alpha_0, \alpha_7, \alpha_8, \alpha_{10}, \alpha_{11}]$ in $\widetilde{\Delta}$ contains a piece of $W$.
    Let $m$ be a primitive normal vector of $\sigma$ and $s' = \epsilon_m .s$.
    Since, for any vertices $\alpha$ of $\sigma$, we have $\mu(\alpha(s')) = (-1)^{m\cdot \alpha} \mu(\alpha(s)) = \mu(\alpha(s))$, the facet $F(s)$ and $F(s')$ both contain a piece of $W$.
    By Lemma \ref{lemma:normal}, the sign of the fifth coordinate differs in orthants $s$ and $s' =\epsilon_m. s$. In particular, they do not belong to the same component $X^+$ and $X^-$ of $\widetilde{\Delta}$.
    Since the T-surface $W$ only intersects simplices in $\widetilde{\mathcal T}$ of dimension three or more, the two pieces corresponding to $\sigma(s) \cap W$ and $\sigma(s')\cap W$ are not in the same connected component.
    This shows that $W$ has at least two connected components.

    Conversely, since $W$ is the real part of a real Enriques surface, the classification of Proposition \ref{prop:classification} implies that $W$ has at most two connected components.
    Alternatively, we can use the bound of the individual Betti numbers of $W$ by the dimension of the tropical homology groups of $Y^3$ with $\mathbb F_2$-coefficients proved in \cite[Theorem 1.3]{rau2023realphase}.
\end{proof}

Our goal is now to compute the Euler characteristic of each of the two components $W^+$ and $W^-$.
To this end, we enumerate the 2-faces, the edges and the vertices in a subdivision of $W$.
We do not use the canonical cell decomposition $\mathcal C$ but a coarser subdivision $\mathcal K$.
Consider the triangulation $\widetilde{\mathcal T}$, we obtain a coarser subdivision $\mathcal K_\mathcal T$ of $\widetilde{\Delta}$ by removing the copies of the facets of $\Delta$.
Formally, we describe how to obtain $\mathcal K_\mathcal T$ from $\widetilde{T}$.

For every face $\sigma \in \mathcal T$ of dimension 5 we proceed to the following merging. Consider the binary reflexive relation $\sim$ on the set of orthants $\mathcal Q_M$ defined by $s_1 \sim s_2$ if $\sigma(s_1)$ and $\sigma(s_2)$ share a facet. We complete $\sim$ in a equivalence relation by taking its transitive closure. For any equivalence classes $S$, we denote by $\sigma_S = \bigcup_{s \in S} \sigma(s)$. We replace all the cells of $\widetilde{ \mathcal T}$ contained in the interior of $\sigma_S$ by $\sigma_S$.

We define the coarsening of the canonical cell decomposition $\mathcal C$ as $\mathcal K = \{W \cap \gamma; \gamma \in \mathcal{K}_\mathcal T \}$.
The subdivision $\mathcal K$ restricts to subdivisions $\mathcal  K^+$ of $W^+$ and $\mathcal  K^-$ of $W^-$.

This subdivision can be interpreted with the help of the line arrangement of Figure \ref{fig:linesarrangement}.
Indeed, suppose $\sigma$ is a maximal simplex of $\mathcal T$ with a facet $\tau$ on the boundary of $\Delta$. Then, denoting $m$ a primitive normal vector of $\tau$, the copies $\sigma(s)$ and $\sigma(\epsilon_{m}.s)$ share $\tau(s) = \tau(\epsilon_m.s)$ as a face.
Thus, the cells $\sigma(s)$ and $\sigma(\epsilon_{m}.s)$ are merged together in $\mathcal K_\mathcal T$.
In the representation of Figure \ref{fig:linesarrangement} associated to $\sigma$, the six lines correspond to the six facets of $\sigma$. Moreover, crossing the line corresponding to $\tau$ corresponds to passing from an orthant $s$ to the orthant $\epsilon_m.s$.
It follows that a representation of the cells of $\mathcal K$ in the copies of $\sigma$ is obtained from the arrangement of lines representing $\mathcal C$ by erasing the lines corresponding to facets that lies on the boundary of $\Delta$.

The 5-simplices of $\mathcal T$ are of three types:
\begin{itemize}
    \item type A: the nine 5-simplices with 4 facets on the boundary of $\Delta$ like $[\alpha_1, \alpha_7, \alpha_8, \alpha_4, \alpha_{10}, \alpha_{11}]$. There are nine simplices of this type.
    \item type B: the six 5-simplices with 2 facets on the boundary of $\Delta$ like $[\alpha_1, \alpha_7, \alpha_8, \alpha_{10}, \alpha_{11}, \alpha_{12}]$. There are six simplices of this type.
    \item type C: the simplex $[\alpha_7, \alpha_8, \alpha_9, \alpha_{10}, \alpha_{11}, \alpha_{12}]$ with no facet on the boundary of $\Delta$.
\end{itemize}

\begin{figure}
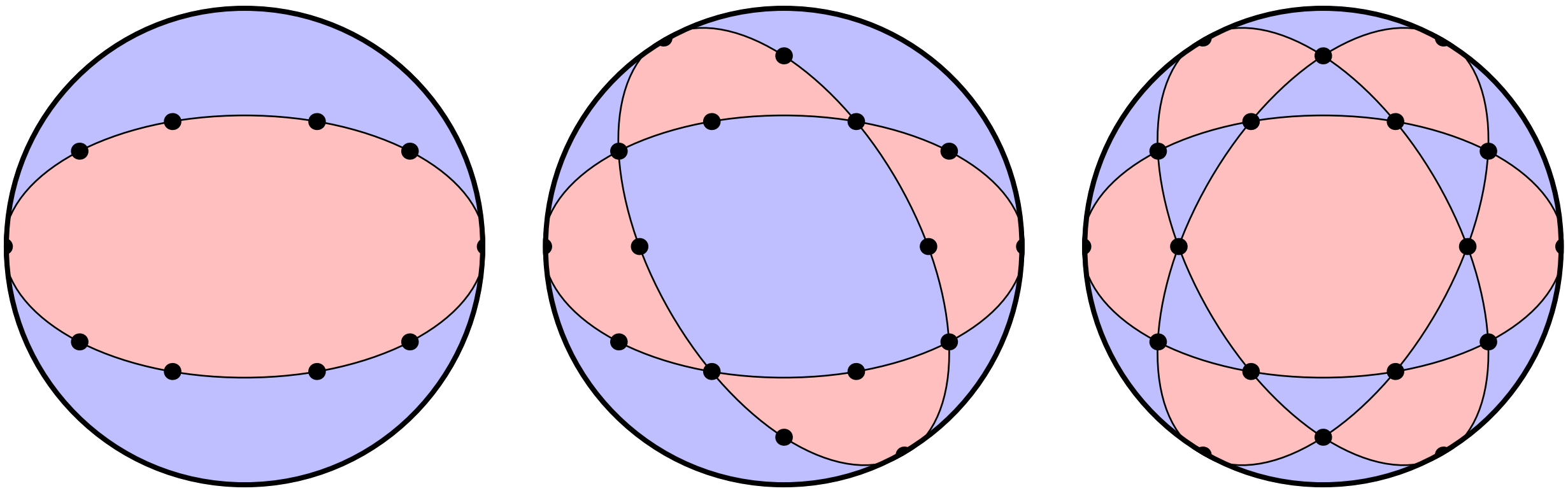

    \begin{subfigure}{0.3\textwidth}
        \begin{asy}size(5cm);

defaultpen(fontsize(6pt));

path c = circle((0,0),1);

path p1 = ellipse((0,0), 1, 0.544483);
path p2 = rotate(120)*p1;
path p3 = rotate(240)*p1;
path [] p = p1;

fill(c, paleblue);
fill(p, palered+evenodd);

draw(p);
draw(c, black+3);

dot((0.3, 0.519), 5+black);
dot((-0.3, 0.519), 5+black);
dot((0.3, -0.519), 5+black);
dot((-0.3, -0.519), 5+black);

dot((0.686, 0.396), 5+black);
dot((-0.686, 0.396), 5+black);
dot((0.686, -0.396), 5+black);
dot((-0.686, -0.396), 5+black);

dot((1,0), 5+black);
dot((-1,0), 5+black);
clip(c);
    \end{asy}
    \caption{Type A}
    \label{fig:A}
    \end{subfigure}
     \hfill
    \begin{subfigure}{0.3\textwidth}
        \begin{asy}size(5cm);
            
    defaultpen(fontsize(6pt));

path c = circle((0,0),1);

path p1 = ellipse((0,0), 1, 0.544483);
path p2 = rotate(120)*p1;
path p3 = rotate(240)*p1;
path [] p = p1^^p2;

fill(c, paleblue);
fill(p, palered+evenodd);

draw(p);
draw(c, black+3);

dot((0.6,0), 5+black);
dot((-0.6,0), 5+black);
dot((0.3, 0.519), 5+black);
dot((-0.3, 0.519), 5+black);
dot((0.3, -0.519), 5+black);
dot((-0.3, -0.519), 5+black);

dot((0, 0.792), 5+black);
dot((0, -0.792), 5+black);
dot((0.686, 0.396), 5+black);
dot((-0.686, 0.396), 5+black);
dot((0.686, -0.396), 5+black);
dot((-0.686, -0.396), 5+black);

dot((1,0), 5+black);
dot((-1,0), 5+black);
dot((-0.5,0.866), 5+black);
dot((0.5,-0.866), 5+black);
clip(c);
    \end{asy}
    \caption{Type B}
    \label{fig:B}
    \end{subfigure}
    \hfill
    \begin{subfigure}{0.3\textwidth}
        \begin{asy}size(5cm);

defaultpen(fontsize(6pt));

path c = circle((0,0),1);

path p1 = ellipse((0,0), 1, 0.544483);
path p2 = rotate(120)*p1;
path p3 = rotate(240)*p1;
path [] p = p1^^p2^^p3;

fill(c, paleblue);
fill(p, palered+evenodd);

draw(p);
draw(c, black+3);

dot((0.6,0), 5+black);
dot((-0.6,0), 5+black);
dot((0.3, 0.519), 5+black);
dot((-0.3, 0.519), 5+black);
dot((0.3, -0.519), 5+black);
dot((-0.3, -0.519), 5+black);

dot((0, 0.792), 5+black);
dot((0, -0.792), 5+black);
dot((0.686, 0.396), 5+black);
dot((-0.686, 0.396), 5+black);
dot((0.686, -0.396), 5+black);
dot((-0.686, -0.396), 5+black);

dot((1,0), 5+black);
dot((-1,0), 5+black);
dot((0.5,0.866), 5+black);
dot((-0.5,0.866), 5+black);
dot((0.5,-0.866), 5+black);
dot((-0.5,-0.866), 5+black);
clip(c);
    \end{asy}
    \caption{Type C}
    \label{fig:C}
    \end{subfigure}
    \caption{The line arrangement representations for each type of 5-simplex}
    \label{fig:Kdecomp}
\end{figure}

We have illustrated one subdivision induced by $\mathcal K$ for each of these types in Figure \ref{fig:Kdecomp}.
The lines remaining in the representation correspond to facets that are not on the boundary of $\Delta$.
Thus, it follows from \ref{lemma:normal} that crossing one of these lines corresponds to switching from an orthant of $X^+$ to $X^-$ or vice versa.
This means that, in the Figure \ref{fig:Kdecomp}, blue cells correspond to cells of $\mathcal K^+$ and red cells correspond to cells of $\mathcal K^-$, or the other way around.
We call this decomposition of $\mathbb RP^2$ induced by $\mathcal K$ the line arrangement representation of $\sigma$.

We will count the faces of $\mathcal K$.
By construction, vertices of $\mathcal K$ are a subset of the vertices of the canonical cell decomposition $\mathcal C$, and hence correspond to the compatible 3-simplices of $\widetilde{\mathcal T}$.
More precisely, a 3-simplex $\sigma$ of $\mathcal T$ gives rise to exactly four orthants $s$ where $\sigma(s)$ contains a vertex of the canonical subdivision.
This does not mean that every $3$-simplex provides four distinct vertices since the vertices can be identified in the gluing of $\widetilde{\Delta}$.

\begin{lemma}\label{lemma:compcopy}
    Let $\sigma$ be 3-simplex of $\mathcal T$.
    \begin{itemize}
        \item if $\sigma$ lies in a 3-face of $\Delta$, then it contributes no vertex to $\mathcal K$.
        \item if $\sigma$ lies in a 4-face, but not in a 3-face of $\Delta$, then it contributes one vertex to $\mathcal K^+$ and one vertex to $\mathcal K^-$.
        \item if $\sigma$ does not lie in a 4-face of $\Delta$, then it contributes two vertices to $\mathcal K^+$ and two vertices to $\mathcal K^-$.
    \end{itemize}
\end{lemma}
\begin{proof}
    A 3-simplex $\sigma$ of $\mathcal T$ that lies on a 3-face of $\Delta$ is the face of only one 5-simplex $\tau$ of $\mathcal T$.
    This means that for any orthant $s$, the copy $\sigma(s)$ is a face of only copy of $\tau$.
    Thus, the simplex $\sigma(s)$ is merged in $\mathcal K_ \mathcal T$ and no copy of $\sigma$ contains a vertex of $\mathcal K$.
    
    If $\sigma(s)$ is a compatible simplex, then $\sigma(\epsilon_m.s)$ is compatible if and only if the vector $m$ is normal to $\sigma$.
    Since $\sigma$ is three-dimensional in an ambient space of dimension 5, the normal vectors to $\sigma$ form a sublattice of rank two.
    Hence, the reduction modulo two in $N/2N$ contains $2^2=4$ elements, giving four symmetries $\epsilon_m$
    The parity of the last coordinate defines a homomorphism from this group to $\mathbb Z/2\mathbb Z$.
    Depending on the cardinal of its kernel, either all four symmetries preserve the sign of the last coordinate, or exactly two preserve it and to exchange it.

    If $\sigma$ is not in a 3-face of $\Delta$, then $\sigma$ is the face of a 4-simplex $\tau$ of $\mathcal T$ not on a facet of $\Delta$.
    It follows from Lemma \ref{lemma:normal} that $\tau$ and thus $\sigma$ has a normal vector with an odd last coordinate. 
    Thus, they are four orthant with a compatible copies of $\sigma$, two of them in $X^+$ and two of them in $X^-$.
    If $\sigma$ is on a facet of $\Delta$, these copies are identified pairwise in the gluing of $\widetilde{\Delta}$.
    Because of Lemma \ref{lemma:normal}, the identified orthants have the same sign for their last coordinate, hence one vertex is in $X^+$ and the other in $X^-$.

    In conclusion, a 3-simplex $\sigma$ not on a 3-face of $\Delta$ provides two vertices of $\mathcal K^+$ and two vertices of $\mathcal K^-$ if $\sigma$ is not on a 4-face of $\Delta$.
    Otherwise, it provides one vertex of $\mathcal K^+$ and one vertex of  $\mathcal K^-$.
\end{proof}

\begin{prop}
    The numbers of vertices, edges and 2-cells of $\mathcal K^+$ are respectively\\ $78,~ 120,~ 34+b+2c$;
    and the numbers of vertices, edges and 2-cells of $\mathcal K^-$ are respectively $78,~ 120,~ 42-b-2c$.
    Here $b$ (resp. $c$) is the number of simplices of type B (resp. of type C) whose special orthant belongs to $X^+$.
\end{prop}

\begin{proof}

Using the decomposition $\mathcal T = \mathcal T_1 \star \mathcal T_2$, we count 129 simplices of dimension three in $\mathcal T$.
Among them, 60 are on 3-face of $\Delta$, 60 are on a 4-face but not on a 3-face of $\Delta$ and the remaining nine simplices are not on a 4-face of $\Delta$. 
It follows from Lemma \ref{lemma:compcopy} that both $\mathcal K^+$ and $\mathcal K^-$ contain $60 \times 0 + 60 \times 1 + 9 \times 2 = 78$ vertices.

We, now, enumerate the edges in $\mathcal K^+$ and $\mathcal K^-$.
To this end, it suffices to count the number of edges appearing in each representation of a maximal simplex of $\mathcal T$ in the line arrangement. Indeed, each edge of a cell in the Figure \ref{fig:Kdecomp} is glued to exactly one other edge of $\mathcal K$.
For type A, each of the two lines is cut into five, one for each of the five other facets of $\Delta$.
We, thus, obtain $2\times5=10$ edges for each appearing in the line arrangement representation (see Figure \ref{fig:A}).
Each of the edges appears in two 2-faces of the line arrangement representation, one blue and one red.
In other terms, a simplex of type A contribute to 10 edges of $\mathcal K^+$ and 10 edges of $\mathcal K^-$.
Similarly, for simplex of type B, we obtain $4\times5=20$ edges for $\mathcal K^+$ and $20$ for $\mathcal K^-$ (see Figure \ref{fig:B}).
For simplex of type C, we obtain $6\times5=30$ edges for $\mathcal K^+$ and $30$ for $\mathcal K^-$ (see Figure \ref{fig:C}).

Recalling the number of 5-simplices of each type and that each edge of $\mathcal K$ has two 2-cells, 
we deduce that there are exactly $\frac{10\times 9 + 20 \times 6 + 30\times1}{2} =120$ edges in $\mathcal K^+$ as well as $120$ edges in $\mathcal K^-$. 

Finally, we enumerate the 2-cells of $\mathcal K$.
We show that the total number of 2-cells is independent of the choice of $\mu$ and $\mathcal O$,
but their distribution between $\mathcal K^+$ and $\mathcal K^-$ depends on the special orthants of simplex of type B and C.

The 2-cells of $\mathcal K$ correspond bijectively to the 2-cells of line arrangement representations and two adjacent 2-cells of the line arrangement contribute one to $\mathcal K^+$ and one to $\mathcal K^-$.  
Observe that regardless of the lines that are erased, type A and B simplices always produce line arrangement with the same adjacency graph.
This follows from the fact that arrangements of two or four lines in $\mathbb RP^2$ are all combinatorially equivalent.
For instance, on the line arrangement representation of a simplex type A, there will always be one 2-cell of each color.
On the line arrangement representation of a simplex of type B, there will always be four 2-cells of one color and three of the other color.
On the line arrangement of the simplex of type C, there is nine 2-cells of one color and seven of the other color.
So a simplex of type A led to one face of $\mathcal K^+$ and one for $\mathcal K^-$.
The difficulty here is that for type B and type C: there is no more an equivalent situation between $\mathcal K^+$ and $\mathcal K^-$.
A simplex of type B can either give four faces to $\mathcal K^+$ and three for $\mathcal K^-$ or three faces for $\mathcal K^+$ and four for $\mathcal K^-$.
The two cases can be discriminated by the knowledge of the special orthant $s$ of the simplex.
For the simplex of type C, its special orthant correspond to the hexagonal cell of $\mathcal{K}$ and this cell is in the group of the seven cells in the same connected component of $W$.
Thus, if the special orthant $s$ belong to $X^+$ then the simplex of type C contributes to seven cells to $\mathcal K^+$ and nine cells to $\mathcal K^-$.
Conversely, if the special orthant $s$ belong to $X^-$ then the simplex of type C contributes to nine cells to $\mathcal K^+$ and seven cells to $\mathcal K^-$

For the simplex of type B, the hexagonal cell of $\mathcal C$ corresponding to the special orthant is merged in $\mathcal K$ with other cells when two of the six lines are erased.
But for all choices of the erased lines, the hexagonal cell is merged into one of the three "quadrilateral" of $\mathcal K$ (in blue on Figure \ref{fig:B}).
Thus, if the special orthant $s$ belong to $X^+$ then the simplex of type B contributes to four cells to $\mathcal K^+$ and three cells to $\mathcal K^-$.
Conversely, if the special orthant $s$ belong to $X^-$ then the simplex of type B contributes to three cells to $\mathcal K^+$ and four cells to $\mathcal K^-$.
Cumulating all the types, the subdivision $\mathcal K^+$ has thus $1 \times 9+ 3 \times (6-b) + 4 \times b + (7+2c) \times 1 = 34+b+2c$ vertices and $\mathcal K^+$ has $1 \times 9+ 3 \times b+ 4 \times (6-b) + (9-2c) \times 1 = 42-b-2c$ vertices.
\end{proof}

Without specifying the sign distribution $\mu$ and the locally acyclic orientation $\mathcal O$, we can only conclude that number of 2-cells of either $\mathcal K^+$ or $\mathcal K^-$ lies between $34$ and $42$ and the total number of 2-cells of $\mathcal K$ is $34+42= 76$.

\begin{Rem}
    Most of the computation and arguments presented here apply to arbitrary real phase structure. 
    We use the specific form of the real phase structures obtained with locally acyclic orientation only to determine the distribution of 2-cells between $\mathcal K^+$ and $\mathcal K^-$ for the simplex of type C.
    Indeed, there exists four combinatorially distinct simple arrangement of six lines in $\mathbb RP^2$, one of them producing distribution different of 7/9.  
\end{Rem}

It follows that the Euler characteristics satisfy $\chi(\mathcal K) = 156 - 240 + 76 = -8$ and \linebreak $-8 \leq \chi(\mathcal K^+), \chi(\mathcal K^-) \leq 0$.
These results are consistent with the classification of Proposition \ref{prop:classification}.

In order to obtain an exact value for the Euler characteristic of each component of the T-surface, we need to specify the sign distribution and the locally acyclic orientation used in the patchworking method.

In fact, we will not give concretely any locally acyclic orientation nor the full sign distribution.
\begin{prop}
    The unordered pair of Euler characteristics $\{ \chi(\mathcal K^+), \chi(\mathcal K^-)\}$ can attain every value $\{c,-8-c\}$, for $c$ between -8 and 0, by switching the signs assigned to the six vertices of $\Delta$. 
\end{prop}
\begin{proof}
    Fix a 5-simplex $\sigma = [v_0, \dots, v_5]$ of $\mathcal T$ of type B.
    One of its vertices, say $v$, is a vertex of $\Delta$.
    The facet of $\sigma$ opposite to $v$ is an interior face of $\mathcal T$.
    Thus, this facet corresponds to a line in the line arrangement representation of $\sigma$. Denote $u$ its normal vector.
    Consider the special orthant $s$ of $\sigma$ for the current distribution of sign.
    If we change the sign of $v$, the alternating sign pattern defining the special orthant.
    By Lemma \ref{lemma:onesign}, the new special orthant of $\sigma$ where the sign alternate is $\epsilon_u.s$.
    Since the face $\sigma$ is interior, the orthant $\epsilon_u.s$ is in a component $X^+$ or $X^-$ distinct from $s$.
    Thus, the contribution of $\sigma$ change to three 2-cells in $\mathcal K^+$ and four in $\mathcal K^-$ to four in $\mathcal K^+$ and three in $\mathcal K^-$, or vice versa.
    The other maximal simplices of $\mathcal T$ containing the vertex $v$ are of type A and the contribution to $\mathcal K^\pm$ of simplex of type A is independent of the sign distribution.
    Hence, the only change to the number of cells of $\mathcal K^\pm$ comes from $\sigma$.
    Thus, by changing the sign of $v$ in $\mu$, we can swap the special orthant between $X^-$ and $X^+$.
    
    Each vertex of $\Delta$ is contained in a unique simplex of type B.
    Hence, the signs of the six vertices of $\Delta$ can be chosen so the special orthant of every simplex of type B is in $X^+$.
    In this case, depending on the special orthant of the simplex of type C, we have $( \chi(\mathcal K^+), \chi(\mathcal K^-) ) = (0, -8)$ or $(-2,-6)$. Then by changing the sign of the vertices of $\Delta$, one after another, we decrease $\chi(\mathcal K^+)$ one by one and increase $\chi(\mathcal K^-)$ by the same amount. 
    When all the six vertices have changed sign, we attain the Euler characteristic $( \chi(\mathcal K^+), \chi(\mathcal K^-) ) = (-6, -2)$ in the first case, and $( \chi(\mathcal K^+), \chi(\mathcal K^-) ) = (-8, 0)$ in the second case.
    In between, we pass through all possible pairs $\{ \chi(\mathcal K^+), \chi(\mathcal K^-)\}$, though not all the ordered pairs.
\end{proof}

\begin{proof}[Proof of Theorem \ref{th:TEnriques}]
    For $-7 \leq c \leq -1$, by Proposition \ref{prop:classification}, the only topological type of real Enriques surface with two connected component, one of Euler characteristic $c$ and the other of $-8-c$ is $\mathbf V_{2-c} \coprod \mathbf V_{10+c}$.
    By the previous proposition, these topological types can be realized as Enriques T-surfaces.
    For $c=0$ (or $-8$), there is two such topological types: $\mathbf V_2 \coprod \mathbf V_{10}$ and $\mathbf T \coprod \mathbf V_{10}$.
    By the previous proposition, one of these two topological types can be realized as Enriques T-surfaces.
\end{proof}

Discrimination between these two types $\mathbf V_2 \coprod \mathbf V_{10}$ and $\mathbf T \coprod \mathbf V_{10}$ could be achieved by determining the orientability of the components.
Knowledge of the orientability of the components would even allow us to determine completely the topological type of every configuration without relying on the classification in Proposition \ref{prop:classification}.

\section{Realizability theorem}

\subsection{Extended compatible simplices}

The goal of this section is to prove the realizability theorem for combinatorial patchworking \ref{thm:weakreali}.
In fact, we will work in a slightly extended setting.
Let $\Delta$ a lattice polyhedron wit a triangulation $\mathcal S$.
Instead of using only one sign distribution $\mu$, we will use $n$ sign distributions $\mu_1, \ldots, \mu_n$ and $n$ locally acyclic orientations $\mathcal O_1, \ldots, \mathcal O_{n}$.
The construction of T-manifolds is unchanged, except for the determination of compatible simplices.
\begin{defi}
  Let $\sigma$ be an $m$-simplex with vertices $v_0 < \cdots < v_m$ ordered by $\mathcal O_{m}$.
  We define $\sigma$ as $m$-compatible if
  \begin{itemize}
      \item $m=0$, or
      \item $\mu_m(v_{m-1}) \neq \mu_m(v_m)$ and $[v_0, \ldots, v_{m-1}]$ is $(m-1)$-compatible.
  \end{itemize}
\end{defi}

The role of $\mathcal O_1$ is actually irrelevant and serves only to obtain homogeneous notations.

\begin{Ex}
When $\mu_1 = \mu_2 = \cdots = \mu_n = \mu$ and $\mathcal O_1 = \cdots \mathcal O_{n}= \mathcal O$, we recover Definition \ref{def:compatible} of compatible simplex.
\end{Ex}

We define the T-manifold $W_i$ of codimension $i$ associated to $(\mathcal S, \mathcal O_1, \ldots, \mathcal O_n, \mu_1, \ldots, \mu_n)$ as the dual complex of the compatible simplices, in the same way as in the Subsection \ref{patchwork}.

\begin{Rem}
    When the triangulation is unimodular, the construction of the T-manifolds $W_i$ with the compatible simplices is a special case of patchworking with real phase structures.
    More precisely, in \cite{pasquereau2026}, we define from two real phase structures $\mathcal E$ and $\mathcal E'$ and an acyclic orientation $\mathcal O$ a new real phase structure $\mathcal E \cap_\mathcal O \mathcal E'$.
    If we denote by $\mathcal E_{\mu_i}$ the real phase structure of codimension one define by the sign distribution $\mu_i$.
    The T-manifold $W_i$ is associated by the real phase structure defines recursively by $\mathcal E_1 =\mathcal E_{\mu_1}$ and $\mathcal E_{i+1} = \mathcal E_i \cap_{\mathcal O_{i+1}} \mathcal E_{\mu_{i+1}}$.
\end{Rem}

The following two properties are proved in the context of real phase structures when the triangulation is unimodular. However, the combinatoric of a simplex with sign distributions and acyclic orientations do not depend on the geometric realization of the simplex and a fortiori of its unimodularity. Since the two properties only depend on this combinatoric of a simplex (and not of its symmetric copies), they thus hold for any triangulation.
\begin{prop}[{\cite[Proposition 3.4 (2)]{rau2023realphase}}]\label{prop:PLball}
    For any cell $\sigma$ of $\widetilde{\mathcal S}$, the intersection $\sigma \cap W_i$ is a closed PL-ball.
    Hence, the canonical subdivision of $W_i$ is a regular cell subdivision.
\end{prop}
\begin{lemma}[{\cite[Lemma 2.1]{rau2022real}}]\label{lemma:parity}
    If a $(m+1)$-simplex $\sigma$ of $\widetilde{\mathcal{S}}$ has an $m$-compatible facet, then $\sigma$ has (exactly) another $m$-compatible facet. 
\end{lemma}

We are going to prove the following theorem.

\begin{theo}\label{thm:realgen}
    If $\mathcal S$ is a regular triangulation of $\Delta$ and the orientations $\mathcal O_1 \ldots, \mathcal O_k$ are acyclic,
    then there exist real algebraic hypersurfaces $H_1, \ldots, H_k$ intersecting transversely and
    a homeomorphism $\widetilde{\Delta} \to \mathbb RX_\Delta$ such that $W_i$ is mapped onto $H_1 \cap \cdots \cap H_i$ for every $1 \leq i \leq k$.
    This homeomorphism is stratified in the sense that for any face $F$ of $\Delta$, it sends $\widetilde{F} \subset \widetilde{\Delta}$ onto $\mathbb RX_F \subset \mathbb RX_\Delta$.
\end{theo}

For $k=1$, this is Viro's patchworking theorem.
For $k=2$, a proof can be found in \cite{pasquereau2026}; we essentially follow the same strategy here.

\subsection{Mixed subdivision and Sutrmfels' patchworking}
We recall Sturmfels' patchworking \cite{sturmfels1994viro}.

Let $\Delta^{(1)}, \ldots, \Delta^{(k)}$ be $k$ lattice polytopes of $M$ with subdivision $\mathcal S^{(1)}, \ldots, \mathcal S^{(k)}$.  

Consider the Minkowski sum $\Delta = \Delta^{(1)}+\cdots+\Delta^{(k)}$. 
A mixed cell of $\Delta$ is a Minkowski sum $\sigma = \sigma_1 + \cdots + \sigma_k$ with $\sigma_i \in \mathcal S^{(i)}$.
A mixed subdivision $\mathcal S$ of $\Delta$ is a subdivision of $\Delta$ by mixed cells.
If in addition, for each mixed cell $\sigma = \sigma_1 + \cdots + \sigma_k$, we have $\dim \sigma = \dim \sigma_1 + \cdots + \dim \sigma_k$, then the mixed subdivision $\mathcal S$ is said to be fine.

Mixed subdivisions arise in tropical geometry as the dual subdivision of unions of tropical hypersurfaces.
Such mixed subdivisions are called coherent.

Now suppose the polytopes $\Delta^{(1)}, \ldots, \Delta^{(k)}$ are equipped with sign distributions $\mu_1, \ldots, \mu_k$.
For each $1 \leq i \leq k$, we construct the hypersurface $Y_i$ in the following way.

For a mixed cell \[\sigma = \sigma_1 + \cdots \sigma_k\] of $\mathcal S$, consider the faces  \[\tau = \tau_1+ \cdots + \tau_k\] of $\sigma$ such that $\tau_i \in  \mathcal S_i$ contains an edge $e_i = [v, v']$ whose endpoints have opposite signs: $\mu_i(v) \neq \mu_i(v')$.
We define $Y_i$ as the union of the $\Cub(\tau, \sigma) \in \Cub(\mathcal S)$ for such pairs $\tau \subset \sigma$.
\begin{theo}
    If $\mathcal S$ is a coherent fine mixed subdivision, there are real algebraic hypersurfaces $H_1, \ldots H_k$ intersecting transversally with respective Newton polytopes $\Delta^{(1)}, \ldots, \Delta^{(k)}$ and
    \linebreak a homeomorphism $\psi \colon \widetilde{\Delta} \to \mathbb RX_\Delta$ such that $\psi(Y_i) = H_i$.
    This homeomorphism is stratified in the sense that $\psi(\widetilde{F}) = \mathbb RX_F \subset \mathbb RX_\Delta$, for any face $F$ of $\Delta$.
\end{theo}

The locally acyclic orientations define recursively mixed subdivisions $\mathcal S_k$ of $k\Delta= \Delta+ \cdots + \Delta$ as follows.
The subdivision $\mathcal S_1$ is equal to $\mathcal S$.
Now suppose $k>1$.
Inside $k\Delta$, there is a triangulation $k \mathcal S$ made of the simplices $k\tau = \tau + \cdots + \tau$ with $\tau \in \mathcal S$.
The ordering $v_0<v_1< \cdots < v_n$ of the vertices of $\tau$ by $\mathcal O_{k}$ induces a first mixed subdivision of $k\tau$.
It is given by the $n+1$ mixed cells $(k-1)[v_0, v_1, \ldots, v_j] + [v_j, \ldots, v_n]$ for $0 \leq j \leq n$ and their faces.
Now the summand $(k-1)[v_0, v_1, \ldots, v_j]$ can be, in turn, subdivided by $\mathcal S_{k-1}$.
Hence, the subdivision $\mathcal S_k$ is given by the collection of the $\sigma + [v_j, \ldots, v_n]$ for all $n$-simplices of $\mathcal S$ with vertices $v_0< \ldots <v_n$ ordered by $\mathcal O_{k}$, integers $0 \leq j \leq n$, and mixed cells $\sigma \in \mathcal S_{k-1}$ contained in $(k-1)[v_0, \ldots, v_j]$.

\begin{prop}
    If $\mathcal S$ is regular and $\mathcal O_1, \ldots, \mathcal O_k$ are globally acyclic, then the mixed subdivision $\mathcal S_k$ is coherent.
\end{prop}
\begin{proof}
    Consider the product polytope $\Delta \times \Delta_{k-1}$.
    A first subdivision is given by the product subdivision $\mathcal S \times \Delta_{k-1} = \{ \sigma \times F| \sigma \in \mathcal S, F \text{ face of } \Delta_{k-1}\}$. This is a regular triangulation, as it is the product of two regular triangulations.
    We now turn this subdivision into a triangulation by lexicographic refinement.
    Since $\mathcal O_1, \ldots, \mathcal O_k$ are acyclic, they define orders $\leq_1 , \ldots, \leq_k$ on the vertices of $\Delta$.
    Now consider the order on the vertices of $\Delta \times \Delta_{k-1}$ defined by
    \[(v, i) \leq (v', i') \Longleftrightarrow i < i' \text{ or } (i=i' \text{ and } v \leq_i v' ).\]
    The lexicographic refinement induced by this order is a regular triangulation.
    Under the bijection of the Cayley trick, this triangulation gives a fine coherent mixed subdivision of $k\Delta$, which is $\mathcal S_k$.
\end{proof}

\subsection{Proof of the realizability theorem}

If we give ourselves $n$ sign distributions $\mu_i \colon \Delta \cap M \to \{-,+\}$, for $0 \leq i \leq n$, we can define the following objects:
\begin{itemize}
    \item the hypersurfaces $Y_i$ obtained by Sturmfels' method
    \item the T-manifolds $W_i$ of codimension $i$ obtained with the locally acyclic orientation.
\end{itemize}

These two constructions are related by the following theorem:

\begin{theo}\label{posethomeo}
   Let $\Delta$ be a lattice polytope with a triangulation $\mathcal S$, and $\mathcal O$ a locally acyclic orientation of $\mathcal S$ and $\mu_i$ sign distributions.
   There is a homeomorphism $\varphi \colon \widetilde{\Delta} \to \widetilde{k\Delta}$ such that
   the T-manifold $W_i$ is sent to $Y_1 \cap \cdots \cap Y_k$.
   This homeomorphism is stratified in the sense that for any face $F$ of $\Delta$, it sends $\widetilde{F} \subset \widetilde{\Delta}$ onto $\widetilde{kF} \subset \widetilde{k\Delta}$.
\end{theo}

The proof of this theorem will need the following topological result:
\begin{theo}[Weak Schoenflies PL theorem, \cite{Newman, brown}]
    Let $B^n$ be a PL sphere of dimension $n$.
    For any PL sphere $B^{n-1}$ of dimension $n-1$ in $B^n$,
    the set $B^n \setminus B^{n-1}$ is made of two connected components, whose closures are topological $n$-balls.
\end{theo}

We will use the notation $\max(\sigma, \mathcal O_i)$ to denote the greatest vertex of $\sigma$ according to the ordering induced by $\mathcal O_i$.

\begin{lemma}\label{lemma:compatibility}
    The $m$-simplex $\sigma$ is compatible if and only if
    there is a mixed cell\\ $[u_1, u_1'] + \cdots + [u_m, u_m']$ of $\mathcal S_m$ contained in $m\sigma$ such that $\mu_i(u_i) \neq \mu_i(u_i')$ for all $0 \leq  i \leq m$.
\end{lemma}
\begin{proof}
    We proceed by induction.
    If $m=0$, there is nothing to prove.
    Now suppose $m \geq 1$.
    Let $\sigma$ be an $m$-simplex with vertices $v_0 < \cdots < v_m$ ordered by $\mathcal O_m$.
    
    If $\sigma$ is compatible, then $[v_0, \ldots, v_{m-1}]$ is compatible.
    By induction hypothesis, we have $\tau$ in $\mathcal S_{m-1}$ as in the lemma.
    Then $\tau+[v_{m-1}, v_m]$ is a mixed cell of $\mathcal S_m$ with the required properties.

    Conversely, suppose there is $\tau = [u_1, u_1']+ \cdots + [u_m, u_m']$ satisfying the properties.
    Since $\tau$ is in $\mathcal S_m$, we have $[u_m, u_m'] = [v_{m-1}, v_m]$ and $\tau' =[u_1, u_1'] + \cdots [u_{m-1}, u_{m-1}']$ in $\mathcal S_{m-1}$ with vertices contained in $[v_0, \ldots v_{m-1}]$.
    The mixed cell $\tau'$ satisfies the properties of the lemma for $\sigma' = [v_0, \ldots, v_j]$, thus
    we know by induction hypothesis that $\sigma'$ is compatible.
    Additionally, the two vertices of $[u_m, u_m'] = [v_{m-1}, v_m]$ have opposite signs for $\mu_m$.
    Hence, the simplex $\sigma$ is compatible.
\end{proof}

\begin{proof}[Proof of Theorem \ref{posethomeo}]
    
    The proof proceeds by constructing regular cell subdivisions $\mathcal C$ of $\widetilde \Delta$ and $\mathcal D$ of $\widetilde{k\Delta}$ that are adapted to the T-manifolds and are combinatorially isomorphic.
    This will directly yield our result since the combinatorics of regular cell complexes determines them up to cellular homeomorphism (\cite[Corollary 4.7.9]{OM}).
    
    We begin by constructing the regular cell decomposition $\mathcal C$ with subcomplexes filtration $\mathcal C = \mathcal C^0 \subset \mathcal{C}^1 \subset \cdots \subset \mathcal C^k$ where $\mathcal C^i$ subdivide $W_i$.
    The decomposition $\mathcal C$ refines $\widetilde{\mathcal S}$ and is coarser than $\Cub(\widetilde{\mathcal S})$.
    
    We define

    \[ \mathcal C := \{\mathcal{C}^k(\sigma); \mathcal{C}^i_\pm (\sigma) \text{ for } i=0, \ldots, k-1\ \mid \sigma \in \widetilde {\mathcal S}\} \]
    
    with the following definitions:

    \[ \mathcal C^i_\pm(\sigma) = \bigcup_{\substack{\tau \text{ $i$-compatible} \\ \mu_{i+1}(u) = \pm \text{ with} \\ u = \max(\tau, \mathcal O_{i+1})}} \Cub(\tau, \sigma),\]
    and

    \[ \mathcal C^k(\sigma) = \sigma \cap W_k\]
    
    Note that some of these cells might be empty.
    The cells  $\mathcal C^i_+(\sigma)$ and $\mathcal C^i_-(\sigma)$ are the two sides defined by $W_{i+1} \cap \sigma$ inside $W_{i} \cap \sigma$. Precisely,
    \[\mathcal C^i_+(\sigma) \cup  \mathcal C^i_-(\sigma) =  \bigcup_{\tau \text{ $i$-compatible} } \Cub(\tau, \sigma) = \sigma \cap W_{i}\]
    and
    
     \[\mathcal C^i_+(\sigma) \cap  \mathcal C^i_-(\sigma) = \bigcup_{\tau \text{ $(i+1)$-compatible}} \Cub(\tau, \sigma)= \sigma \cap W_{i+1}.\]

        This last equality is non-trivial, and we show it by double inclusion.
        Let $\tau^\pm = [u_0^\pm, \dots, u_i^\pm]$ such that $\Cub(\tau^\pm, \sigma) \subset \mathcal C^i_\pm(\sigma)$ and $u_i^\pm = \max(\tau^\pm, \mathcal O_{i+1})$.
        Since $\mu_{i+1}(u_i^+)=+ \neq - = \mu_{i+1}(u_i^-)$,the vertices $u_i^+$ and $u_i^-$ are distinct, and we can, thus, suppose $u_i^+ < u_i^-$ for $\mathcal O_{i+1}$ (the case $u_i^- < u_i^+$ is symmetric).
        We can thus consider the $(i+1)$-simplex $\tau = [u_0^+, \ldots, u_i^+, u_i^-]$ and observe it is compatible. 
        Now we have
        \[ \Cub(\tau^+, \sigma) \cap \Cub(\tau^-, \sigma) \subset \Cub(\tau, \sigma) \subset \sigma \cap W_{i+1}\]

        To prove the reverse inclusion, let $\tau$ be a $(i+1)$-compatible simplex, with vertices $u_0< \cdots < u_{i+1}$ ordered by $\mathcal O_{i+1}$.
        The facet $\tau_{1} = [u_0, \ldots, u_i]$ is also compatible.
        By Lemma \ref{lemma:parity}, there is always another facet $\tau_2 = [u_0, \ldots, \hat u_j, \ldots, u_{i+1}]$ $i$-compatible, for one $0 \leq j \leq i$.
        Since $\tau$ is compatible, we have $\mu_{i+1}(u_i) \neq \mu_{i+1}(u_{i+1})$. Thus, one of $\tau_1$ or $\tau_2$ is in $\mathcal{C}^i_+(\sigma)$ and the other is in $\mathcal{C}^i_-(\sigma)$.
        Thus, we have
        \[ \Cub(\tau, \sigma) = \Cub(\tau_1, \sigma) \cap \Cub(\tau_2, \sigma) \subset \mathcal C^i_+(\sigma) \cap \mathcal C^i_-(\sigma)\]

    Let's also define 

    \[ \underline{\mathcal C^i_\pm(\sigma)} := \bigcup_{\substack{\tau \text{ $i$-compatible} \\ \tau < \sigma' \text{ facet of } \sigma \\ \mu_{i+1}(u) =\pm \text{ with}\\ u = \max(\tau, \mathcal O_{i+1})}} \Cub(\tau, \sigma') = \mathcal C^i_\pm(\sigma) \cap \partial \sigma. \]

    Observe that
    
    \[ \underline{\mathcal C^i_+(\sigma)}  \cap \underline{\mathcal C^i_-(\sigma)} = \partial \sigma \cap W_{i+1}.\]
    
    We show that the cells $\mathcal C^i_\pm(\sigma)$ are topological closed balls.
    If one of $\mathcal C^i_+(\sigma)$ or $\mathcal C^i_-(\sigma)$ is empty, the other is the whole $\sigma \cap W_{i}$ which is a ball.
    Otherwise, since $W_{i} \cap \sigma$ and $W_{i+1} \cap \sigma$ are PL balls (Proposition \ref{prop:PLball}) their boundaries $W_{i} \cap \partial \sigma$ and $W_{i+1} \cap \partial \sigma$ are PL sphere.
    We apply the weak PL Schoenflies theorem.
    The two closures $\underline{\mathcal C^i_\pm(\sigma)}$ of the connected components of $(W_{i} \cap \partial \sigma) \setminus (W_{i+1} \cap \partial \sigma)$ are PL balls.
    
    Taking the cone over the barycenter $\hat \sigma$ of $\sigma$, we recover the cells
    \[ \mathcal C^i_\pm(\sigma) = \bigcup_{\substack{\tau = [u_0, \ldots, u_i] \text{ compatible} \\ \tau < \sigma' \text{ facet of } \sigma \\ \mu_{i+1}(u_i) =\pm}} \Cone_{\hat \sigma}(\Cub(\tau, \sigma')) = \Cone_{\hat \sigma}(\underline{\mathcal C^i_\pm(\sigma)})  \]
    which are therefore balls.
    The cell $\mathcal C^k(\sigma)$ is also either empty or a topological ball.

    We verify that the boundary of each cell is a union of cells:
    \[ \partial \mathcal C^i_ \pm (\sigma)= \underline{\mathcal C^i_\pm(\sigma)} \cup (\sigma \cap W_{i+1}) = \bigcup_{\tau < \sigma} \mathcal C^i_\pm(\tau) \cup \mathcal C^{i+1}_+(\sigma) \cup \mathcal C^{i+1}_-(\sigma),\]
    and
     \[ \partial \mathcal C^k(\sigma)= \partial (\sigma \cap W_{k}) = \bigcup_{\tau < \sigma} \tau \cap W_k =\bigcup_{\tau < \sigma} \mathcal C^k (\tau).\]
    Finally, since the interior of each cell of the barycentric subdivision $\Cub(\widetilde{\mathcal S})$ lies in the interior of a unique cell of $\mathcal C$, any point $x \in \widetilde \Delta$ lies in the interior of one cell of $\mathcal C$.
    It follows that $\mathcal C$ is a regular cell subdivision of $\widetilde \Delta$ with subcomplexes $\{ \mathcal C^k(\sigma), \mathcal C^i_\pm(\sigma) : \sigma \in \widetilde{\mathcal S}, i \geq j \}$ subdividing $W_{j}$.
    
    We now define the counterpart $\mathcal D$ of $\mathcal C$ for $\widetilde{k\Delta}$ defined by Sturmfels' method.
    In a simplex $\sigma \in \widetilde{\mathcal S}$, each T-hypersurface divides $k\sigma \in \widetilde{k\mathcal S}$ in two halves:
      \[M^i_\pm(\sigma) := \bigcup_{\substack{\tau \text{ mixed cell of } \mathcal S_k \\ \tau \subset k\sigma }}\bigcup_{\substack{u= u_1+ \cdots + u_k \\ \text{vertex of } \tau \\ \mu_i(u_i)=\pm}} \Cub(u, \tau)\]
      
     such that $M^i_+(\sigma) \cap M^i_-(\sigma) = Y_i \cap k\sigma$.

    We define 
    \[ \mathcal D = \{ \mathcal D^k(\sigma), \mathcal{D}^i_\pm(\sigma): \sigma \in \widetilde{\mathcal S}; i=0,1, \ldots, k-1 \} \]  
    with
    \[ \mathcal D^i_\pm(\sigma) := \bigcap_{j \leq i} (M^j_+(\sigma) \cap M^j_-(\sigma)) \cap M^{i+1}_\pm(\sigma) = \bigcap_{j \leq i} Y_j \cap M^{i+1}_\pm(\sigma), \]
    and
    \[ \mathcal D^k(\sigma) := \bigcap_{j \leq k} (M^j_+(\sigma) \cap M^j_-(\sigma)) = \bigcap_{j \leq k} Y_j.\]
    
    Here we use Sturmfels' theorem to see that each cell of $\mathcal D$ is topological ball.
    Indeed, for any simplex, the restriction of $\mathcal S_k$ to $k\sigma$ is always coherent fine mixed subdivision.
    Thus, by applying Sturmfels' theorem and  considering only the positive orthant $Q^+ = \{[u_0: \cdots: u_n] \in \mathbb RP^n, u_i \geq 0 \} \subset \mathbb RP^n$ we have linear forms $l_1, \ldots, l_k$ and a homeomorphism $h \colon k\sigma \to Q^+$ such that
    $h(M^i_\pm) = \{\pm  l_1 \geq 0 \}$.
    Thus, all the cells $\mathcal D^i_\pm(\sigma)$ are homeomorphic to compact polyhedron. In particular, they are topological balls.
    
    By construction $\mathcal{D}^i = \{ \mathcal D^k(\sigma); \mathcal{D}^j_\pm(\sigma), i \leq j : \sigma \in \widetilde{k\mathcal S}\}$ is a subdivision of $Y_1 \cap \cdots \cap Y_i$.
    We also deduce the following boundaries:

    \[ \partial \mathcal D^i_\pm(\sigma) = \bigcup_{\tau < \sigma} \mathcal D^i_\pm(\tau) \cup \mathcal D^{i+1}_+(\sigma) \cup \mathcal D^{i+1}_-(\sigma),\]
    and
    \[ \partial \mathcal D^k (\sigma) = \bigcup_{\tau < \sigma} \mathcal D^k (\tau).\]
    
    \begin{figure}
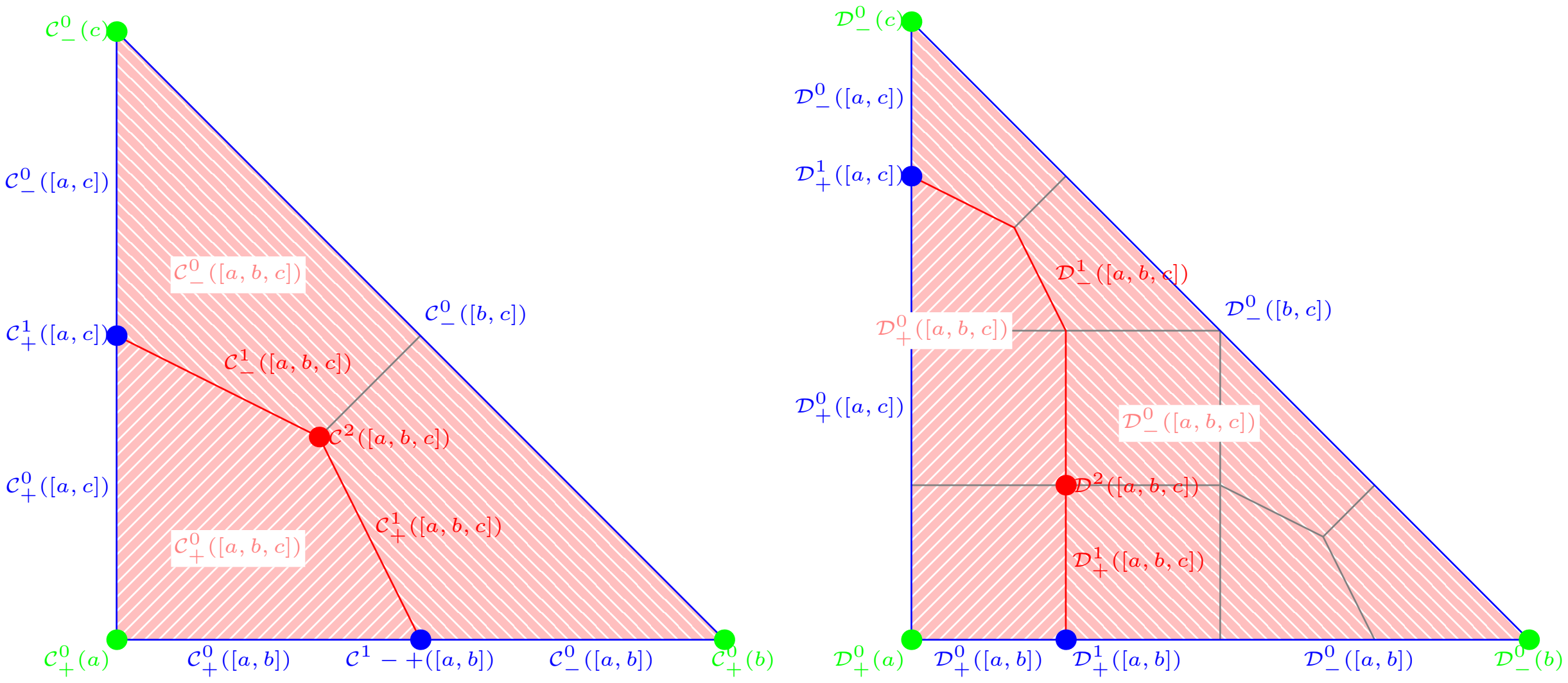

    \centering
    \begin{subfigure}[t]{0.5\textwidth}

    \begin{asy}
size(8cm);

import patterns;

add("hatch", hatch(1mm, white));
add("hatchback",hatch(1mm, NW, white));

defaultpen(fontsize(6pt));

real e=0.03;

path Cp = (0,0)--(1,0)--(2/3,2/3)--(0,1)--cycle;
path Cm = (1,0)--(2,0)--(0,2)--(0,1)--(2/3,2/3)--cycle;
path CCp = (1,0)--(2/3,2/3);
path CCm = (2/3,2/3)--(0,1);

fill(Cp, palered);
fill(Cm, palered);
fill(Cp, pattern("hatch"));
fill(Cm, pattern("hatchback"));

draw((2/3,2/3)--(1,1), grey);

draw(Label("$\mathcal C^1_+([a,b,c])$"), CCp, red);
draw(Label("$\mathcal C^1_-([a,b,c])$", align=E+N), CCm, red);

draw(Label("$\mathcal C^0_-([b,c])$"), ((2,0)--(0,2)), blue);
draw(Label("$\mathcal C^0_-([a,b])$", align=S+0.5*E), ((2,0)--(1,0)), blue);
draw(Label("$\mathcal C^0_-([a,c])$", align=W), ((0,1)--(0,2)), blue);
draw(Label("$\mathcal C^0_+([a,c])$", align=W), ((0,0)--(0,1)), blue);
draw(Label("$\mathcal C^0_+([a,b])$", align=S+0.5*W), ((0,0)--(1,0)), blue);

dot(Label("$\mathcal C^2([a,b,c])$", align=1.5*E), (2/3,2/3), red+6);
dot(Label("$\mathcal C^0_+(a)$", align=W+S), (0,0), green+6);
dot(Label("$\mathcal C^0_+(b)$", align=S+0.5*E), (2,0), green+6);
dot(Label("$\mathcal C^0_-(c)$", align=W), (0,2), green+6);
dot(Label("$\mathcal C^1_+([a,c])$", align=W), (0,1),blue+6);
dot(Label("$\mathcal C^1-+([a,b])$", align=S), (1,0),blue+6);

label("$\mathcal C^0_+([a,b,c])$", (0.4, 0.3), lightred, UnFill);
label("$\mathcal C^0_-([a,b,c])$", (0.4,1.2), lightred, UnFill);
    \end{asy}
    \caption{$\mathcal C$}
    \end{subfigure}
    \begin{subfigure}[t]{0.45\textwidth}
        \begin{asy}
import patterns;

add("hatch", hatch(1mm, white));
add("hatchback",hatch(1mm, NW, white));

size(8cm);

defaultpen(fontsize(6pt));

real e=0.02;

path Cp = (0,0)--(1/2,0)--(1/2,1)--(1/3,4/3)--(0,3/2)--cycle;
path Cm = (1/2,0)--(2,0)--(0,2)--(0,3/2)--(1/3,4/3)--(1/2,1)--cycle;
path CCp = (1/2,0)--(1/2,1/2);
path CCm = (1/2,1/2)--(1/2,1)--(1/3,4/3)--(0,3/2);

fill(Cp, palered);
fill(Cp, pattern("hatch"));
fill(Cm, palered);
fill(Cm, pattern("hatchback"));

draw((0,1)--(1,1)--(1,0), grey);
draw((0,1/2)--(1,1/2)--(4/3,1/3)--(3/2,0), grey);
draw((4/3,1/3)--(3/2,1/2), grey);
draw((1/3,4/3)--(1/2,3/2), grey);

draw(Label("$\mathcal D^1_+([a,b,c])$"), CCp, red);
draw(Label("$\mathcal D^1_-([a,b,c])$", align=N+E), CCm, red);

draw(Label("$\mathcal D^0_-([b,c])$"), ((2,0)--(0,2)), blue);
draw(Label("$\mathcal D^0_-([a,b])$", align=S+E), ((2,0)--(1/2,0)), blue);
draw(Label("$\mathcal D^0_-([a,c])$", align=W), ((0,3/2)--(0,2)), blue);
draw(Label("$\mathcal D^0_+([a,c])$", align=W),((0,0)--(0,3/2)), blue);
draw(Label("$\mathcal D^0_+([a,b])$"), ((0,0)--(1/2,0)), blue);

dot(Label("$\mathcal D^2([a,b,c])$"), (1/2,1/2), red+6);
dot(Label("$\mathcal D^0_+(a)$", align=W+S), (0,0), green+6);
dot(Label("$\mathcal D^0_-(b)$", align=S), (2,0), green+6);
dot(Label("$\mathcal D^0_-(c)$", align=W), (0,2), green+6);
dot(Label("$\mathcal D^1_+([a,c])$", align=W), (0,3/2),blue+6);
dot(Label("$\mathcal D^1_+([a,b])$", align=S+E), (1/2,0),blue+6);

label("$\mathcal D^0_+([a,b,c])$", (0.1,1), lightred, UnFill);
label("$\mathcal D^0_-([a,b,c])$", (0.9,0.7), lightred, UnFill);
        \end{asy}
        \caption{$\mathcal D$}
    \end{subfigure}
    \caption{Illustration of the two regular cell subdivisions $\mathcal C$ and $\mathcal D$}
    \label{fig:regsub}
    \end{figure}

    These relations are similar to those obtained for $\mathcal C$.
    The two subdivisions are represented for a triangle $[a,b,c] \in \widetilde S$ in Figure \ref{fig:regsub}.

    However, to conclude $\mathcal C$ and $\mathcal D$ have the same combinatorics we need one additional result:

    \begin{lemma}
        The cell $\mathcal C^i_\pm(\sigma)$ is non-empty if and only if $\mathcal{D}^i_\pm(\sigma)$ is non-empty.
    \end{lemma}
    \begin{proof}
    If $\mathcal C^i_\pm(\sigma)$ is non-empty, we have $\tau$ $i$-compatible such that $\mu_{i+1}(u) = \pm$, where $u = \max(\tau, \mathcal O_{i+1})$.
    By Lemma \ref{lemma:compatibility}, we have a mixed cell $[u_1, u_1']+ \cdots + [u_i, u_i']$ of $\mathcal S_i$ contained in $i\tau$ such that $\mu_i(u_i) \neq \mu_i(u_i')$.
    Denote $w_j = \max(\tau, \mathcal O_j)$.
    The mixed cell $\gamma= [u_1, u_1']+ \cdots + [u_i, u_i']+[w_{i+1}]+ \cdots + [w_k]$ belong to $\mathcal S_k$.
    Since $\mu_i(u_i) \neq \mu_i(u_i')$, the barycenter $\Cub(\gamma, \gamma)$ is both in $M^i_+(\sigma)$ and $M^i_-(\sigma)$. And since $\mu_{i+1}(w_{i+1}) = \mu_{i+1}(u) = \pm$,  the barycenter $\Cub(\gamma, \gamma)$ is in $M^{i+1}_\pm(\sigma)$.
    Hence, the cell $\mathcal D^i_\pm(\sigma)$ is non-empty.

    Conversely, if
    \[ \bigcup_{j<i} (M^j_+(\sigma) \cap M^j_-(\sigma)) \cap M^i_\pm( \sigma) = \mathcal D^i_\pm(\sigma) \] is non-empty, it must contain a $\Cub(\gamma, \delta)$ for mixed cells $\gamma \subset \delta$ of $\mathcal S_k$.
    By construction, the mixed cell $\gamma = \gamma_1 + \cdots + \gamma_k$ is such that $\gamma_j$ has an edge $[u_j, u_j']$ with $\mu_j(u_j) \neq \mu_j(u_j')$  for $1 \leq j \leq i$ and $\gamma_{i+1}$ has a vertex $u_{i+1}$ such that $\mu_{i+1}(u_{i+1}) = \pm$.
    Applying Lemma \ref{lemma:compatibility} to $[u_1, u_1'] + \cdots [u_i, u_i']$, we obtain an $i$-compatible face $\tau$ of $\sigma$.
    If $\mu_{i+1}(u) = \pm$, for $u = \max(\sigma', \mathcal O_{i+1})$, then this directly shows that $\mathcal C^i_\pm(\sigma)$ is non-empty.
    Else consider the $(i+1)$-simplex $\sigma'$ with vertices $u_{i+1}$ and the vertices of $\tau$.
    Since $\gamma_1 + \cdots + \gamma_{i+1}$ is in $\mathcal S_{i+1}$, we know that $u_{i+1}$ is larger than the vertices of $\gamma_1, \ldots, \gamma_i$ for the order $\mathcal O_{i+1}$.
    But the vertices of $\tau$ are among the vertices of $\gamma_1, \ldots, \gamma_i$, it follows that $\max(\sigma', \mathcal O_{i+1}) = u_{i+1}$.
    Now, since $\sigma'$ has a compatible facet $\tau$, it must have another distinct $\tau'$.
    Since $\tau \neq \tau'$, the $i$-compatible simplex $\tau'$ has $u_{i+1}$ as a vertex.
    Hence, we have $\mu_{i+1}(u_{i+1})=\pm$ for $u_{i+1} = \max(\tau', \mathcal O_{i+1})$.
    This shows that $C^i_\pm(\sigma)$ is non-empty.
    \end{proof}
    The same reasoning (with fewer steps) shows that $\mathcal C^k(\sigma)$ is empty if and only if $\mathcal D^k(\sigma)$ is.

    The map
\[
f : \mathcal C \longrightarrow \mathcal D
\]
defined, for all $\sigma \in \widetilde{\mathcal S}$, by
\[
f(\mathcal C^k(\sigma)) = \mathcal D^k(\sigma); ~~~ f(\mathcal C^i_\pm(\sigma)) = \mathcal D^i_\pm(\sigma), 0 \leq i \leq k-1
\]
is a bijection preserving inclusions.
It induces a homeomorphism $\varphi \colon \widetilde \Delta \to \widetilde{k\Delta}$ such that a cell of $\mathcal C$ is sent on the corresponding cell of $\mathcal D$ (see \cite[Corollary 4.7.9]{OM}). 
In particular, the homeomorphism $\varphi$ maps $W_{i}$ onto $Y_1 \cap \cdots \cap Y_i$.
In addition, since $\varphi(\sigma) = k\sigma$ for any simplex $\sigma \in \widetilde{\mathcal S}$,
the homeomorphism $\varphi$ is stratified.
\end{proof}

\begin{proof}[Proof of Theorem \ref{thm:realgen}]
    Since $\mathcal S_\mathcal O$ is a coherent fine mixed subdivision, 
    Sturmfels' theorem gives the existence of algebraic hypersurfaces $H_1, \ldots, H_k \subset \mathbb RX_\Delta$ and a homeomorphism $\psi \colon \widetilde{k\delta} \to \mathbb RX_\Delta$ such that, for any $1 \leq i \leq k$,
    $\psi(Y_i) = H_i$.
    By Theorem \ref{posethomeo}, there is also a homeomorphism $\varphi \colon \widetilde \Delta \to \widetilde{k\Delta}$ such that $\varphi(W_{i}) = Y_1 \cap \ldots \cap Y_i$.
    The composition $\psi \circ \varphi$ gives the desired result.
\end{proof}

\bibliographystyle{alpha}
\bibliography{references} 

\end{document}